\pdfoutput=1
\documentclass[10pt]{article}

\usepackage[letterpaper, top=0.95in, bottom=0.95in, left=0.875in, right=0.875in]{geometry}
\usepackage{times}
\usepackage{microtype}
\usepackage{booktabs}
\usepackage{graphicx}
\usepackage{xcolor}
\usepackage{amsmath}
\usepackage{amssymb}
\usepackage{mathtools}
\usepackage{amsthm}
\usepackage{enumitem}
\usepackage[round]{natbib}
\usepackage{titlesec}

\definecolor{mydarkblue}{rgb}{0,0.08,0.45}
\usepackage[
  colorlinks=true,
  linkcolor=mydarkblue,
  citecolor=mydarkblue,
  urlcolor=mydarkblue,
  pdftitle={When Does Flow Matching Identify the Coupling?},
  pdfauthor={Ruiyi Zhang, Xiaoxin Zheng},
  pdfsubject={Machine Learning Theory; Probability; Statistics},
  pdfkeywords={Flow Matching, Identifiability, Coupling, Stochastic Gradient Variance}
]{hyperref}
\usepackage[capitalize,noabbrev]{cleveref}

\allowdisplaybreaks[2]
\titleformat{\section}{\large\scshape\bfseries}{\thesection}{0.8em}{}
\titlespacing*{\section}{0pt}{16pt plus 3pt minus 2pt}{6pt plus 1pt}
\titleformat{\subsection}{\normalsize\bfseries}{\thesubsection}{0.7em}{}
\titlespacing*{\subsection}{0pt}{12pt plus 2pt minus 2pt}{4pt plus 1pt}
\titleformat{\paragraph}[runin]{\normalsize\bfseries}{}{0pt}{}[.]
\titlespacing*{\paragraph}{0pt}{8pt plus 2pt minus 1pt}{0.6em}

\setlist[enumerate]{leftmargin=1.8em, labelsep=0.5em, topsep=4pt, itemsep=4pt, parsep=0pt}
\setlist[itemize]{leftmargin=1.5em, labelsep=0.5em, topsep=4pt, itemsep=3pt, parsep=0pt}

\newtheoremstyle{arxivplain}
  {10pt plus 2pt minus 2pt}
  {10pt plus 2pt minus 2pt}
  {\itshape}
  {}
  {\bfseries}
  {.}
  {0.5em}
  {}

\theoremstyle{arxivplain}
\newtheorem{theorem}{Theorem}
\newtheorem{proposition}{Proposition}
\newtheorem{corollary}{Corollary}
\newtheorem{lemma}{Lemma}[section]

\newtheoremstyle{arxivremark}
  {10pt plus 2pt minus 2pt}
  {10pt plus 2pt minus 2pt}
  {\normalfont}
  {}
  {\bfseries}
  {.}
  {0.5em}
  {}

\theoremstyle{arxivremark}
\newtheorem{remark}{Remark}[section]

\newcommand{\R}{\mathbb{R}}
\newcommand{\C}{\mathbb{C}}
\newcommand{\N}{\mathbb{N}}

\newcommand{\E}{\mathbb{E}}
\newcommand{\Ind}{\mathbb{I}}
\newcommand{\Cov}{\operatorname{Cov}}
\newcommand{\Var}{\operatorname{Var}}
\newcommand{\Unif}{\mathrm{Unif}}
\newcommand{\diver}{\operatorname{div}}
\newcommand{\tr}{\operatorname{tr}}
\newcommand{\rank}{\operatorname{rank}}
\newcommand{\TV}{\mathrm{TV}}
\newcommand{\dif}{\mathrm{d}}
\newcommand{\dd}{\,\mathrm{d}}

\begin{document}
\addtocontents{toc}{\protect\setcounter{tocdepth}{-1}}

\noindent\rule{\linewidth}{0.75pt}
\vspace{10pt}

{\noindent\LARGE\scshape When Does Flow Matching Identify the Coupling?\par}

\vspace{14pt}
\noindent
\textbf{Ruiyi Zhang}\quad\textbf{Xiaoxin Zheng}\\
School of Mathematical Sciences, Beihang University, Beijing, China\\
\texttt{\{ruiyizhang, xiaoxinzheng\}@buaa.edu.cn}

\vspace{16pt}
\begin{center}
  {\normalsize\scshape Abstract}
\end{center}
\vspace{-4pt}
\begin{quote}
\small
Does a flow-matching objective determine the coupling used to train it?
In dimension $d \ge 2$, distinct straight-line couplings can share the exact same marginal path, target velocity, and population loss while eliminating, preserving, or amplifying stochastic gradient variance depending on model geometry.
We establish a sharp rank-$(d + 1)$ identifiability criterion for Gaussian couplings with a full-rank endpoint, and contrast it with finite discrete targets, where finite-snapshot uniqueness coexists with severe ill-conditioning away from the discrete endpoint and persistent variance gaps under target discretization.
On the optimization side, we characterize same-flow gradient-covariance shifts via divergence-free conditional stress and link smooth local perturbations to a Saint-Venant incompatibility operator on the model Jacobian kernel.
\end{quote}
\vspace{8pt}

\section{Introduction}\label{sec:intro}

Straight-line flow matching trains a jointly measurable velocity model $u_\theta : [0, 1] \times \R^d \to \R^d$ by minimizing \citep{lipman2023,liu2023,albergo2023}
\begin{equation}\label{eq:cfm_loss}
    \mathcal{L}_\gamma(\theta)
    := \E_{t,\, (X, Y) \sim \gamma}\!\left[\|u_\theta(t, Z_t) - (Y - X)\|^2\right],
\end{equation}
where $(X, Y) \sim \gamma \in \Pi(\mu, \nu)$ couples finite-second-moment distributions $\mu$ and $\nu$ on $\R^d$, $Z_t := (1 - t)X + tY$, and $t \sim \Unif[0, 1]$ is independent.
Let $\rho_t$ denote the law of $Z_t$ and take a jointly Borel measurable version of
\[
    u_t(z) := \E_\gamma[Y - X \mid Z_t = z].
\]

Although the marginal path, target velocity, and population objective $\mathcal{L}_\gamma$ depend on $\gamma$ solely through $(\rho_t, u_t)_{t \in [0, 1]}$, single-sample stochastic gradients depend directly on $\gamma$.
Thus the target flow observables and stochastic optimization carry different information structures: in dimension $d \ge 2$, distinct couplings can share $(\rho_t, u_t)_{t \in [0, 1]}$ and $\mathcal{L}_\gamma$ yet decrease, preserve, or amplify stochastic gradient variance depending on the model geometry.
We characterize when $(\rho_t, u_t)_{t \in [0, 1]}$ uniquely identifies $\gamma$, and when model architecture can perceive any remaining coupling freedom through stochastic gradient covariance.

Existing coupling methods, such as minibatch optimal transport and rectified flow, change the coupling to alter the velocity field and straighten trajectories \citep{pooladian2023,tong2024,liu2023}.
A separate line varies training dynamics for a fixed target flow via timestep schedules \citep{esser2024} or by curving conditional paths to reduce Jacobian-projected velocity variance \citep{tyurin2026}.
We study an orthogonal axis: fixing both straight-line interpolation and $(\rho_t, u_t)_{t \in [0, 1]}$, and characterizing the endpoint-coupling equivalence class itself.
When such same-flow couplings are non-unique, and how they shift gradient variance, to our knowledge remains open.

This identifiability boundary governs not only coupling freedom in optimization, but also inverse inference.
Both one-step distillation and multi-snapshot trajectory recovery depend on whether flow observables or marginal snapshots determine the underlying pairing.
Previously, \citet{korotin2025} established uniqueness in one dimension under exponential-moment assumptions and within the jointly Gaussian class, leaving two gaps open: multivariate non-Gaussian competitors and finite-sample discrete targets.

\textbf{Contributions.}\enspace
First (\cref{sec:continuous}, \cref{thm:continuous_gaussian}), finite third moments fix all joint moments through degree three, though not in general at degree four, and any density essentially bounded below by a positive constant on an open ball admits infinitely many non-Gaussian same-flow competitors.
For a jointly Gaussian coupling with a full-rank endpoint, uniqueness over $\Pi(\mu, \nu)$ holds if and only if $\rank\Cov((X, Y)) \le d + 1$, resolving the non-Gaussian competitor question of \citet{korotin2025} under a full-rank endpoint.

Second (\cref{sec:discrete}, \cref{thm:discrete_snapshots}), finite or countable support on either endpoint lets $(\rho_t)_{t \in [0, 1]}$ alone determine $\gamma$.
With known endpoints and one supported on $N \ge 2$ points, any $N - 1$ interior snapshots suffice (sharp in the worst case), yet on any $[0, t_0]$ ($t_0 < 1$) constant-separation couplings can remain super-exponentially close.

Finally (\cref{sec:variance,sec:nonlinear}, \cref{thm:gradient_cov}, \cref{cor:architecture}, \cref{prop:quantization_bridge}), we prove an exact gradient-covariance identity across same-flow couplings and link local variance-trace shifts to a Saint-Venant incompatibility operator on $\mathbf{J}_\theta \mathbf{J}_\theta^\top$.
Coordinate-decoupled models and output-bias blocks stay invariant, unshared output biases impose a positive floor when the integrated residual is nonzero, nonzero integrated incompatibility permits local reduction and amplification, and $L^4$-convergent target discretizations preserve a $\Theta(1)$ variance gap as marginal $W_2$ and loss gaps vanish; multi-step nonlinear training in $d = 8$ examines these effects across architectures, ODE sampling, and discretized targets.

\section{Same Flow, Different Optimization Noise}\label{sec:warmup}

Two different couplings can share the exact same population objective $\mathcal{L}_\gamma$ yet drive SGD to very different outcomes.
We first verify that $\mathcal{L}_\gamma$ depends only on $(\rho_t, u_t)_{t \in [0, 1]}$, then examine a two-dimensional Gaussian example where swapping same-flow couplings turns constant-stepsize SGD into exponential convergence for one model while quadrupling the stationary error floor for another.
(All proofs omitted from the main text appear in the appendix.)

For any coupling $\gamma \in \Pi(\mu, \nu)$, conditioning on $(t, Z_t)$ decomposes \eqref{eq:cfm_loss} as \citep{vincent2011,lipman2023}
\begin{equation}\label{eq:fm_decomp}
    \mathcal{L}_\gamma(\theta)
    = \int_0^1 \!\int_{\R^d} \|u_\theta(t, z) - u_t(z)\|^2 \,\rho_t(\dif z)\dd t
      + \int_0^1 \E_\gamma\!\left[\|Y - X - u_t(Z_t)\|^2\right]\dif t.
\end{equation}
By orthogonality of conditional expectation and the parallelogram law, for every $t \in [0, 1]$ the integrand of the second term satisfies
\begin{equation}\label{eq:parallelogram}
\begin{aligned}
    \E_\gamma\!\left[\|Y - X - u_t(Z_t)\|^2\right]
    ={}& \E_\gamma\!\left[\|Y - X\|^2\right] - \int_{\R^d} \|u_t(z)\|^2 \,\rho_t(\dif z), \\
    \E_\gamma\!\left[\|Y - X\|^2\right]
    ={}& 2\E_\mu\!\left[\|X\|^2\right] + 2\E_\nu\!\left[\|Y\|^2\right] - 4\E_{\rho_{1/2}}\!\left[\|Z_{1/2}\|^2\right].
\end{aligned}
\end{equation}
Thus both the regression term and the irreducible residual in \eqref{eq:fm_decomp} are completely fixed by $(\rho_t, u_t)_{t \in [0, 1]}$.
We call two couplings $\gamma, \tilde{\gamma} \in \Pi(\mu, \nu)$ \emph{same-flow} if they induce the same marginal $\rho_t$ for every $t \in [0, 1]$ and satisfy
\[
    \E_{\tilde{\gamma}}[Y - X \mid Z_t = z] = u_t(z)
\]
for $\rho_t$-almost every $z$.
Conversely, knowing the population functional $u \mapsto \mathcal{L}_\gamma(u)$ across all bounded Borel fields $u$ uniquely recovers $(\rho_t, u_t)_{t \in [0, 1]}$ (Appendix~\ref{app:prelim}, Lemma~\ref{lem:decomp}), so same-flow equivalence coincides with functional equivalence of the nonparametric objective and implies identical $\mathcal{L}_\gamma(\theta)$ and $\nabla \mathcal{L}_\gamma(\theta)$ wherever differentiable.

Consider now $\mu = \nu = \mathcal{N}(0, \mathbf{I}_2)$.
Compare the independent coupling $\gamma$ ($X \perp\!\!\!\perp Y$) with the random orthogonal coupling $\tilde{\gamma}$ constructed from $X \sim \mathcal{N}(0, \mathbf{I}_2)$ and an independent uniform sign $S \in \{-1, +1\}$ by setting
\begin{equation}\label{eq:rot_coupling}
    Y := S X^\perp, \qquad X^\perp := (-X_2, X_1)^\top.
\end{equation}
For either sign $S = +1$ or $S = -1$, the linear map $x \mapsto (1 - t)x \pm t x^\perp$ is an orthogonal transformation scaled by $\sqrt{(1 - t)^2 + t^2}$.
By rotational invariance of $\mathcal{N}(0, \mathbf{I}_2)$, both signs yield the identical conditional distribution
\[
    Z_t \sim \mathcal{N}\!\left(0,\, \bigl((1 - t)^2 + t^2\bigr)\mathbf{I}_2\right).
\]
Hence $Z_t$ is independent of $S$ and shares the exact same marginal path $\rho_t$ as the independent coupling.
Moreover, eliminating $X$ and $X^\perp$ from
\[
    Z_t = (1 - t)X + t S X^\perp\qquad\text{and}\qquad Z_t^\perp = (1 - t)X^\perp - t S X
\]
gives the identity
\begin{equation}\label{eq:vel_decomp_2d}
    Y - X = \frac{2t - 1}{(1 - t)^2 + t^2}\,Z_t + \frac{S}{(1 - t)^2 + t^2}\,Z_t^\perp.
\end{equation}
Since $S$ is independent of $Z_t$ with $\E[S] = 0$, taking conditional expectation given $Z_t$ yields
\[
    u_t(z) = \frac{2t - 1}{(1 - t)^2 + t^2}\,z,
\]
matching the independent coupling identically.
Thus $\gamma$ and $\tilde{\gamma}$ are same-flow couplings.
All their joint moments through degree three coincide (zero first and third moments, joint covariance $\mathbf{I}_4$), whereas at degree four $\E[(\det[X, Y])^2] = 2$ under $X \perp\!\!\!\perp Y$ and $\E[(\det[X, Y])^2] = \E[\|X\|^4] = 8$ under \eqref{eq:rot_coupling}.

Although $\gamma$ and $\tilde{\gamma}$ share the same flow and population loss, their conditional velocity covariances $\mathbf{D}_t(z) := \Cov(Y - X \mid Z_t = z)$ differ completely.
Under the independent coupling, the Gaussian conditional formula gives the isotropic covariance
\[
    \mathbf{D}_t(z) = \frac{\mathbf{I}_2}{(1 - t)^2 + t^2},
\]
whereas under the random orthogonal coupling \eqref{eq:rot_coupling}, \eqref{eq:vel_decomp_2d} and $S^2 = 1$ immediately yield the purely tangential covariance
\[
    \tilde{\mathbf{D}}_t(z) = \frac{z^\perp (z^\perp)^\top}{\bigl((1 - t)^2 + t^2\bigr)^2}.
\]
Both covariance fields have the exact same spatial average $\bigl((1 - t)^2 + t^2\bigr)^{-1}\mathbf{I}_2$, but $\tilde{\gamma}$ redirects the isotropic velocity noise into the tangential direction weighted by $\|z\|^2$.

\begin{table}[t]
\caption{Gradient-variance trace $\tr\Cov(\nabla \ell)$ at the unique minimizer (zero parameter, with $\theta = \operatorname{vec}(\mathbf{A})$ for the full-matrix model) on $\mathcal{N}(0, \mathbf{I}_2)$ for four linear parameterizations around the true velocity $u_t(z)$.}
\label{tab:linear_2d}
\vskip 0.08in
\begin{center}
\begin{small}
\renewcommand{\arraystretch}{1.18}
\begin{tabular}{@{}llcc@{}}
\toprule
Model & $u_\theta(t, z) - u_t(z)$ & Independent $\gamma$ & Orthogonal $\tilde{\gamma}$ \\
\midrule
Radial & $\theta z$ ($\theta \in \R$) & $8$ & $0$ \\
Tangential & $\theta z^\perp$ ($\theta \in \R$) & $8$ & $32$ \\
Diagonal & $(\theta_1 z_1, \theta_2 z_2)^\top$ & $8$ & $8$ \\
Full matrix & $\mathbf{A}z$ ($\mathbf{A} \in \R^{2 \times 2}$) & $16$ & $32$ \\
\bottomrule
\end{tabular}
\end{small}
\end{center}
\end{table}

This redistribution directly alters stochastic gradient covariance.
Write $\ell_\gamma(\theta) := \|u_\theta(t, Z_t) - (Y - X)\|^2$ for the single-sample loss.
\Cref{tab:linear_2d} summarizes the gradient-variance trace $\tr\Cov(\nabla \ell)$ at the unique minimizer $\theta = 0$ for four linear parameterizations around the true velocity $u_t$.
In the radial model, variance vanishes because tangential noise is orthogonal to the Jacobian ($z^\top z^\perp = 0$), whereas alignment in the tangential model quadruples it.
For the diagonal model, the full covariance shifts from $\operatorname{diag}(4, 4)$ to $\begin{psmallmatrix}4 & -4 \\ -4 & 4\end{psmallmatrix}$, preserving both per-coordinate variances and the trace while splitting eigenvalues from $(4, 4)$ to $(0, 8)$.
For the full-matrix model in general dimension $d \ge 2$, the equal-radius uniformly orthogonal coupling yields trace ratio $1 + 2/d$ relative to independence (Appendix~\ref{app:sec2}).

Moreover, running constant-stepsize SGD
\[
    \theta_{n + 1} = \theta_n - \eta \nabla \ell(\theta_n)
\]
with independent fresh samples and $\E[\theta_0^2] < \infty$ on the radial and tangential models yields the exact recursion
\begin{equation}\label{eq:sgd_2d}
    \E[\theta_{n + 1}^2]
    = \left(1 - \frac{16}{3}\eta + \frac{224}{15}\eta^2\right)\E[\theta_n^2] + \eta^2 V,
\end{equation}
which holds for every $\eta \in \R$ with identical contraction factor strictly in $(0, 1)$ precisely when $0 < \eta < 5/14$, because $\|z^\perp\|^2 = \|z\|^2$.
Under the independent coupling, $V = 8$ in both models.
Switching to \eqref{eq:rot_coupling} sets $V = 0$ for the radial model, giving exact exponential convergence to zero, and $V = 32$ for the tangential model, quadrupling the stationary mean-squared error floor.
Unlike \citet{tyurin2026}, which alters SGD rates by curving the conditional path for a fixed coupling, the straight-line interpolation itself remains strictly fixed here.

Notice that the same re-pairing that eliminates variance in the radial model amplifies it in the tangential and full-matrix models; in fact, any same-flow coupling attaining zero radial variance necessarily attains tangential variance $32 > 8$ (Appendix~\ref{app:sec2}), so no same-flow coupling is universally preferable independent of architecture.
This two-dimensional example is merely the simplest computable witness: the next three sections remove its Gaussian, singular-support, and linear-model restrictions by characterizing continuous couplings (\cref{sec:continuous}), discrete targets (\cref{sec:discrete}), and general differentiable models (\cref{sec:variance}), before testing multi-step nonlinear training in \cref{sec:nonlinear}.

\section{Continuous Couplings}\label{sec:continuous}

The two-dimensional example of \cref{sec:warmup} is no isolated coincidence.
Whenever $d \ge 2$, every density essentially bounded below by a positive constant on an open ball admits infinitely many same-flow competitors, and for jointly Gaussian couplings with at least one full-rank endpoint, uniqueness hinges sharply on the rank of the $2d \times 2d$ joint covariance matrix $\Cov((X, Y))$ of the stacked vector $(X, Y) \in \R^{2d}$.
Below we assume $\mu$ and $\nu$ have finite first moments; we say that $\gamma \in \Pi(\mu, \nu)$ is \emph{uniquely determined} by $(\rho_t, u_t)_{t \in [0, 1]}$ if no distinct coupling in $\Pi(\mu, \nu)$ is same-flow with $\gamma$.

\begin{theorem}\label{thm:continuous_gaussian}
\leavevmode
\begin{enumerate}
    \item[\textup{(i)}] Let $d \ge 2$.
    If $\mu$ and $\nu$ have finite third absolute moments, then all same-flow couplings in $\Pi(\mu, \nu)$ share identical joint moments of total degree at most three.
    Conversely, for any $u, v \in \R^d$, define the second-order mixed differential determinant operator
    \begin{equation}\label{eq:p_uv}
        P_{u,v}
        := \det\bigl([u, v]^\top [\nabla_x, \nabla_y]\bigr)
         = (u^\top \nabla_x)(v^\top \nabla_y) - (v^\top \nabla_x)(u^\top \nabla_y).
    \end{equation}
    If $\gamma \in \Pi(\mu, \nu)$ admits a Lebesgue density $f$ on $\R^{2d}$ bounded below almost everywhere by a positive constant on some nonempty open ball $B \subset \R^{2d}$, then for any linearly independent $u, v \in \R^d$ and $\psi \in C_c^\infty(B)$, whenever $|\varepsilon| > 0$ is sufficiently small, the perturbed density
\[
    \tilde{f}(x, y) := f(x, y) + \varepsilon\,P_{u,v}^2 \psi(x, y)
\]
defines a same-flow coupling in $\Pi(\mu, \nu)$.
    Such perturbations span an infinite-affine-dimensional family of non-Gaussian same-flow couplings, and when $\mu, \nu$ have finite fourth moments, fourth-order joint moments are not uniquely determined within this family.

    \item[\textup{(ii)}] Let $d \ge 1$, and let $\gamma \in \Pi(\mu, \nu)$ be a jointly Gaussian coupling on $\R^d \times \R^d$ with at least one full-rank endpoint ($\Cov(X) \succ \mathbf{0}$ or $\Cov(Y) \succ \mathbf{0}$).
    Then $\gamma$ is uniquely determined by $(\rho_t, u_t)_{t \in [0, 1]}$ among \emph{all} probability couplings in $\Pi(\mu, \nu)$ (not restricted to Gaussian couplings) if and only if
    \begin{equation}\label{eq:gauss_rank}
        \rank\Cov\bigl((X, Y)\bigr) \le d + 1.
    \end{equation}
    Whenever $\rank\Cov((X, Y)) \ge d + 2$, $\Pi(\mu, \nu)$ contains an infinite-affine-dimensional family of non-Gaussian same-flow couplings.
\end{enumerate}
\end{theorem}

When $d = 1$, $\Cov((X, Y))$ is $2 \times 2$, so \eqref{eq:gauss_rank} holds automatically \citep{korotin2025}.
When $d \ge 2$, for a nondegenerate Gaussian $X$ and an independent $\zeta \sim \mathcal{N}(0, 1)$, deterministic affine couplings $Y = \mathbf{T}X + b$ and rank-one perturbations $Y = \mathbf{T}X + b + \zeta w$ have joint covariance rank at most $d$ and $d + 1$, respectively, and are uniquely identified; by contrast, independent full-rank Gaussians have rank $2d \ge d + 2$ and fail uniqueness for all $d \ge 2$.

On the Fourier side, the role of $P_{u,v}^2$ is immediate.
Taking the Fourier transform of $P_{u,v}^2 \psi$ gives
\begin{equation}\label{eq:fourier_puv}
    \widehat{P_{u,v}^2 \psi}(\xi, \eta) = \bigl(\det([u, v]^\top [\xi, \eta])\bigr)^2 \widehat{\psi}(\xi, \eta).
\end{equation}
Both $\rho_t$ and the velocity flux $u_t \rho_t$ probe the joint characteristic function and its first derivatives solely along collinear frequencies $((1 - t)\xi, t\xi)$.
The determinant vanishes identically along this cone, squaring kills the first derivatives as well, and under finite fourth moments the perturbation alters fourth-order joint moments whenever $\int_B \psi \neq 0$; independently, \citet[Appendix~A.2]{zhang2026} notes the same squared mixed-determinant perturbation on independent standard Gaussians in the context of stochastic sampling.

The Gaussian threshold $d + 1$ in part~(ii) reflects a dimension count: same-flow equality fixes $\Cov((X, Y))$ and hence the common affine support of dimension $\rank\Cov((X, Y))$, while $(\rho_t)_{t \in [0, 1]}$ supplies only $d + 1$ parameters $(\xi, t) \in \R^d \times [0, 1]$.
When $\rank\Cov((X, Y)) \le d + 1$, projecting $((1 - t)\xi, t\xi)$ onto the corresponding subspace covers an open ball (under a full-rank endpoint) and real analyticity forces $\tilde{\gamma} = \gamma$; when $\rank\Cov((X, Y)) \ge d + 2$, the image has strictly smaller dimension, admitting an annihilating polynomial and non-Gaussian perturbations.

Within the Gaussian class, $u_0$ alone determines the coupling \citep{korotin2025}.
When $\rank\Cov((X, Y)) \ge d + 2$, non-Gaussian competitors match all moments through degree three: full-dimensional supports allow fourth-order differences, while singular supports can force higher minimal disagreement degrees (Appendix~\ref{app:thm1}).
For finite discrete targets, smooth densities disappear and uniqueness returns (\cref{sec:discrete}), though worst-case marginal recovery away from the discrete endpoint becomes severely ill-conditioned.

\section{Discrete Targets}\label{sec:discrete}

Once either endpoint becomes discrete, such as an empirical distribution supported on $N$ training samples, the continuous non-uniqueness of \cref{sec:continuous} reverses completely.
The coupling is then strictly unique from the marginal path alone, with no velocity observations and no moment assumptions.
Yet in the worst case, statistical conditioning away from the discrete endpoint can deteriorate rapidly with $N$.

\begin{theorem}\label{thm:discrete_snapshots}
Let $d \ge 1$, and let $\mu$ and $\nu$ be probability distributions on $\R^d$.
\begin{enumerate}
    \item[\textup{(i)}] If $\mu$ or $\nu$ is supported on a finite or countable set, then $\gamma \in \Pi(\mu, \nu)$ is uniquely determined by $(\rho_t)_{t \in [0, 1]}$.
    \item[\textup{(ii)}] Suppose $(\mu, \nu)$ are given and one of them is supported on \emph{exactly} $N \ge 2$ distinct points of positive mass:
    \begin{itemize}
        \item For any $N - 1$ distinct interior times $0 < t_1 < t_2 < \cdots < t_{N - 1} < 1$, the marginals $(\rho_{t_1}, \ldots, \rho_{t_{N - 1}})$ uniquely determine $\gamma \in \Pi(\mu, \nu)$.
        \item For every $N \ge 2$ and any prescribed $N - 2$ distinct interior times $0 < t_1 < t_2 < \cdots < t_{N - 2} < 1$, under
\[
    \mu = \mathcal{N}(0, \mathbf{I}_d)\qquad\text{and}\qquad \nu = \frac{1}{N}\sum_{k = 1}^{N} \delta_{(k - 1)e_1},
\]
where $e_1 = (1, 0, \ldots, 0)^\top \in \R^d$, there exist two distinct couplings in $\Pi(\mu, \nu)$ whose marginals $\rho_t$ coincide at $t = 0, t_1, \ldots, t_{N - 2}, 1$.
    \end{itemize}
\end{enumerate}
\end{theorem}

Write the discrete target and its conditional source slices as
\[
    \nu = \sum_{k = 1}^{N} w_k \delta_{y_k}\quad (w_k > 0)\qquad\text{and}\qquad \mu_k := \gamma(\cdot \mid Y = y_k).
\]
Taking characteristic functions of $Z_t = (1 - t)X + tY$ for $t \in [0, 1)$ yields, for every $\xi \in \R^d$,
\begin{equation}\label{eq:fourier_mixture}
    \widehat{\rho}_t\!\left(\frac{\xi}{1 - t}\right)
    = \sum_{k = 1}^{N} w_k \exp\!\left(i\,\frac{t}{1 - t}\,\xi \cdot y_k\right) \widehat{\mu}_k(\xi).
\end{equation}
Evaluating \eqref{eq:fourier_mixture} at $t = 0$ and $N - 1$ interior times $t_1, \ldots, t_{N - 1}$ forms an $N \times N$ linear system for $(w_k \widehat{\mu}_k(\xi))_{k = 1}^{N}$.
Its determinant is a real-analytic function of $\xi$ that does not vanish identically, so the matrix is invertible on a dense subset of $\R^d$ and continuity recovers every $\mu_k$.
With only $N - 2$ interior times, $N - 1$ equations leave a nontrivial kernel, and convolving $N - 1$ slope-matching two-point differences with one target-preserving difference yields distinct couplings matching at every prescribed snapshot.

Although $\gamma$ is strictly unique for every finite $N$, recovery from marginals can still be ill-conditioned.
Take the standard Gaussian source and the uniform distribution
\[
    \mu = \mathcal{N}(0, \mathbf{I}_d)\qquad\text{and}\qquad \nu = \frac{1}{N}\sum_{k = 1}^{N} \delta_{y_k}
\]
on any $N \ge 3$ distinct points $\{y_1, \ldots, y_N\} \subset [0, 1]e_1$.
There exist couplings $\gamma, \tilde{\gamma} \in \Pi(\mu, \nu)$ such that, for every fixed $t_0 \in (0, 1)$,
\begin{equation}\label{eq:bulk_decay}
    \|\gamma - \tilde{\gamma}\|_{\TV} = \Theta(1),
    \qquad
    \sup_{t \in [0, t_0]} \|\rho_t - \tilde{\rho}_t\|_{\TV}
    = O\!\biggl(\!\Bigl(\frac{\sqrt{\mathrm{e}}\, t_0}{(1 - t_0)\sqrt{N}}\Bigr)^{\!\lfloor \frac{N}{2} \rfloor}\biggr),
\end{equation}
with $\Theta(1)$ independent of $N$ and $d$, where $\|\cdot\|_{\TV}$ denotes total-variation distance.
The mechanism is high-order moment cancellation: one can assign weights in $[-1, 1]$ across the $N$ points whose moments of degrees $0, \ldots, \lfloor N / 2 \rfloor - 1$ cancel while at least half attain $\pm 1$, preserving a constant coupling distance while confining any non-negligible marginal discrepancy to the endpoint layer $1 - t = O(N^{-1/2})$ (heavily downweighted by mid-interval schedules such as logit-normal sampling; \citealp{esser2024}).
Distinguishing these constant-separation couplings from $M$ marginal draws sampled independently given hypothesis-independent observation times in $[0, t_0]$ therefore requires $M = \exp(\Omega(N \log N))$ samples.

Note that \eqref{eq:bulk_decay} concerns marginal-only inverse inference rather than paired-sample training (and $\|\rho_t - \tilde{\rho}_t\|_{\TV} \to \|\gamma - \tilde{\gamma}\|_{\TV}$ as $t \uparrow 1$); as a worst-case one-dimensional bound, it rules out distribution-free bulk recovery while leaving high-dimensional average-case rates open.
We next characterize how same-flow freedom shifts stochastic gradient covariance---and, in \cref{prop:quantization_bridge}, why discrete-target uniqueness does not erase these variance gaps under target discretization.

\section{Stochastic Gradient Covariance}\label{sec:variance}

We now answer the question left open by \cref{sec:warmup}: when same-flow couplings are non-unique, what determines whether gradient variance drops, stays unchanged, or grows?
The answer lies in the model's empirical neural tangent kernel $\mathbf{J}_\theta \mathbf{J}_\theta^\top$.
Same-flow re-pairing can only redistribute conditional velocity covariance in a divergence-free way, and whether that redistribution shifts the gradient-variance trace under local perturbations is governed by the Saint-Venant incompatibility of $\mathbf{J}_\theta \mathbf{J}_\theta^\top$.

Let $\mu$ and $\nu$ have finite second moments on $\R^d$.
Fix $\theta \in \R^p$, assume $u_\theta(t, z)$ is differentiable at $\theta$ with parameter Jacobian
\[
    \mathbf{J}_\theta(t, z) := \partial_\theta u_\theta(t, z) \in \R^{d \times p},
\]
and assume $u_\theta$ and $\mathbf{J}_\theta$ are jointly measurable in $(t, z)$.
The single-sample loss and stochastic gradient are
\begin{equation}\label{eq:sample_grad}
    \ell_\gamma(\theta) := \|u_\theta(t, Z_t) - (Y - X)\|^2,
    \qquad
    \nabla \ell_\gamma(\theta) = 2\,\mathbf{J}_\theta(t, Z_t)^\top \bigl(u_\theta(t, Z_t) - (Y - X)\bigr).
\end{equation}
The matrix field $\mathbf{J}_\theta(t, z)\mathbf{J}_\theta(t, z)^\top \in \R^{d \times d}$ is the diagonal output block of the model's empirical neural tangent kernel at $(t, z)$, measuring how parameter sharing couples gradient updates across output directions.
For a $C^2$ symmetric matrix field $\mathbf{M} : \R^d \to \R^{d \times d}$, write
\[
    \diver_z \diver_z(\mathbf{M}) := \sum_{i, j = 1}^{d} \partial_{z_i}\partial_{z_j} M_{ij},
\]
and for $u, v \in \R^d$ write the skew-symmetric matrix
\[
    u \wedge v := u v^\top - v u^\top \in \R^{d \times d}.
\]
Whenever $\mathbf{J}_\theta(t, \cdot) \in C^2(\R^d)$, define for any directions $u, v \in \R^d$ the sectional Saint-Venant incompatibility
\begin{equation}\label{eq:kappa_uv}
    \kappa_{u,v}(\theta; t, z)
    := \diver_z \diver_z \Bigl((u \wedge v)\,\mathbf{J}_\theta(t, z)\mathbf{J}_\theta(t, z)^\top (u \wedge v)^\top\Bigr).
\end{equation}
In linear elasticity, this operator characterizes when a symmetric tensor field is the symmetric gradient of a displacement field \citep{ciarlet2005}; in two dimensions with $(e_1, e_2)$, it expands directly to
\[
    \partial_{z_1}^2 K_{22} + \partial_{z_2}^2 K_{11} - 2\partial_{z_1}\partial_{z_2} K_{12},
\]
where $K_{ij}$ denotes the entries of $\mathbf{J}_\theta \mathbf{J}_\theta^\top$.

\begin{theorem}\label{thm:gradient_cov}
Let $\gamma \in \Pi(\mu, \nu)$ satisfy $\mathcal{L}_\gamma(\theta) < \infty$ and $\E\|\nabla \ell_\gamma(\theta)\|^2 < \infty$ at $\theta \in \R^p$.
\begin{enumerate}
    \item[\textup{(i)}] For any same-flow coupling $\tilde{\gamma} \in \Pi(\mu, \nu)$ with $\E\|\nabla \ell_{\tilde{\gamma}}(\theta)\|^2 < \infty$ and conditional velocity covariance $\tilde{\mathbf{D}}_t(z)$, we have
\[
    \mathcal{L}_\gamma(\theta) = \mathcal{L}_{\tilde{\gamma}}(\theta),\qquad \E[\nabla \ell_\gamma(\theta)] = \E[\nabla \ell_{\tilde{\gamma}}(\theta)],\quad\text{and}
\]
    \begin{equation}\label{eq:grad_cov_diff}
        \Cov\bigl(\nabla \ell_\gamma(\theta)\bigr) - \Cov\bigl(\nabla \ell_{\tilde{\gamma}}(\theta)\bigr)
        = 4 \int_0^1 \!\int_{\R^d} \mathbf{J}_\theta(t, z)^\top \bigl(\mathbf{D}_t(z) - \tilde{\mathbf{D}}_t(z)\bigr) \mathbf{J}_\theta(t, z)\,\rho_t(\dif z)\dd t.
    \end{equation}
    Moreover, for every $t \in [0, 1]$, the weighted covariance difference has zero integral and is distributionally divergence-free:
    \begin{equation}\label{eq:div_free}
        \int_{\R^d} \bigl(\mathbf{D}_t(z) - \tilde{\mathbf{D}}_t(z)\bigr)\,\rho_t(\dif z) = \mathbf{0},
        \qquad
        \diver_z \bigl((\mathbf{D}_t - \tilde{\mathbf{D}}_t)\rho_t\bigr) = 0.
    \end{equation}

    \item[\textup{(ii)}] Assume $\mu, \nu$ have finite $(2 + q)$-th absolute moments ($q \ge 0$).
    If for almost every $t \in [0, 1]$ there exist $C(t) < \infty$ and $\varphi_t \in C^1(\R^d, \R^d)$ satisfying
    \begin{equation}\label{eq:sym_grad}
        \|\varphi_t(z)\| \le C(t)\bigl(1 + \|z\|^{1 + q}\bigr),
        \qquad
        \mathbf{J}_\theta(t, z)\mathbf{J}_\theta(t, z)^\top
        = \frac{1}{2}\bigl(\partial_z \varphi_t(z) + \partial_z \varphi_t(z)^\top\bigr),
    \end{equation}
    then $\tr\Cov(\nabla \ell_{\tilde{\gamma}}(\theta)) = \tr\Cov(\nabla \ell_\gamma(\theta))$ across all same-flow couplings $\tilde{\gamma}$ with finite second gradient moment.

    \item[\textup{(iii)}] Let $d \ge 2$ and suppose $\mathbf{J}_\theta(t, \cdot) \in C^2(\R^d)$ with spatial derivatives through order two uniformly bounded on every compact subset of $[0, 1] \times \R^d$.
    If $\gamma$ has a density $f$ bounded below a.e.\ by a strictly positive constant on a nonempty open ball $B \subset \R^{2d}$, then for every perturbed coupling with density $\tilde{f} = f + \varepsilon\, P_{u,v}^2 \psi$ from \eqref{eq:p_uv} ($u, v \in \R^d$, $\psi \in C_c^\infty(B)$),
    \begin{equation}\label{eq:sv_duality}
        \tr\Cov\bigl(\nabla \ell_{\tilde{\gamma}}(\theta)\bigr) - \tr\Cov\bigl(\nabla \ell_\gamma(\theta)\bigr)
        = 8\varepsilon \int_0^1 \!\int_B \psi(x, y)\,\kappa_{u,v}\bigl(\theta; t, (1 - t)x + ty\bigr)\dd x\dd y\dd t.
    \end{equation}
    Hence, whenever
\[
    \int_0^1 \kappa_{u,v}(\theta; t, (1 - t)x + ty)\dd t \not\equiv 0
\]
on $B$ for some $u, v \in \R^d$, there exist same-flow perturbations $\tilde{f} = f + \varepsilon P_{u,v}^2\psi$ that strictly decrease and strictly increase $\tr\Cov(\nabla\ell(\theta))$.
\end{enumerate}
\end{theorem}

Under the hypotheses of \cref{thm:gradient_cov}(iii), for time-separable Jacobians
\[
    \mathbf{J}_\theta(t, z) = T(t)\mathbf{J}_{\mathrm{sp}}(z),
\]
where $\mathbf{J}_{\mathrm{sp}} \in C^2(\R^d)$ and $\int_0^1 T(t)^2\dd t > 0$, if $f$ is bounded below a.e.\ by a strictly positive constant on every compact subset of $\R^{2d}$, then \eqref{eq:sv_duality} also yields a sharp converse: all such local perturbations over arbitrary open balls $B \subset \R^{2d}$ preserve the variance trace if and only if $\kappa_{u,v}(\theta; t, z) \equiv 0$ for all $u, v \in \R^d$, equivalently
\[
    \mathbf{J}_{\mathrm{sp}}\mathbf{J}_{\mathrm{sp}}^\top = \frac{1}{2}(\partial_z \varphi + \partial_z \varphi^\top)
\]
for some $\varphi \in C^3(\R^d, \R^d)$, with no growth condition required on $\varphi$.

While the law-of-total-covariance projection behind \eqref{eq:grad_cov_diff} holds for any fixed-$(\rho_t, u_t)$ conditional-velocity modification \citep[Section~3.2]{tyurin2026}, straight-line endpoint couplings obey an additional conservation law: differentiating $u_t \rho_t$ yields
\[
    \partial_t(u_t \rho_t) + \diver_z((\mathbf{D}_t + u_t u_t^\top)\rho_t) = 0\quad\text{\citep{tsimpos2025}},
\]
forcing $(\mathbf{D}_t - \tilde{\mathbf{D}}_t)\rho_t$ to be divergence-free.
Pairing a divergence-free symmetric tensor with a symmetric gradient vanishes upon integration by parts, giving part~(ii), and integrating $\tilde{f} - f = \varepsilon\,P_{u,v}^2\psi$ by parts transfers the derivatives onto $\mathbf{J}_\theta\mathbf{J}_\theta^\top$ to produce \eqref{eq:sv_duality}.

Applying the zero-integral and divergence-free constraints of \cref{thm:gradient_cov}(i) to standard network architectures yields the following structural consequences.

\begin{corollary}\label{cor:architecture}
Under the assumptions of \cref{thm:gradient_cov}, let $\tilde{\gamma} \in \Pi(\mu, \nu)$ be any same-flow coupling with $\E\|\nabla \ell_{\tilde{\gamma}}(\theta)\|^2 < \infty$.
\begin{enumerate}
    \item[\textup{(i)}] \textbf{Coordinate-decoupled models.}\enspace If $d \ge 2$ and
    \[
        u_\theta(t, z) = \bigl(u_{1,\theta_1}(t, z_1), \ldots, u_{d,\theta_d}(t, z_d)\bigr)^\top
    \]
    has disjoint parameter blocks, then without growth assumptions every per-coordinate covariance block $\Cov(\nabla_{\theta_i}\ell)$ and the total variance trace stay strictly invariant across same-flow couplings (while cross-coordinate blocks $\Cov(\nabla_{\theta_i}\ell, \nabla_{\theta_j}\ell)$ may change).
    For $d = 1$, the full gradient covariance is invariant.

    \item[\textup{(ii)}] \textbf{Full-rank impossibility.}\enspace If on a positive-measure set of times $t \in [0, 1]$ both $\E_\gamma[\|Y - X - u_t(Z_t)\|^2] > 0$ and $\rank\mathbf{J}_\theta(t, z) = d$ for $\rho_t$-a.e.\ $z$, then no same-flow coupling achieves $\Cov(\nabla \ell_{\tilde{\gamma}}(\theta)) = \mathbf{0}$.

    \item[\textup{(iii)}] \textbf{Output-bias invariance and floor.}\enspace If $u_\theta(t, z) = \tilde{u}_w(t, z) + \mathbf{B}b$ for a $z$-independent matrix $\mathbf{B} \in \R^{d \times c}$ (covering unshared bias $\mathbf{B} = \mathbf{I}_d$ and broadcast channel biases), then $\Cov(\nabla_b \ell_{\tilde{\gamma}}(\theta))$ is strictly invariant across all same-flow couplings.
    When $\mathbf{B} = \mathbf{I}_d$ and
\[
    \int_0^1 \E_\gamma[\|Y - X - u_t(Z_t)\|^2]\dd t > 0,
\]
every same-flow coupling satisfies the universal floor
    \begin{equation}\label{eq:bias_floor}
        \tr\Cov\bigl(\nabla \ell_{\tilde{\gamma}}(\theta)\bigr)
        \ge 4 \int_0^1 \E_\gamma\!\left[\|Y - X - u_t(Z_t)\|^2\right]\dif t > 0.
    \end{equation}
\end{enumerate}
\end{corollary}

Returning to \cref{tab:linear_2d} of \cref{sec:warmup}, evaluating \eqref{eq:kappa_uv} gives $\kappa_{e_1, e_2} = -2, 0, +4, +6$ for the radial, diagonal, full-matrix, and tangential models---governing smooth local $P_{u,v}^2\psi$ shifts via \eqref{eq:sv_duality} and matching in sign the global shifts ($8 \to 0$, $8 \to 8$, $16 \to 32$, $8 \to 32$) to the singular plan \eqref{eq:rot_coupling} computed directly from \eqref{eq:grad_cov_diff}.
More generally, at a fixed $t$, any parameterization whose empirical neural tangent kernel $z \mapsto \mathbf{J}_\theta(t, z)\mathbf{J}_\theta(t, z)^\top$ is $C^2$ and fails to be a symmetric gradient, such as the full-matrix linear layer above, exhibits nonzero incompatibility $\kappa_{u,v}$.

A natural tension remains between \cref{sec:discrete} and \cref{sec:variance}: if finite empirical datasets are discrete and \cref{thm:discrete_snapshots} eliminates exact same-flow freedom, why does coupling freedom still matter for discrete targets?
The answer is that approximate marginal and objective equivalence does not imply approximate optimization equivalence.

\begin{proposition}\label{prop:quantization_bridge}
Let $\mu, \nu$ have finite fourth moments on $\R^d$, and let $\gamma, \tilde{\gamma} \in \Pi(\mu, \nu)$ be same-flow couplings.
Fix any measurable map from $\R^d$ into a set of at most $N$ points, write $Y_N$ for the resulting image of $Y$, and let $\gamma_N, \tilde{\gamma}_N$ denote the joint laws of $(X, Y_N)$ under $\gamma, \tilde{\gamma}$, with marginal paths $\rho_{t, N}, \tilde{\rho}_{t, N}$.
Then the $2$-Wasserstein distance satisfies
\begin{equation}\label{eq:quant_w2}
    \sup_{t \in [0, 1]} W_2(\rho_{t, N}, \tilde{\rho}_{t, N})
    \le 2\,\bigl(\E_\nu[\|Y - Y_N\|^2]\bigr)^{1/2}.
\end{equation}
Moreover, on any parameter set $\Theta \subset \R^p$ where $z \mapsto u_\theta(t, z)$ and $z \mapsto \mathbf{J}_\theta(t, z)$ are uniformly Lipschitz in $z$ across $(\theta, t) \in \Theta \times [0, 1]$ (the latter in Frobenius norm) with
\[
    \sup_{\theta \in \Theta,\, t \in [0, 1]} (\|u_\theta(t, 0)\| + \|\mathbf{J}_\theta(t, 0)\|_F) < \infty,
\]
there exists a constant $C < \infty$, independent of $N$ and the discretization whenever $\E_\nu[\|Y - Y_N\|^4] \le 1$, such that for every $\theta \in \Theta$,
\begin{equation}\label{eq:quant_gap}
\begin{aligned}
    \bigl|\mathcal{L}_{\gamma_N}(\theta) - \mathcal{L}_{\tilde{\gamma}_N}(\theta)\bigr|
    &\le C\,\bigl(\E_\nu[\|Y - Y_N\|^2]\bigr)^{1/2}, \\
    \bigl|\tr\Cov(\nabla \ell_{\gamma_N}(\theta)) - \tr\Cov(\nabla \ell_{\gamma}(\theta))\bigr|
    &\le C\,\bigl(\E_\nu[\|Y - Y_N\|^4]\bigr)^{1/4},
\end{aligned}
\end{equation}
and the same bound holds for $(\tilde{\gamma}_N, \tilde{\gamma})$.
\end{proposition}

Take any sequence of discretizations $Y_N$ using at most $N$ points with $\E_\nu[\|Y - Y_N\|^4] \to 0$ as $N \to \infty$; for instance, for fixed $d$, rounding $Y \sim \mathcal{N}(0, \mathbf{I}_d)$ onto a truncated uniform grid achieves
\[
    (\E_\nu[\|Y - Y_N\|^4])^{1/4} = O(N^{-1/d}\sqrt{\log N}).
\]
Whenever $\tr\Cov(\nabla \ell_\gamma(\theta)) \neq \tr\Cov(\nabla \ell_{\tilde{\gamma}}(\theta))$, as in \cref{tab:linear_2d}, \cref{prop:quantization_bridge} shows that $\gamma_N$ and $\tilde{\gamma}_N$ remain distinct for all large $N$ and therefore cannot be exact same-flow couplings by \cref{thm:discrete_snapshots}.
Nevertheless, their marginal paths become arbitrarily close in uniform-in-time $W_2$ distance and their population objectives converge uniformly on $\Theta$, while their gradient-variance gap stays $\Theta(1)$; note that \cref{prop:quantization_bridge} makes no claim about convergence of conditional velocity fields.
At the same time, for exact same-flow couplings, \cref{cor:architecture}(iii) and \eqref{eq:sv_duality} delineate clear structural boundaries: an unshared output bias imposes a positive variance floor whenever the integrated residual is nonzero, broadcast biases preserve their gradient covariance, and \eqref{eq:sv_duality} characterizes fixed-$\theta$ gradient-variance trace shifts rather than multi-step velocity risk or ODE pushforward quality, three levels we separate next.

\section{Nonlinear Networks}\label{sec:nonlinear}

\begin{figure}[t]
\begin{center}
\includegraphics[width=\textwidth]{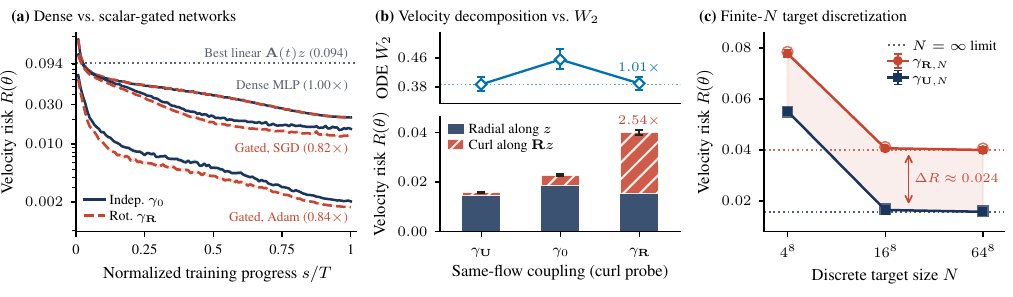}
\end{center}
\vskip -0.08in
\caption{Multi-step nonlinear training in $d = 8$ under identical population objectives ($95\%$ bootstrap intervals of across-seed arm means). \textbf{(a)} Velocity risk $R(\theta)$ across progress $s / T$ for dense and raw-input scalar-gated networks ($n = 64$). \textbf{(b)} Radial and curl components of $R(\theta)$ with 64-step Runge--Kutta pushforward $W_2$ on the radial curl probe ($n = 128$). \textbf{(c)} Finite-$N$ target discretization under equal updates (filled, error bars) and equal time (open).}
\label{fig:nonlinear_sameflow}
\end{figure}

To examine how single-step gradient-covariance differences behave across multi-step nonlinear training, adaptive coordinate rescaling, ODE sample generation, and discretized targets, we design an eight-dimensional setting whose target velocity is genuinely nonlinear yet admits closed-form same-flow couplings (derivations and full tables appear in Appendix~\ref{app:nonlinear}).
Set $d = 8$, let $\mu = \mathcal{N}(0, \mathbf{I}_8)$, and take the two-scale isotropic Gaussian mixture target
\[
    \nu = \tfrac{1}{2}\mathcal{N}(0, \tfrac{1}{4}\mathbf{I}_8) + \tfrac{1}{2}\mathcal{N}(0, \tfrac{9}{4}\mathbf{I}_8).
\]
On each four-coordinate block of $\R^8 = \R^4 \oplus \R^4$, define two orthogonal skew-symmetric rotations by
\[
    \mathbf{R}(z_1, z_2, z_3, z_4) := (-z_2, z_1, -z_4, z_3),
    \qquad
    \mathbf{U}(z_1, z_2, z_3, z_4) := (-z_3, z_4, z_1, -z_2),
\]
which satisfy $\mathbf{R}^2 = \mathbf{U}^2 = -\mathbf{I}_8$ and $\mathbf{R}\mathbf{U} = -\mathbf{U}\mathbf{R}$, so that $z$, $\mathbf{R}z$, and $\mathbf{U}z$ are pairwise orthogonal everywhere.
Drawing independent $X, G \sim \mathcal{N}(0, \mathbf{I}_8)$, scale $\sigma \sim \Unif\{\tfrac{1}{2}, \tfrac{3}{2}\}$, and sign $S \sim \Unif\{-1, +1\}$, we compare three positive-density couplings in $\Pi(\mu, \nu)$:
\begin{equation}\label{eq:nonlinear_couplings}
    \gamma_0:\; Y = \sigma G,
    \qquad
    \gamma_{\mathbf{R}}:\; Y = \sigma\bigl(\tfrac{\sqrt{3}}{2} S \mathbf{R} X + \tfrac{1}{2} G\bigr),
    \qquad
    \gamma_{\mathbf{U}}:\; Y = \sigma\bigl(\tfrac{\sqrt{3}}{2} S \mathbf{U} X + \tfrac{1}{2} G\bigr).
\end{equation}
Conditioned on $\sigma$ and $S$, the interpolant $Z_t = (1 - t)X + tY$ is centered Gaussian with covariance $((1 - t)^2 + t^2\sigma^2)\mathbf{I}_8$ under all three plans, and averaging over $S$ cancels the skew-symmetric drift.
All three couplings are therefore exact same-flow plans sharing the same radially nonlinear target velocity $u_t(z)$.
Because the mixture posterior shifts nonlinearly with $\|z\|$, every time-dependent linear predictor $\mathbf{A}(t)z$ faces a strict lower bound on per-dimension velocity risk:
\begin{equation}\label{eq:vel_risk_bound}
    R(\theta) := \frac{1}{8}\E_{t, Z_t}\!\left[\|u_\theta(t, Z_t) - u_t(Z_t)\|^2\right] \ge 0.0943.
\end{equation}

How different architectures respond to these couplings is governed by the spatial structure of $\mathbf{J}_\theta \mathbf{J}_\theta^\top$.
Consider scalar-gated vector fields $u_\theta(t, z) = f_\theta(t, z) z$, a common building block in equivariant particle flows \citep{klein2023}, alongside the curl-augmented probe
\[
    u_\theta(t, z) = f_\theta(t, z) z + g_\theta(t, z)\mathbf{R} z,
\]
where $f_\theta, g_\theta : [0, 1] \times \R^8 \to \R$ are smooth subnetworks taking raw coordinates.
Radial parameter sharing through scalar gating yields Saint-Venant incompatibility
\[
    \kappa_{e_1, e_3}(\theta; t, 0) = -2\|\nabla_\theta f_\theta(t, 0)\|^2
\]
at the origin ($< 0$ whenever $\nabla_\theta f_\theta(t, 0) \neq 0$).
Globally, at every $\theta$ with finite population loss and finite second gradient moments across all three plans, \cref{thm:gradient_cov}(i) and the pairwise orthogonality of $z, \mathbf{R}z, \mathbf{U}z$ yield exact positive semidefinite orderings for the pure scalar-gated model (first line) and the curl-augmented probe (second line):
\begin{equation}\label{eq:nonlinear_psd}
\begin{aligned}
    \Cov\bigl(\nabla \ell_{\gamma_0}(\theta)\bigr) - \Cov\bigl(\nabla \ell_{\gamma_{\mathbf{R}}}(\theta)\bigr)
    ={}& 3\,\E\!\left[\frac{\sigma^2 \|Z_t\|^2}{(1 - t)^2 + t^2\sigma^2}\,\nabla_\theta f_\theta(t, Z_t)\,\nabla_\theta f_\theta(t, Z_t)^\top\right] \succeq \mathbf{0}, \\
    \Cov\bigl(\nabla \ell_{\gamma_{\mathbf{R}}}(\theta)\bigr) - \Cov\bigl(\nabla \ell_{\gamma_{\mathbf{U}}}(\theta)\bigr)
    ={}& 3\,\E\!\left[\frac{\sigma^2 \|Z_t\|^4}{\bigl((1 - t)^2 + t^2\sigma^2\bigr)^2}\,\nabla_\theta g_\theta(t, Z_t)\,\nabla_\theta g_\theta(t, Z_t)^\top\right] \succeq \mathbf{0}.
\end{aligned}
\end{equation}
In contrast, when a network ends in an unconstrained dense linear readout $u_\theta(t, z) = \mathbf{W}\psi_\phi(t, z) + b$ over hidden features $\psi_\phi(t, z) \in \R^m$, the output parameters $(\mathbf{W}, b)$ contribute the spatially isotropic block $(1 + \|\psi_\phi(t, z)\|^2)\mathbf{I}_8$ to $\mathbf{J}_\theta \mathbf{J}_\theta^\top$.
Because
\[
    \tr\mathbf{D}_t^{\gamma_{\mathbf{R}}}(z) = \tr\mathbf{D}_t^{\gamma_{\mathbf{U}}}(z)\quad\text{pointwise}
\]
and $\tr(\mathbf{D}_t^{\gamma_0} - \mathbf{D}_t^{\gamma_{\mathbf{R}}})$ integrates to zero against $\rho_t$, this output-trace contribution cancels identically between $\gamma_{\mathbf{R}}$ and $\gamma_{\mathbf{U}}$ while its bias part cancels across all three plans, leaving only feature-norm radial weighting between $\gamma_0$ and $\gamma_{\mathbf{R}}$ without aligning updates along $z$ or $\mathbf{R}z$.

We train each architecture from paired initializations under matched random streams, prespecifying equal-update velocity risk $R(\theta)$ across six primary contrasts alongside secondary equal-time, 64-step Runge--Kutta pushforward ($W_2$, $\mathrm{SW}_2$), and directional diagnostics.
As shown in \cref{fig:nonlinear_sameflow}(a), all three plotted families train well below $0.094$, yet network geometry separates their trajectories.
On unconstrained two-layer $\tanh$ dense MLPs trained with Adam to $R(\theta) \approx 0.022$, aggregate equal-update curves overlap, with $\gamma_{\mathbf{R}} / \gamma_0 = 1.000$ in \cref{fig:nonlinear_sameflow}(a) and prespecified averaged rotational ratios of $1.004$ under equal updates and $1.033$ under equal time \citep{bertrand2025}.
An exploratory directional split still detects $8.5\%$ higher error along $\mathbf{R}z$ under $\gamma_{\mathbf{R}}$ than under $\gamma_{\mathbf{U}}$ ($95\%$ CI $[1.071, 1.099]$, $61/64$ seeds), masked by the remaining directions.
Coordinate-decoupled networks under Adam likewise stay within $0.01\%$ in tail-average equal-update risk ($0.9999$, equal-time $1.001$), consistent with \cref{cor:architecture}(i).
By contrast, on raw-input two-layer $\tanh$ scalar-gated networks $u_\theta(t, z) = f_\theta(t, z)z$ receiving only $(t, z)$, switching from $\gamma_0$ to $\gamma_{\mathbf{R}}$ lowers SGD velocity risk by $17.6\%$ (ratio $0.824$, equal-time $0.859$) and ODE $\mathrm{SW}_2$ by $18.3\%$ (ratio $0.817$, equal-time $0.871$), matching the behavior of radial equivariant models.
Under Adam, velocity risk still drops by $15.6\%$ (ratio $0.844$, equal-time $0.891$) at $R(\theta) \approx 0.0019$, while $\mathrm{SW}_2$ ($0.0248$ vs.\ $0.0259$, ratio $0.956$) approaches the finite-sample baseline $0.0213$.

Shifts in velocity-regression error need not carry over proportionally to generated marginals.
Comparing $\gamma_{\mathbf{U}}$ and $\gamma_{\mathbf{R}}$ on the radial curl probe $f_\theta(t, \|z\|^2)z + g_\theta(t, \|z\|^2)\mathbf{R}z$ (equivariant under the commutant of $\mathbf{R}$ in $O(8)$), \cref{fig:nonlinear_sameflow}(b) decomposes $R(\theta)$ alongside eight-dimensional ODE pushforward $W_2$.
Under $\gamma_{\mathbf{R}}$, pairing noise aligns with $\mathbf{R}z$, expanding curl error nearly $23$-fold and total tail-average $R(\theta)$ to $2.54\times$ that of $\gamma_{\mathbf{U}}$ ($2.31\times$ at the terminal checkpoint), with $97.6\%$ of the excess along $\mathbf{R}z$.
Yet terminal pushforward $W_2$ changes by only $0.7\%$ ($1.007$, $95\%$ CI $[0.978, 1.038]$), tracking the shared radial fit.
For bounded smooth radial $f_\theta, g_\theta$,
\[
    \diver_z(\rho(z) g_\theta(t, \|z\|^2) \mathbf{R}z) = 0
\]
holds distributionally for every radial $\rho$: tangential drift rotates shells without radial flux, leaving the $t = 1$ marginal fixed by $f_\theta$.

Finally, \cref{fig:nonlinear_sameflow}(c) tests how \cref{thm:discrete_snapshots} and \cref{prop:quantization_bridge} interact under target discretization $Y_N$ onto $N = m^8$ grid points.
On the radial curl probe, the bounded radial feature satisfies the uniform spatial Lipschitz hypothesis of \cref{prop:quantization_bridge} on compact parameter sets, and the curl bias enforces $\|\nabla_\theta g_\theta\|^2 \ge 1$, yielding a continuous variance-trace gap at least $300$ ($4.6875$ normalized) in \eqref{eq:nonlinear_psd}.
Signed-permutation symmetry keeps
\[
    \mathcal{L}_{\gamma_{\mathbf{R}, N}}(\theta) = \mathcal{L}_{\gamma_{\mathbf{U}, N}}(\theta)
\]
while breaking same-flow equivalence in $\Pi(\mu, \nu_N)$.
Across $N = 4^8, 16^8, 64^8$, initial variance-trace gaps converge to the continuous limit ($25.7, 16.1, 15.3 \to 15.2$; Table~\ref{tab:quant_diagnostics}), and multi-step risk gaps persist at $\Delta R \approx 0.0227\text{--}0.0242$ under equal updates and $0.0235\text{--}0.0245$ under equal time (compared with $0.0242$ and $0.0246$ at $N = \infty$).

\section{Related Work}\label{sec:related}

Straight-line flow matching and stochastic interpolants \citep{lipman2024,albergo2025} sit alongside score-based and probability-flow ODE models \citep{song2019,ho2020,song2021}, rooted in optimal transport displacement interpolation \citep{mccann1997,villani2009,santambrogio2015}.
While the continuity-equation superposition principle represents flows via integral-curve measures \citep{ambrosio2008}, distinct straight-line endpoint couplings can still share $(\rho_t, u_t)$.
\citet{tsimpos2025} linked straight-line acceleration to conditional covariance stress, underlying \eqref{eq:div_free}; \citet{korotin2025} posed inverse flow matching (motivated by distillation; \citealp{huang2024}) and proved uniqueness in $d = 1$ under exponential moments and within Gaussian plans, while \citet[Appendix~A.2]{zhang2026} noted a local squared mixed-determinant non-Gaussian perturbation of independent standard Gaussians when analyzing stochastic sampling drift.
\Cref{thm:continuous_gaussian,thm:discrete_snapshots} resolve identifiability across general positive densities, arbitrary Gaussians with a full-rank endpoint via the sharp rank-$(d + 1)$ criterion, and finite discrete targets.

Minibatch optimal transport \citep{pooladian2023,tong2024,chen2026,han2026}, equivariant couplings \citep{klein2023}, rectified reflow \citep{liu2022,liu2023,bansal2025,hertrich2025}, curvature minimization \citep{lee2023}, and Schr\"odinger bridges \citep{debortoli2021,shi2023} alter couplings or paths to modify $u_t$ (even when matching initial loss; \citealp{han2026}).
For fixed target flows, prior work studies timestep schedules \citep{karras2022,esser2024}, variance diagnostics and target-denoising sensitivity \citep{reu2025,bertrand2025}, control variates \citep{jeha2024,yang2026}, paired-time consistency \citep{maduabuchi2026}, and preconditioning \citep{ahamed2026}; closest to \cref{sec:variance}, \citet{tyurin2026} decomposes fixed-$(\rho_t, u_t)$ gradient variance and optimizes conditional paths, whereas \cref{thm:gradient_cov,cor:architecture} fix straight-line paths to characterize endpoint-coupling invariants and Saint-Venant shifts.
Finally, \cref{sec:discrete} complements projection tomography and mixture identifiability \citep{renyi1952,heppes1956,belisle1997,cuesta2007,yakowitz1968}, while the moment cancellation in \eqref{eq:bulk_decay} parallels supersmooth deconvolution and Gaussian-mixture lower bounds \citep{fan1991,wu2020}.

\section{Conclusion}\label{sec:conclusion}

We characterized the distinct information structures governing flow-matching objectives and their stochastic optimization: the sharp rank-$(d + 1)$ Gaussian identifiability threshold, the $N - 1$ interior-snapshot threshold and bulk super-exponential ill-conditioning for $N$-point targets, the Saint-Venant incompatibility duality on $\mathbf{J}_\theta \mathbf{J}_\theta^\top$, and persistent $\Theta(1)$ variance gaps under $L^4$-convergent target discretization, together with multi-step nonlinear evidence separating scalar-gated gains, aggregate equal-update dense-readout insensitivity, and divergence-free curl decoupling.
Three limitations remain: (i) our analysis fixes straight-line interpolation rather than noisy interpolants \citep{albergo2025} or curved paths \citep{tyurin2026}; (ii) \cref{thm:continuous_gaussian}(ii) requires at least one full-rank Gaussian endpoint, and \eqref{eq:bulk_decay} is a worst-case one-dimensional bound rather than an average-case high-dimensional rate; and (iii) \cref{thm:gradient_cov} is local at fixed $\theta$ (with closed-form multi-step recursions in \cref{sec:warmup} for linear models and $d = 8$ empirical evidence in \cref{sec:nonlinear}), leaving general nonlinear multi-step convergence theory open.

\noindent\textbf{Use of Generative AI.} The authors used generative AI for research and writing. They take full responsibility for this paper.

{\small
\setlength{\bibsep}{4pt plus 1pt}
\bibliographystyle{plainnat}
\bibliography{references}
}

\newpage
\appendix

\setlength{\jot}{6.5pt}
\addtocontents{toc}{\protect\setcounter{tocdepth}{2}}
\renewcommand{\contentsname}{Appendix Contents}
{\setlength{\parskip}{3.5pt}\tableofcontents}
\newpage

\section{Table of Notations and Conventions}\label{app:notation}

Table~\ref{tab:notations} summarizes the notation used throughout the main text and appendix.
All equation, table, theorem, corollary, and proposition references match the numbering of the main text.

\begin{table}[h]
\caption{Summary of notation used throughout the paper and appendix.}
\label{tab:notations}
\vskip 0.12in
\begin{center}
\renewcommand{\arraystretch}{1.26}
\begin{tabular}{@{}ll@{}}
\toprule
Notation & Description \\
\midrule
$d, p$ & Data dimension and parameter dimension ($\theta \in \R^p$). \\
$\mu, \nu$ & Source and target probability distributions on $\R^d$. \\
$\Pi(\mu, \nu)$ & Set of couplings on $\R^d \times \R^d$ with marginals $\mu$ and $\nu$. \\
$\gamma, \tilde{\gamma}$ & Couplings in $\Pi(\mu, \nu)$, with pairs $(X, Y) \sim \gamma$ or $\tilde{\gamma}$. \\
$t, Z_t, \rho_t$ & Time $t \in [0, 1]$, straight-line interpolant $Z_t := (1 - t)X + tY$, and its law $\rho_t$. \\
$u_t(z)$ & Conditional mean velocity field $\E_\gamma[Y - X \mid Z_t = z]$. \\
$\mathbf{D}_t(z), \tilde{\mathbf{D}}_t(z)$ & Conditional velocity covariance $\Cov(Y - X \mid Z_t = z)$ under $\gamma$ and $\tilde{\gamma}$. \\
$u_\theta(t, z), \mathbf{J}_\theta(t, z)$ & Velocity model and its parameter Jacobian $\partial_\theta u_\theta(t, z) \in \R^{d \times p}$. \\
$\mathcal{L}_\gamma(\theta), \ell_\gamma(\theta)$ & Population objective and single-sample loss $\|u_\theta(t, Z_t) - (Y - X)\|^2$. \\
$x^\perp, S$ & Quarter-turn $(-x_2, x_1)^\top$ in $\R^2$ and independent sign $S \sim \Unif\{-1, +1\}$. \\
$P_{u,v}$ & Mixed differential determinant operator $\det([u, v]^\top [\nabla_x, \nabla_y])$. \\
$u \wedge v$ & Skew-symmetric matrix $u v^\top - v u^\top \in \R^{d \times d}$. \\
$\diver_z, \diver_z \diver_z$ & Spatial divergence and double divergence $\sum_{i, j = 1}^{d} \partial_{z_i}\partial_{z_j} M_{ij}$. \\
$\kappa_{u,v}(\theta; t, z)$ & Sectional Saint-Venant incompatibility of $\mathbf{J}_\theta(t, z)\mathbf{J}_\theta(t, z)^\top$. \\
$Y_N, \gamma_N, \rho_{t, N}$ & Image of $Y$ in at most $N$ points, joint law of $(X, Y_N)$, and its marginal path. \\
$\mathbf{R}, \mathbf{U}$ & Orthogonal skew-symmetric block rotations on $\R^8 = \R^4 \oplus \R^4$ ($\mathbf{R}\mathbf{U} = -\mathbf{U}\mathbf{R}$). \\
$R(\theta), \mathrm{SW}_2$ & Per-dimension velocity risk $\frac{1}{d}\E_{t, Z_t}[\|u_\theta(t, Z_t) - u_t(Z_t)\|^2]$ and sliced $2$-Wasserstein distance. \\
$\|\cdot\|, \|\cdot\|_F, \|\cdot\|_{L^r}$ & Euclidean vector norm, Frobenius matrix norm, and $L^r$ norm $(\E[\|\cdot\|^r])^{1/r}$. \\
$\|\cdot\|_{\TV}, W_2$ & Total-variation distance and $2$-Wasserstein distance between probability measures. \\
$\widehat{\mu}(\xi)$ & Positive-sign Fourier transform of a finite Borel measure $\mu$. \\
$X \perp\!\!\!\perp Y$ & Statistical independence of random vectors $X$ and $Y$. \\
$O(\cdot), \Omega(\cdot), \Theta(\cdot)$ & Standard asymptotic order notation. \\
\bottomrule
\end{tabular}
\end{center}
\end{table}

\paragraph{Conventions.}
Throughout the appendix, we adopt three standing conventions:
\begin{enumerate}
    \item \emph{Fourier transform.} For any finite scalar or vector Borel measure $\mu$ on $\R^d$, we use the positive-sign convention
    \[
        \widehat{\mu}(\xi)
        := \int_{\R^d} \mathrm{e}^{i\xi \cdot x}\,\mu(\dif x),
        \qquad \xi \in \R^d,
    \]
    and analogously on $\R^{2d}$ with frequency variables $(\xi, \eta) \in \R^d \times \R^d$.

    \item \emph{Total-variation distance.} For any two probability measures $P, Q$ on a measurable space, we define
    \[
        \|P - Q\|_{\TV}
        := \sup_{E} \bigl|P(E) - Q(E)\bigr|,
    \]
    where the supremum runs over all measurable sets $E$.
    Whenever $P$ and $Q$ admit densities $p$ and $q$ with respect to a common dominating measure $\lambda$, this coincides with the half-$L^1$ norm:
    \[
        \|P - Q\|_{\TV}
        = \frac{1}{2}\int |p - q|\dd\lambda.
    \]

    \item \emph{Measurability.} We work with jointly Borel measurable versions of the conditional moment fields $(t, z) \mapsto u_t(z)$ and $(t, z) \mapsto \mathbf{D}_t(z)$, constructed for every fixed $t \in [0, 1]$ via dyadic cell differentiation of
\[
    \frac{\E_\gamma[(Y - X)\Ind_{C_n(z)}(Z_t)]}{\rho_t(C_n(z))}\qquad\text{and}\qquad \frac{\E_\gamma[(Y - X)(Y - X)^\top \Ind_{C_n(z)}(Z_t)]}{\rho_t(C_n(z))}
\]
and understood $\rho_t$-a.e.\ at each $t \in [0, 1]$.
    The velocity model $u_\theta$ (and its parameter Jacobian $\mathbf{J}_\theta$, wherever differentiability at $\theta$ is assumed) is jointly Borel measurable in $(t, z)$.
\end{enumerate}

\newpage
\section{Preliminaries}\label{app:prelim}

This section collects four self-contained auxiliary lemmas that are used repeatedly in the proofs of Sections~\ref{sec:warmup}--\ref{sec:variance}: the population objective decomposition (Lemma~\ref{lem:decomp}), the Fourier characterization of straight-line marginals and velocity flux (Lemma~\ref{lem:fourier_flux}), the Eulerian momentum balance and divergence-free stress constraint (Lemma~\ref{lem:stress}), and the algebraic structure of the sectional Saint-Venant operator (Lemma~\ref{lem:sv_algebra}).

\begin{lemma}[Objective decomposition and loss invariance]\label{lem:decomp}
Let $\mu$ and $\nu$ have finite second moments on $\R^d$, and let $\gamma \in \Pi(\mu, \nu)$.
Then the decomposition \eqref{eq:fm_decomp} holds in $[0, \infty]$:
\[
    \mathcal{L}_\gamma(\theta)
    = \int_0^1 \int_{\R^d} \|u_\theta(t, z) - u_t(z)\|^2 \,\rho_t(\dif z)\dd t
      + \int_0^1 \E_\gamma\!\left[\|Y - X - u_t(Z_t)\|^2\right]\dif t,
\]
and for every $t \in [0, 1]$ the irreducible residual satisfies \eqref{eq:parallelogram}:
\begin{align*}
    \E_\gamma\!\left[\|Y - X - u_t(Z_t)\|^2\right]
    ={}& \E_\gamma\!\left[\|Y - X\|^2\right]
         - \int_{\R^d} \|u_t(z)\|^2 \,\rho_t(\dif z), \\
    \E_\gamma\!\left[\|Y - X\|^2\right]
    ={}& 2\E_\mu\!\left[\|X\|^2\right]
         + 2\E_\nu\!\left[\|Y\|^2\right]
         - 4\E_{\rho_{1/2}}\!\left[\|Z_{1/2}\|^2\right].
\end{align*}
In particular, any two same-flow couplings $\gamma, \tilde{\gamma} \in \Pi(\mu, \nu)$ induce the exact same population objective $\mathcal{L}_\gamma(\theta) = \mathcal{L}_{\tilde{\gamma}}(\theta)$ and the same population gradient $\nabla \mathcal{L}_\gamma(\theta)$ wherever this objective is differentiable.
Conversely, if $\gamma, \tilde{\gamma} \in \Pi(\mu, \nu)$ induce the same nonparametric population functional
\[
    u \mapsto \mathcal{L}_\gamma(u) := \E_{t, (X, Y) \sim \gamma}[\|u(t, Z_t) - (Y - X)\|^2]
\]
over all bounded Borel measurable fields $u : [0, 1] \times \R^d \to \R^d$, then $\gamma$ and $\tilde{\gamma}$ are same-flow.
\end{lemma}

\begin{proof}
For every $t \in [0, 1]$, conditional Jensen's inequality and the elementary bound $\|Y - X\|^2 \le 2\|X\|^2 + 2\|Y\|^2$ give
\[
    \E_\gamma\!\left[\|Y - X - u_t(Z_t)\|^2\right]
    \le \E_\gamma\!\left[\|Y - X\|^2\right]
    \le 2\E_\mu\!\left[\|X\|^2\right] + 2\E_\nu\!\left[\|Y\|^2\right] < \infty.
\]
If $\mathcal{L}_\gamma(\theta) = \infty$, then the regression integral must also be infinite (otherwise the triangle inequality would force $\mathcal{L}_\gamma(\theta) < \infty$), so \eqref{eq:fm_decomp} holds with both sides equal to $\infty$.

Assume now $\mathcal{L}_\gamma(\theta) < \infty$.
By the triangle inequality,
\[
    \int_0^1 \int_{\R^d} \|u_\theta(t, z) - u_t(z)\|^2 \,\rho_t(\dif z)\dd t
    \le 2\mathcal{L}_\gamma(\theta)
        + 2\int_0^1 \E_\gamma\!\left[\|Y - X - u_t(Z_t)\|^2\right]\dif t
    < \infty.
\]
Hence the cross term $(u_\theta(t, Z_t) - u_t(Z_t)) \cdot (u_t(Z_t) - (Y - X))$ is integrable by Cauchy--Schwarz.
Splitting the residual as
\[
    u_\theta(t, Z_t) - (Y - X)
    = \bigl(u_\theta(t, Z_t) - u_t(Z_t)\bigr) + \bigl(u_t(Z_t) - (Y - X)\bigr)
\]
and applying Fubini's theorem together with the tower property gives
\[
    \E\!\left[\bigl(u_\theta(t, Z_t) - u_t(Z_t)\bigr) \cdot \bigl(u_t(Z_t) - (Y - X)\bigr)\right]
    = \int_0^1 \E_\gamma\!\left[\bigl(u_\theta(t, Z_t) - u_t(Z_t)\bigr) \cdot \E_\gamma\bigl[u_t(Z_t) - (Y - X) \mid Z_t\bigr]\right]\dif t
    = 0,
\]
which establishes \eqref{eq:fm_decomp}.

Next, expanding $\|Y - X - u_t(Z_t)\|^2$ and taking expectation conditional on $Z_t$ yields
\[
    \E_\gamma\bigl[\|Y - X - u_t(Z_t)\|^2\bigr]
    = \E_\gamma\bigl[\|Y - X\|^2 - 2(Y - X) \cdot u_t(Z_t) + \|u_t(Z_t)\|^2\bigr]
    = \E_\gamma\bigl[\|Y - X\|^2\bigr] - \int_{\R^d} \|u_t(z)\|^2\,\rho_t(\dif z).
\]
Finally, since $Z_{1/2} = \frac{1}{2}(X + Y)$, the parallelogram identity
\[
    \|Y - X\|^2 + \|Y + X\|^2 = 2\|X\|^2 + 2\|Y\|^2
\]
yields the second identity of \eqref{eq:parallelogram}.
Every term on the right-hand sides depends on $\gamma$ solely through $(\rho_t, u_t)_{t \in [0, 1]}$, establishing the forward implication.

For the converse, assume $\mathcal{L}_\gamma(u) = \mathcal{L}_{\tilde{\gamma}}(u)$ for every bounded Borel measurable field $u : [0, 1] \times \R^d \to \R^d$.
For any bounded Borel $\psi : [0, 1] \times \R^d \to \R^d$ and any $\varepsilon \in \R$, expanding $\mathcal{L}_\gamma(\varepsilon \psi)$ yields the finite quadratic polynomial
\[
    \mathcal{L}_\gamma(\varepsilon \psi)
    = \varepsilon^2 \int_0^1 \int_{\R^d} \|\psi(t, z)\|^2\,\rho_t(\dif z)\dd t
      - 2\varepsilon \int_0^1 \int_{\R^d} \psi(t, z) \cdot u_t(z)\,\rho_t(\dif z)\dd t
      + \E_\gamma\!\left[\|Y - X\|^2\right].
\]
Matching the $\varepsilon^2$ and $\varepsilon$ coefficients against $\mathcal{L}_{\tilde{\gamma}}(\varepsilon \psi)$ shows that both integrals coincide under $\gamma$ and $\tilde{\gamma}$ for every bounded Borel $\psi$.
Testing against $\psi(t, z) = \Ind_A(t)\,\Ind_E(z)\,e_k$ for all Borel sets $A \subseteq [0, 1]$, all bounded half-open rectangles $E \subset \R^d$ with rational endpoints together with $E = \R^d$, and all coordinates $k \in \{1, \ldots, d\}$, and intersecting the resulting countably many full-measure subsets of $[0, 1]$, shows by $\pi$-$\lambda$ uniqueness of finite signed Borel measures (since half-open rational rectangles together with $\R^d$ form a countable generating $\pi$-system) that $\rho_t = \tilde{\rho}_t$ and $u_t \rho_t = \tilde{u}_t \tilde{\rho}_t$ on a common full-measure subset of $[0, 1]$.

Finally, for any bounded continuous $f : \R^d \to \R$ and $\phi : \R^d \to \R^d$, dominated convergence (with integrable envelopes $\|f\|_\infty$ and $\|\phi\|_\infty \|Y - X\|$) shows that
\[
    t \longmapsto \int_{\R^d} f(z)\,\rho_t(\dif z) = \E_\gamma\!\left[f(Z_t)\right],
    \qquad
    t \longmapsto \int_{\R^d} \phi(z) \cdot u_t(z)\,\rho_t(\dif z) = \E_\gamma\!\left[\phi(Z_t) \cdot (Y - X)\right]
\]
are continuous on $[0, 1]$ (and likewise under $\tilde{\gamma}$).
Since a full-measure subset of $[0, 1]$ is dense in $[0, 1]$, these equalities extend by continuity to every $t \in [0, 1]$, forcing $\rho_t = \tilde{\rho}_t$ and $u_t \rho_t = \tilde{u}_t \tilde{\rho}_t$ (hence $u_t = \tilde{u}_t$ $\rho_t$-a.e.) for every $t \in [0, 1]$.
\end{proof}

\begin{lemma}[Fourier characterization of straight-line marginals and velocity flux]\label{lem:fourier_flux}
Let $\mu$ and $\nu$ have finite first moments on $\R^d$, and let $\gamma \in \Pi(\mu, \nu)$.
Then for every $t \in [0, 1]$ and every $\xi \in \R^d$,
\begin{align}
    \widehat{\rho}_t(\xi)
    ={}& \widehat{\gamma}\bigl((1 - t)\xi, t\xi\bigr), \label{eq:app_cf_rho} \\
    \int_{\R^d} \mathrm{e}^{i\xi \cdot z}\, u_t(z)\,\rho_t(\dif z)
    ={}& -i\bigl(\nabla_\eta \widehat{\gamma} - \nabla_\xi \widehat{\gamma}\bigr)\bigl((1 - t)\xi, t\xi\bigr). \label{eq:app_cf_flux}
\end{align}
Consequently, two couplings $\gamma, \tilde{\gamma} \in \Pi(\mu, \nu)$ are same-flow if and only if, for all $t \in [0, 1]$ and $\xi \in \R^d$,
\[
    \bigl(\widehat{\tilde{\gamma}} - \widehat{\gamma}\bigr)\bigl((1 - t)\xi, t\xi\bigr) = 0,
    \qquad
    (\nabla_\eta - \nabla_\xi)\bigl(\widehat{\tilde{\gamma}} - \widehat{\gamma}\bigr)\bigl((1 - t)\xi, t\xi\bigr) = 0.
\]
\end{lemma}

\begin{proof}
Identity \eqref{eq:app_cf_rho} follows immediately from the definition $Z_t = (1 - t)X + tY$:
\[
    \widehat{\rho}_t(\xi)
    = \E_\gamma\!\left[\mathrm{e}^{i\xi \cdot ((1 - t)X + tY)}\right]
    = \widehat{\gamma}\bigl((1 - t)\xi, t\xi\bigr).
\]
Because $\E_\mu[\|X\|] + \E_\nu[\|Y\|] < \infty$, the integrable envelope $\|X\| + \|Y\|$ justifies differentiating
\[
    \widehat{\gamma}(\xi, \eta) = \E_\gamma[\mathrm{e}^{i(\xi \cdot X + \eta \cdot Y)}]
\]
under the integral sign by the dominated convergence theorem:
\[
    \nabla_\xi \widehat{\gamma}(\xi, \eta)
    = i\,\E_\gamma\!\left[X\,\mathrm{e}^{i(\xi \cdot X + \eta \cdot Y)}\right],
    \qquad
    \nabla_\eta \widehat{\gamma}(\xi, \eta)
    = i\,\E_\gamma\!\left[Y\,\mathrm{e}^{i(\xi \cdot X + \eta \cdot Y)}\right].
\]
Evaluating $-i(\nabla_\eta \widehat{\gamma} - \nabla_\xi \widehat{\gamma})$ along $((1 - t)\xi, t\xi)$ and applying the tower property gives
\[
    -i\bigl(\nabla_\eta \widehat{\gamma} - \nabla_\xi \widehat{\gamma}\bigr)\bigl((1 - t)\xi, t\xi\bigr)
    = \E_\gamma\!\left[\mathrm{e}^{i\xi \cdot Z_t}(Y - X)\right]
    = \int_{\R^d} \mathrm{e}^{i\xi \cdot z}\, u_t(z)\,\rho_t(\dif z),
\]
proving \eqref{eq:app_cf_flux}.
The equivalence for same-flow couplings follows directly from Fourier uniqueness of finite scalar and vector Borel measures on $\R^d$: $\rho_t$ agrees if and only if \eqref{eq:app_cf_rho} agrees, and given identical $\rho_t$, the $\rho_t$-a.e.\ equality of $u_t$ is equivalent to equality of the finite vector measure $u_t \rho_t$, hence to equality of \eqref{eq:app_cf_flux}.
\end{proof}

\begin{lemma}[Second-moment identification and divergence-free conditional stress]\label{lem:stress}
Let $\mu$ and $\nu$ have finite second moments on $\R^d$ ($d \ge 1$), and let $\gamma, \tilde{\gamma} \in \Pi(\mu, \nu)$ be same-flow couplings with conditional velocity covariances $\mathbf{D}_t(z)$ and $\tilde{\mathbf{D}}_t(z)$.
Then:
\begin{enumerate}
    \item[\textup{(i)}] All degree-two joint moments coincide,
    \begin{equation}\label{eq:app_mom2}
        \E_\gamma[X_i Y_k]
        = \E_\mu[X_i X_k] + \int_{\R^d} z_i\, u_{0, k}(z)\,\rho_0(\dif z)
        = \E_{\tilde{\gamma}}[X_i Y_k],
        \qquad 1 \le i, k \le d.
    \end{equation}
    In particular, for every $t \in [0, 1]$, the weighted covariance difference has zero integral:
    \begin{equation}\label{eq:app_zero_int}
        \int_{\R^d} \bigl(\mathbf{D}_t(z) - \tilde{\mathbf{D}}_t(z)\bigr)\,\rho_t(\dif z)
        = \mathbf{0}.
    \end{equation}

    \item[\textup{(ii)}] For every $t \in [0, 1]$, $(\mathbf{D}_t - \tilde{\mathbf{D}}_t)\rho_t$ is a finite symmetric-matrix-valued Borel measure on $\R^d$ satisfying the weak divergence-free identity
    \begin{equation}\label{eq:app_div_weak}
        \int_{\R^d} \tr\Bigl(\partial_z \phi(z)\,\bigl(\mathbf{D}_t(z) - \tilde{\mathbf{D}}_t(z)\bigr)\Bigr)\,\rho_t(\dif z)
        = 0
        \qquad \forall\, \phi \in C_c^1(\R^d; \R^d).
    \end{equation}
\end{enumerate}
\end{lemma}

\begin{proof}
\textbf{Part (i).}\enspace
For any $i, k \in \{1, \ldots, d\}$ and $t \in [0, 1]$, Young's inequality gives
\[
    \bigl|Z_{t, i}(Y_k - X_k)\bigr|
    \le \frac{1}{2}\bigl(Z_{t, i}^2 + (Y_k - X_k)^2\bigr)
    \in L^1(\gamma),
\]
since $|Z_{t, i}| \le |X_i| + |Y_i|$ and $|Y_k - X_k| \le |X_k| + |Y_k|$.
Applying the tower property at $t = 0$ (where $Z_0 = X$ and $\rho_0 = \mu$) yields
\[
    \int_{\R^d} z_i\, u_{0, k}(z)\,\rho_0(\dif z)
    = \E_\gamma\!\left[X_i (Y_k - X_k)\right]
    = \E_\gamma[X_i Y_k] - \E_\mu[X_i X_k],
\]
which gives \eqref{eq:app_mom2} because $(\rho_0, u_0)$ is shared by $\gamma$ and $\tilde{\gamma}$.
Consequently,
\[
    \E_\gamma[(Y - X)(Y - X)^\top] = \E_{\tilde{\gamma}}[(Y - X)(Y - X)^\top].
\]
Since conditional covariance integrates to
\[
    \int_{\R^d} \mathbf{D}_t(z)\,\rho_t(\dif z)
    = \E_\gamma\!\left[(Y - X)(Y - X)^\top\right]
      - \int_{\R^d} u_t(z) u_t(z)^\top \rho_t(\dif z),
\]
subtracting the corresponding identity for $\tilde{\gamma}$ yields \eqref{eq:app_zero_int}.

\medskip\noindent\textbf{Part (ii).}\enspace
Because $\mathbf{D}_t(z)$ is symmetric positive semidefinite, $\|\mathbf{D}_t(z)\|_F \le \tr\mathbf{D}_t(z)$, and hence
\[
    \int_{\R^d} \|\mathbf{D}_t(z)\|_F \,\rho_t(\dif z)
    \le \int_{\R^d} \tr\mathbf{D}_t(z)\,\rho_t(\dif z)
    \le \E_\gamma\!\left[\|Y - X\|^2\right]
    < \infty,
\]
and analogously for $\tilde{\mathbf{D}}_t$.
Thus $(\mathbf{D}_t - \tilde{\mathbf{D}}_t)\rho_t$ is a finite matrix-valued Borel measure on $\R^d$.

Now let $\phi \in C_c^\infty(\R^d; \R^d)$, so that $\sup_{z \in \R^d} \|\partial_z \phi(z)\|_F < \infty$.
For every $t \in [0, 1]$ and $t' \in [0, 1] \setminus \{t\}$, the mean value theorem yields the integrable domination
\[
    \left|\frac{\phi(Z_{t'}) - \phi(Z_t)}{t' - t} \cdot (Y - X)\right|
    \le \left(\sup_{z \in \R^d} \|\partial_z \phi(z)\|_F\right) \|Y - X\|^2
    \in L^1(\gamma).
\]
By the dominated convergence theorem,
\[
    t \mapsto \int_{\R^d} \phi(z) \cdot u_t(z)\,\rho_t(\dif z) = \E_\gamma[\phi(Z_t) \cdot (Y - X)]
\]
is differentiable on $[0, 1]$ with derivative
\[
    \frac{\dif}{\dif t}\int_{\R^d} \phi(z) \cdot u_t(z)\,\rho_t(\dif z)
    = \E_\gamma\!\left[(Y - X)^\top \bigl(\partial_z \phi(Z_t)\bigr)^\top (Y - X)\right]
    = \int_{\R^d} \tr\Bigl(\partial_z \phi(z)\,\bigl(\mathbf{D}_t(z) + u_t(z) u_t(z)^\top\bigr)\Bigr)\,\rho_t(\dif z).
\]
Both the left-hand side and the $u_t(z) u_t(z)^\top$ term depend solely on $(\rho_t, u_t)$, so subtracting the identical relation for $\tilde{\gamma}$ establishes \eqref{eq:app_div_weak} for every $\phi \in C_c^\infty(\R^d; \R^d)$.

Finally, given any $\phi \in C_c^1(\R^d; \R^d)$, convolving $\phi$ with a standard smooth mollifier yields a sequence $\phi_n \in C_c^\infty(\R^d; \R^d)$ with $\partial_z \phi_n \to \partial_z \phi$ uniformly on $\R^d$.
Because $(\mathbf{D}_t - \tilde{\mathbf{D}}_t)\rho_t$ has finite total variation, passing to the limit extends \eqref{eq:app_div_weak} to all $\phi \in C_c^1(\R^d; \R^d)$.
\end{proof}

\begin{lemma}[Algebraic structure of the sectional Saint-Venant operator]\label{lem:sv_algebra}
Let $\mathbf{K} \in C^2(\R^d; \R^{d \times d})$ be a symmetric matrix field, and define its four-index Saint-Venant tensor
\begin{equation}\label{eq:app_sv_tensor}
    S_{ik, j\ell}
    := \partial_{z_i}\partial_{z_j} K_{k\ell}
       + \partial_{z_k}\partial_{z_\ell} K_{ij}
       - \partial_{z_i}\partial_{z_\ell} K_{kj}
       - \partial_{z_k}\partial_{z_j} K_{i\ell},
    \qquad 1 \le i, j, k, \ell \le d.
\end{equation}
Then:
\begin{enumerate}
    \item[\textup{(i)}] For all directions $u, v \in \R^d$,
    \begin{align}
        &\diver_z \diver_z \bigl((u \wedge v)\,\mathbf{K}(z)\,(u \wedge v)^\top\bigr) \notag\\
        ={}& (u^\top \nabla_z)^2 (v^\top \mathbf{K}(z) v)
             + (v^\top \nabla_z)^2 (u^\top \mathbf{K}(z) u)
             - 2(u^\top \nabla_z)(v^\top \nabla_z)(u^\top \mathbf{K}(z) v) \label{eq:app_kappa_expanded} \\
        ={}& \sum_{i, j, k, \ell = 1}^{d} u_i u_j v_k v_\ell\, S_{ik, j\ell}(z). \label{eq:app_kappa_tensor}
    \end{align}

    \item[\textup{(ii)}] The tensor $S$ satisfies the algebraic curvature symmetries and first Bianchi identity:
    \[
        S_{ik, j\ell}
        = -S_{ki, j\ell}
        = -S_{ik, \ell j}
        = S_{j\ell, ik},
        \qquad
        S_{ik, j\ell} + S_{ij, \ell k} + S_{i\ell, kj} = 0.
    \]

    \item[\textup{(iii)}] One has
\[
    \diver_z \diver_z((u \wedge v)\mathbf{K}(u \wedge v)^\top) \equiv 0
\]
on $\R^d$ for all $u, v \in \R^d$ if and only if $S_{ik, j\ell} \equiv 0$ on $\R^d$ for all $i, j, k, \ell \in \{1, \ldots, d\}$.
\end{enumerate}
\end{lemma}

\begin{proof}
\textbf{Part (i).}\enspace
Expanding $(u \wedge v)\mathbf{K}(u \wedge v)^\top = (u v^\top - v u^\top)\mathbf{K}(v u^\top - u v^\top)$ gives
\[
    (u \wedge v)\,\mathbf{K}\,(u \wedge v)^\top
    = (v^\top \mathbf{K} v)\,u u^\top
      + (u^\top \mathbf{K} u)\,v v^\top
      - (u^\top \mathbf{K} v)(u v^\top + v u^\top).
\]
Applying $\diver_z \diver_z(\mathbf{M}) = \sum_{a, b = 1}^{d} \partial_{z_a}\partial_{z_b} M_{ab}$ produces \eqref{eq:app_kappa_expanded} immediately.
Expanding the directional derivatives and quadratic forms in coordinates gives
\begin{align*}
    & (u^\top \nabla_z)^2 (v^\top \mathbf{K} v)
      + (v^\top \nabla_z)^2 (u^\top \mathbf{K} u)
      - 2(u^\top \nabla_z)(v^\top \nabla_z)(u^\top \mathbf{K} v) \\
    ={}& \sum_{i, j, k, \ell = 1}^{d} u_i u_j v_k v_\ell
         \bigl(\partial_{z_i}\partial_{z_j} K_{k\ell}
               + \partial_{z_k}\partial_{z_\ell} K_{ij}
               - \partial_{z_i}\partial_{z_\ell} K_{kj}
               - \partial_{z_k}\partial_{z_j} K_{i\ell}\bigr),
\end{align*}
establishing \eqref{eq:app_kappa_tensor}.

\medskip\noindent\textbf{Part (ii).}\enspace
The skew-symmetries $S_{ik, j\ell} = -S_{ki, j\ell} = -S_{ik, \ell j}$, pair symmetry $S_{ik, j\ell} = S_{j\ell, ik}$, and first Bianchi identity follow directly from \eqref{eq:app_sv_tensor} using symmetry of $\mathbf{K}$ and equality of mixed second partial derivatives.

\medskip\noindent\textbf{Part (iii).}\enspace
If $S \equiv 0$, then \eqref{eq:app_kappa_tensor} vanishes trivially.
Conversely, suppose
\[
    \sum_{i, j, k, \ell = 1}^{d} u_i u_j v_k v_\ell S_{ik, j\ell} = 0
\]
for all $u, v \in \R^d$.
Replacing $v$ by $v + w$ and using the symmetry of $u_i u_j$ together with $S_{i\ell, jk} = S_{jk, i\ell}$ gives
\[
    \sum_{i, j, k, \ell = 1}^{d} u_i u_j v_k w_\ell \, S_{ik, j\ell} = 0
    \qquad \forall\, u, v, w \in \R^d.
\]
Next, replacing $u$ by $u + x$ isolates the coefficient of $u_i x_j v_k w_\ell$, giving
\[
    S_{ik, j\ell} + S_{jk, i\ell} = 0
    \qquad \forall\, i, j, k, \ell \in \{1, \ldots, d\}.
\]
Combining $S_{ik, j\ell} = -S_{jk, i\ell}$ with the algebraic symmetries from Part~(ii) yields
\[
    S_{i\ell, kj}
    = S_{kj, i\ell}
    = -S_{jk, i\ell}
    = S_{ik, j\ell},
    \qquad
    S_{ij, \ell k}
    = -S_{ij, k\ell}
    = S_{kj, i\ell}
    = S_{ik, j\ell}.
\]
Substituting both identities into the first Bianchi identity gives $3 S_{ik, j\ell} = 0$, hence $S_{ik, j\ell} \equiv 0$.
\end{proof}

\newpage
\section{Proofs for \texorpdfstring{Section~\ref{sec:warmup}}{Section 2} (Two-Dimensional Gaussians and General-Dimension Extension)}\label{app:sec2}

The objective decomposition \eqref{eq:fm_decomp}--\eqref{eq:parallelogram} is established in Lemma~\ref{lem:decomp}.
We now verify all remaining claims of Section~\ref{sec:warmup}: the two-dimensional orthogonal coupling and Table~\ref{tab:linear_2d}, the impossibility of a universally optimal same-flow coupling, the general-dimension trace ratio $1 + 2/d$, and the exact constant-stepsize SGD recursion \eqref{eq:sgd_2d}.

\subsection{Verification of the Two-Dimensional Orthogonal Coupling and \texorpdfstring{Table~\ref{tab:linear_2d}}{Table 1}}

Let $\mu = \nu = \mathcal{N}(0, \mathbf{I}_2)$, and let $(X, Y) \sim \tilde{\gamma}$ be defined by \eqref{eq:rot_coupling}:
\[
    Y := S X^\perp,
    \qquad
    X^\perp := (-X_2, X_1)^\top,
    \qquad
    S \sim \Unif\{-1, +1\},\quad S \perp\!\!\!\perp X.
\]
Because $x \mapsto \pm x^\perp$ is an orthogonal transformation on $\R^2$, rotational invariance of $\mathcal{N}(0, \mathbf{I}_2)$ gives $Y \sim \mathcal{N}(0, \mathbf{I}_2)$, so $\tilde{\gamma} \in \Pi(\mu, \nu)$.

For any $t \in [0, 1]$, conditioned on $S \in \{-1, +1\}$, the linear map $x \mapsto (1 - t)x + t S x^\perp$ has matrix
\[
    (1 - t)\mathbf{I}_2 + t S \begin{pmatrix} 0 & -1 \\ 1 & 0 \end{pmatrix},
\]
whose product with its transpose equals $((1 - t)^2 + t^2)\mathbf{I}_2$.
Conditioned on $S$, we therefore have
\[
    Z_t \sim \mathcal{N}\!\left(0,\, \bigl((1 - t)^2 + t^2\bigr)\mathbf{I}_2\right)
\]
independently of $S$.
Hence $Z_t \perp\!\!\!\perp S$, and $\tilde{\gamma}$ induces the exact same marginal path $\rho_t$ as the independent coupling $\gamma$.

Using $(x^\perp)^\perp = -x$ and $S^2 = 1$, we have $Z_t = (1 - t)X + t S X^\perp$ and $Z_t^\perp = (1 - t)X^\perp - t S X$.
Inverting this linear system gives
\[
    (1 - t)Z_t - t S Z_t^\perp = \bigl((1 - t)^2 + t^2\bigr) X,
    \qquad
    t Z_t + (1 - t)S Z_t^\perp = \bigl((1 - t)^2 + t^2\bigr) Y.
\]
Subtracting the first equality from the second and dividing by $(1 - t)^2 + t^2 > 0$ yields \eqref{eq:vel_decomp_2d}:
\[
    Y - X
    = \frac{2t - 1}{(1 - t)^2 + t^2}\,Z_t + \frac{S}{(1 - t)^2 + t^2}\,Z_t^\perp.
\]
Because $S \perp\!\!\!\perp Z_t$ with $\E[S] = 0$ and $S^2 = 1$, conditioning on $Z_t$ immediately yields
\[
    u_t(z) = \frac{2t - 1}{(1 - t)^2 + t^2}\,z,
    \qquad
    \tilde{\mathbf{D}}_t(z) = \frac{z^\perp (z^\perp)^\top}{\bigl((1 - t)^2 + t^2\bigr)^2}.
\]
Under the independent coupling $\gamma$, the pair $(Y - X, Z_t)$ is jointly centered Gaussian with block covariances
\[
    \Cov(Y - X) = 2\mathbf{I}_2,
    \qquad
    \Cov(Z_t) = \bigl((1 - t)^2 + t^2\bigr)\mathbf{I}_2,
    \qquad
    \Cov(Y - X, Z_t) = (2t - 1)\mathbf{I}_2.
\]
The Gaussian conditional formulas therefore yield the exact same $u_t(z)$ and the isotropic conditional covariance
\[
    \mathbf{D}_t(z)
    = \left(2 - \frac{(2t - 1)^2}{(1 - t)^2 + t^2}\right)\mathbf{I}_2
    = \frac{\mathbf{I}_2}{(1 - t)^2 + t^2}.
\]

To verify the moment comparison, note that under $\tilde{\gamma}$ the law of $(X, Y)$ is invariant under $(X, Y) \mapsto (-X, -Y)$, so all first and third joint moments vanish.
Moreover,
\[
    \E_{\tilde{\gamma}}[X Y^\top]
    = \E[S]\,\E\!\left[X (X^\perp)^\top\right]
    = \mathbf{0},
\]
so $\Cov((X, Y)) = \mathbf{I}_4$.
At degree four, $\det[X, Y] = S(X_1^2 + X_2^2) = S\|X\|^2$ under $\tilde{\gamma}$, whereas under $X \perp\!\!\!\perp Y$ we have
\[
    \E_\gamma\!\left[(\det[X, Y])^2\right]
    = \E\!\left[(X_1 Y_2 - X_2 Y_1)^2\right]
    = \E[X_1^2]\E[Y_2^2] + \E[X_2^2]\E[Y_1^2]
    = 2,
    \qquad
    \E_{\tilde{\gamma}}\!\left[(\det[X, Y])^2\right]
    = \E\!\left[\|X\|^4\right]
    = 8.
\]

\paragraph{Derivation of Table~\ref{tab:linear_2d}.}
Since $Z_t \sim \mathcal{N}(0, ((1 - t)^2 + t^2)\mathbf{I}_2)$, its conditional moments at any $t \in [0, 1]$ are
\[
    \E\!\left[\|Z_t\|^2 \mid t\right] = 2\bigl((1 - t)^2 + t^2\bigr),
    \qquad
    \E\!\left[Z_{t, 1}^2 Z_{t, 2}^2 \mid t\right] = \bigl((1 - t)^2 + t^2\bigr)^2,
    \qquad
    \E\!\left[\|Z_t\|^4 \mid t\right] = 8\bigl((1 - t)^2 + t^2\bigr)^2.
\]
At the unique minimizer (zero parameter, with $\theta = \operatorname{vec}(\mathbf{A})$ for the full-matrix model), we have $u_\theta(t, z) = u_t(z)$, so $\nabla \ell(0)$ has conditional mean $0$ given $(t, Z_t)$.
By the law of total covariance,
\[
    \Cov\bigl(\nabla \ell(0)\bigr)
    = 4 \int_0^1 \int_{\R^2} \mathbf{J}_\theta(t, z)^\top \mathbf{D}_t(z)\,\mathbf{J}_\theta(t, z)\,\rho_t(\dif z)\dd t\Big|_{\theta = 0},
\]
and analogously with $\tilde{\mathbf{D}}_t$ for $\tilde{\gamma}$.
Evaluating this formula for the four linear models yields:
\begin{itemize}
    \item \emph{Radial model} ($\mathbf{J}_\theta(t, z) = z \in \R^{2 \times 1}$): since $z^\top z^\perp = 0$ identically,
    \[
        \Var\bigl(\nabla \ell_\gamma(0)\bigr)
        = 4\int_0^1 \frac{\E[\|Z_t\|^2 \mid t]}{(1 - t)^2 + t^2}\dd t
        = 4\int_0^1 2\dd t
        = 8,
        \qquad
        \Var\bigl(\nabla \ell_{\tilde{\gamma}}(0)\bigr)
        = 4\int_0^1 \frac{\E[(Z_t^\top Z_t^\perp)^2 \mid t]}{\bigl((1 - t)^2 + t^2\bigr)^2}\dd t
        = 0.
    \]

    \item \emph{Tangential model} ($\mathbf{J}_\theta(t, z) = z^\perp \in \R^{2 \times 1}$): using $\|z^\perp\|^2 = \|z\|^2$,
    \[
        \Var\bigl(\nabla \ell_\gamma(0)\bigr)
        = 4\int_0^1 \frac{\E[\|Z_t\|^2 \mid t]}{(1 - t)^2 + t^2}\dd t
        = 8,
        \qquad
        \Var\bigl(\nabla \ell_{\tilde{\gamma}}(0)\bigr)
        = 4\int_0^1 \frac{\E[\|Z_t\|^4 \mid t]}{\bigl((1 - t)^2 + t^2\bigr)^2}\dd t
        = 4\int_0^1 8\dd t
        = 32.
    \]

    \item \emph{Diagonal model} ($\mathbf{J}_\theta(t, z) = \operatorname{diag}(z_1, z_2) \in \R^{2 \times 2}$): here $\mathbf{J}_\theta(t, z)^\top z^\perp = (-z_1 z_2, z_1 z_2)^\top$, giving
    \begin{align*}
        \Cov\bigl(\nabla \ell_\gamma(0)\bigr)
        ={}& 4\int_0^1 \frac{\operatorname{diag}\bigl((1 - t)^2 + t^2,\; (1 - t)^2 + t^2\bigr)}{(1 - t)^2 + t^2}\dd t
         = \begin{pmatrix} 4 & 0 \\ 0 & 4 \end{pmatrix}, \\
        \Cov\bigl(\nabla \ell_{\tilde{\gamma}}(0)\bigr)
        ={}& 4\int_0^1 \frac{\E[Z_{t, 1}^2 Z_{t, 2}^2 \mid t]}{\bigl((1 - t)^2 + t^2\bigr)^2}
             \begin{pmatrix} 1 & -1 \\ -1 & 1 \end{pmatrix}\dif t
         = \begin{pmatrix} 4 & -4 \\ -4 & 4 \end{pmatrix}.
    \end{align*}
    Both diagonal entries and the trace $8$ remain unchanged, while the eigenvalues split from $(4, 4)$ to $(0, 8)$.

    \item \emph{Full-matrix model} ($u_\mathbf{A}(t, z) - u_t(z) = \mathbf{A}z$, $\mathbf{A} \in \R^{2 \times 2}$): since $\nabla_\mathbf{A} \ell(0) = -2(Y - X - u_t(Z_t))Z_t^\top$,
    \[
        \tr\Cov\bigl(\nabla_\mathbf{A} \ell(0)\bigr)
        = 4\int_0^1 \E\!\left[\|Z_t\|^2 \tr\mathbf{D}_t(Z_t)\right]\dif t.
    \]
    Substituting $\tr\mathbf{D}_t(z) = 2\bigl((1 - t)^2 + t^2\bigr)^{-1}$ and $\tr\tilde{\mathbf{D}}_t(z) = \bigl((1 - t)^2 + t^2\bigr)^{-2}\|z\|^2$ gives
    \begin{align*}
        \tr\Cov\bigl(\nabla_\mathbf{A} \ell_\gamma(\mathbf{0})\bigr)
        ={}& 4\int_0^1 \frac{2}{(1 - t)^2 + t^2}\cdot 2\bigl((1 - t)^2 + t^2\bigr)\dd t
         = 16, \\
        \tr\Cov\bigl(\nabla_\mathbf{A} \ell_{\tilde{\gamma}}(\mathbf{0})\bigr)
        ={}& 4\int_0^1 \frac{1}{\bigl((1 - t)^2 + t^2\bigr)^2}\cdot 8\bigl((1 - t)^2 + t^2\bigr)^2 \dd t
         = 32.
    \end{align*}
\end{itemize}

\subsection{Absence of a Universally Optimal Same-Flow Coupling}

Suppose any same-flow coupling $\gamma^\star \in \Pi(\mathcal{N}(0, \mathbf{I}_2), \mathcal{N}(0, \mathbf{I}_2))$ attains radial gradient variance $0$ at $\theta = 0$.
Because the radial gradient has mean $0$, zero variance implies
\[
    Z_t^\top \bigl(Y - X - u_t(Z_t)\bigr) = 0
\]
for $\dif t \otimes \gamma^\star$-almost every $(t, X, Y)$.
Multiplying by $(1 - t)^2 + t^2$ and substituting $u_t(Z_t) = \frac{2t - 1}{(1 - t)^2 + t^2} Z_t$ yields the polynomial identity in $t$,
\[
    \bigl((1 - t)^2 + t^2\bigr) Z_t^\top (Y - X) - (2t - 1)\|Z_t\|^2 = 0.
\]
By Fubini's theorem and continuity in $t$, this polynomial vanishes for every $t \in [0, 1]$ on a $\gamma^\star$-almost-sure event of pairs $(X, Y)$.
Evaluating at $t = 0$ and $t = 1/2$ yields
\[
    X^\top(Y - X) + \|X\|^2 = X^\top Y = 0,
    \qquad
    \frac{1}{4}\bigl(\|Y\|^2 - \|X\|^2\bigr) = 0,
\]
so $X^\top Y = 0$ and $\|Y\| = \|X\|$ almost surely under $\gamma^\star$.
Hence $Y = \pm X^\perp$ almost surely (and since $\E_{\gamma^\star}[Y \mid X] = u_0(X) + X = 0$ almost surely, the conditional sign has mean zero given $X$, so $\gamma^\star$ in fact coincides with $\tilde{\gamma}$).
The tangential projection of the velocity residual then satisfies
\[
    (Z_t^\perp)^\top \bigl(Y - X - u_t(Z_t)\bigr)
    = (Z_t^\perp)^\top (Y - X)
    = \pm \frac{\|Z_t\|^2}{(1 - t)^2 + t^2}
\]
almost surely, forcing tangential variance
\[
    \Var\bigl(\nabla \ell_{\gamma^\star}^{\mathrm{tan}}(0)\bigr)
    = 4\int_0^1 \frac{\E[\|Z_t\|^4 \mid t]}{\bigl((1 - t)^2 + t^2\bigr)^2}\dd t
    = 32 > 8.
\]
Therefore, no same-flow coupling can simultaneously minimize gradient variance across both architectures.

\subsection{Full-Matrix Trace Ratio in General Dimension \texorpdfstring{$d \ge 2$}{d >= 2}}

Let $d \ge 2$ and $\mu = \nu = \mathcal{N}(0, \mathbf{I}_d)$.
We generalize \eqref{eq:rot_coupling} to arbitrary $d \ge 2$ (both even and odd) by drawing $X \sim \mathcal{N}(0, \mathbf{I}_d)$ and, conditioned on $X \neq 0$, setting
\[
    Y := \|X\|\, U,
    \qquad
    U \sim \Unif\bigl\{u \in \R^d : \|u\| = 1,\; u \cdot X = 0\bigr\}.
\]
By $O(d)$-invariance, $Y$ has radial distribution $\|X\|$ and an independent uniform direction on the unit $(d - 1)$-sphere, so $Y \sim \mathcal{N}(0, \mathbf{I}_d)$ and $\tilde{\gamma} \in \Pi(\mu, \nu)$.

Because $X \cdot Y = 0$ and $\|Y\| = \|X\|$ almost surely, we have $\|Z_t\|^2 = ((1 - t)^2 + t^2)\|X\|^2$.
By $O(d)$-invariance of $(X, Y)$, this gives
\[
    Z_t \sim \mathcal{N}\!\left(0,\, \bigl((1 - t)^2 + t^2\bigr)\mathbf{I}_d\right),
\]
matching the independent coupling $\gamma$.
Furthermore,
\[
    (Y - X) \cdot Z_t
    = t\|Y\|^2 - (1 - t)\|X\|^2
    = (2t - 1)\|X\|^2
    = \frac{2t - 1}{(1 - t)^2 + t^2}\|Z_t\|^2.
\]
Since $O(d)$-equivariance forces $u_t(z)$ to be collinear with $z$, this yields $u_t(z) = \frac{2t - 1}{(1 - t)^2 + t^2} z$, matching $\gamma$.

Consequently, the residual $Y - X - u_t(Z_t)$ is orthogonal to $Z_t$ and satisfies almost surely
\[
    \|Y - X - u_t(Z_t)\|^2
    = \|Y - X\|^2 - \|u_t(Z_t)\|^2
    = \left(2 - \frac{(2t - 1)^2}{(1 - t)^2 + t^2}\right)\|X\|^2
    = \frac{\|X\|^2}{(1 - t)^2 + t^2}
    = \frac{\|Z_t\|^2}{\bigl((1 - t)^2 + t^2\bigr)^2}.
\]
Thus
\[
    \tr\tilde{\mathbf{D}}_t(z)
    = \frac{\|z\|^2}{\bigl((1 - t)^2 + t^2\bigr)^2},
    \qquad
    \mathbf{D}_t(z)
    = \frac{\mathbf{I}_d}{(1 - t)^2 + t^2},
    \qquad
    \tr\mathbf{D}_t(z)
    = \frac{d}{(1 - t)^2 + t^2}.
\]
Using $\E[\|Z_t\|^2 \mid t] = d((1 - t)^2 + t^2)$ and $\E[\|Z_t\|^4 \mid t] = d(d + 2)((1 - t)^2 + t^2)^2$, the full-matrix model $u_\mathbf{A}(t, z) - u_t(z) = \mathbf{A}z$ ($\mathbf{A} \in \R^{d \times d}$) at $\mathbf{A} = \mathbf{0}$ satisfies
\begin{align*}
    \tr\Cov\bigl(\nabla_\mathbf{A} \ell_\gamma(\mathbf{0})\bigr)
    ={}& 4\int_0^1 \frac{d}{(1 - t)^2 + t^2}\cdot d\bigl((1 - t)^2 + t^2\bigr)\dd t
     = 4 d^2, \\
    \tr\Cov\bigl(\nabla_\mathbf{A} \ell_{\tilde{\gamma}}(\mathbf{0})\bigr)
    ={}& 4\int_0^1 \frac{d(d + 2)\bigl((1 - t)^2 + t^2\bigr)^2}{\bigl((1 - t)^2 + t^2\bigr)^2}\dd t
     = 4 d(d + 2).
\end{align*}
Their ratio equals $1 + 2/d$ for every $d \ge 2$.

\subsection{Derivation of the Exact Two-Dimensional SGD Recursion~\texorpdfstring{\eqref{eq:sgd_2d}}{(6)}}

Consider the radial model $u_\theta(t, z) = u_t(z) + \theta z$ and the tangential model $u_\theta(t, z) = u_t(z) + \theta z^\perp$ ($\theta \in \R$) on $\mu = \nu = \mathcal{N}(0, \mathbf{I}_2)$.
Because $\|z^\perp\|^2 = \|z\|^2$, the single-sample stochastic gradients of the two models are, respectively,
\begin{align*}
    \nabla \ell^{\mathrm{rad}}(\theta)
    ={}& 2\|Z_t\|^2 \theta - 2\,Z_t^\top \bigl(Y - X - u_t(Z_t)\bigr), \\
    \nabla \ell^{\mathrm{tan}}(\theta)
    ={}& 2\|Z_t\|^2 \theta - 2\,(Z_t^\perp)^\top \bigl(Y - X - u_t(Z_t)\bigr).
\end{align*}
Assume $\E[\theta_0^2] < \infty$, and let $(t, X, Y)$ at step $n$ be an independent fresh sample drawn from $\Unif[0, 1] \otimes \gamma$ (or $\tilde{\gamma}$), independent of $\theta_n$.
In either model, $\E[Y - X - u_t(Z_t) \mid t, Z_t] = 0$ annihilates the cross term upon conditioning on $(\theta_n, t, Z_t)$, so the SGD update
\[
    \theta_{n + 1} = \theta_n - \eta \nabla \ell(\theta_n)
\]
satisfies $\E[\theta_n^2] < \infty$ inductively and
\[
    \E[\theta_{n + 1}^2 \mid \theta_n]
    = \E\!\left[\bigl(1 - 2\eta\|Z_t\|^2\bigr)^2\right]\theta_n^2 + \eta^2 V,
    \qquad
    V := \Var\bigl(\nabla \ell(0)\bigr).
\]

Direct integration of $(1 - t)^2 + t^2 = 1 - 2t + 2t^2$ over $[0, 1]$ yields
\[
    \int_0^1 \bigl((1 - t)^2 + t^2\bigr)\dd t = \frac{2}{3},
    \qquad
    \int_0^1 \bigl((1 - t)^2 + t^2\bigr)^2 \dd t
    = \int_0^1 \bigl(1 - 4t + 8t^2 - 8t^3 + 4t^4\bigr)\dif t
    = \frac{7}{15}.
\]
Consequently,
\[
    \E\!\left[4\|Z_t\|^2\right]
    = 8\int_0^1 \bigl((1 - t)^2 + t^2\bigr)\dd t
    = \frac{16}{3},
    \qquad
    \E\!\left[4\|Z_t\|^4\right]
    = 32\int_0^1 \bigl((1 - t)^2 + t^2\bigr)^2 \dd t
    = \frac{224}{15}.
\]
Taking total expectation produces \eqref{eq:sgd_2d} for every $\eta \in \R$:
\[
    \E[\theta_{n + 1}^2]
    = \left(1 - \frac{16}{3}\eta + \frac{224}{15}\eta^2\right)\E[\theta_n^2] + \eta^2 V.
\]
The discriminant of the quadratic contraction factor is
\[
    \left(\frac{16}{3}\right)^2 - 4\cdot\frac{224}{15}
    = -\frac{1408}{45} < 0,
\]
so the contraction factor is strictly positive for every $\eta \in \R$ and strictly below $1$ if and only if
\[
    0 < \eta < \frac{16 / 3}{224 / 15} = \frac{5}{14}.
\]
Substituting the Table~\ref{tab:linear_2d} values $V = 8$ (independent), $V = 0$ (orthogonal radial), and $V = 32$ (orthogonal tangential) completes the verification.

\newpage
\section{Proof of \texorpdfstring{Theorem~\ref{thm:continuous_gaussian}}{Theorem 1}}\label{app:thm1}

\subsection{Proof of Part~(i)}

\begin{proof}
We divide the proof into three steps.

\medskip\noindent\textbf{Step 1: Uniqueness of joint moments through degree three.}\enspace
Assume $\E_\mu[\|X\|^3] + \E_\nu[\|Y\|^3] < \infty$, and let $\gamma \in \Pi(\mu, \nu)$ induce $(\rho_t, u_t)_{t \in [0, 1]}$.
All marginal moments of $X$ and $Y$ up to degree three are fixed by $\rho_0 = \mu$ and $\rho_1 = \nu$, and all degree-two joint moments are fixed by \eqref{eq:app_mom2} in Lemma~\ref{lem:stress}.
For any $i, j, k \in \{1, \ldots, d\}$ and $t \in [0, 1]$, Young's inequality yields
\[
    \bigl|Z_{t, i} Z_{t, j}(Y_k - X_k)\bigr|
    \le \frac{1}{3}\bigl(|Z_{t, i}|^3 + |Z_{t, j}|^3 + |Y_k - X_k|^3\bigr)
    \in L^1(\gamma),
\]
because $|Z_{t, i}| \le |X_i| + |Y_i|$ and $|Y_k - X_k| \le |X_k| + |Y_k|$.
By the tower property, $(\rho_t, u_t)$ fixes
\begin{align*}
    \int_{\R^d} z_i z_j\, u_{t, k}(z)\,\rho_t(\dif z)
    ={}& \E_\gamma\bigl[Z_{t, i} Z_{t, j}(Y_k - X_k)\bigr]
     = (1 - t)^2\,\E_\gamma[X_i X_j(Y_k - X_k)] \\
       & + t(1 - t)\,\E_\gamma[(X_i Y_j + Y_i X_j)(Y_k - X_k)]
         + t^2\,\E_\gamma[Y_i Y_j(Y_k - X_k)].
\end{align*}
Evaluating at $t = 0$ and $t = 1$ immediately identifies all mixed degree-three moments:
\[
    \E_\gamma[X_i X_j Y_k]
    = \E_\mu[X_i X_j X_k] + \int_{\R^d} z_i z_j\, u_{0, k}(z)\,\rho_0(\dif z),
    \qquad
    \E_\gamma[X_k Y_i Y_j]
    = \E_\nu[Y_i Y_j Y_k] - \int_{\R^d} z_i z_j\, u_{1, k}(z)\,\rho_1(\dif z).
\]
Every monomial in $(X, Y)$ of total degree at most three is thus uniquely determined by $(\rho_t, u_t)_{t \in [0, 1]}$.

\medskip\noindent\textbf{Step 2: Smooth same-flow perturbations.}\enspace
Let $d \ge 2$, and suppose $\gamma \in \Pi(\mu, \nu)$ admits a Lebesgue density $f$ satisfying $f(x, y) \ge c_0 > 0$ for Lebesgue-a.e.\ $(x, y)$ in a nonempty open ball $B \subset \R^{2d}$.
Fix linearly independent $u, v \in \R^d$ and any nonzero real test function $\psi \in C_c^\infty(B)$.

Integrating by parts four times against $\mathrm{e}^{i(\xi \cdot x + \eta \cdot y)}$ (with boundary terms vanishing by compact support of $\psi$) replaces $\nabla_x$ with $-i\xi$ and $\nabla_y$ with $-i\eta$, yielding \eqref{eq:fourier_puv}:
\[
    \widehat{P_{u,v}^2 \psi}(\xi, \eta)
    = \bigl(\det([u, v]^\top [\xi, \eta])\bigr)^2 \widehat{\psi}(\xi, \eta).
\]
Because $u$ and $v$ are linearly independent, $\det([u, v]^\top[\xi, \eta])$ is a nonzero polynomial on $\R^{2d}$, while $\widehat{\psi}$ is real analytic and not identically zero.
Therefore $\widehat{P_{u,v}^2 \psi} \not\equiv 0$ and $\|P_{u,v}^2 \psi\|_\infty > 0$.
Whenever $|\varepsilon| \le c_0 / \|P_{u,v}^2 \psi\|_\infty$, the perturbed density $\tilde{f} := f + \varepsilon\, P_{u,v}^2 \psi$ is nonnegative a.e.\ on $\R^{2d}$.

Expanding the operator explicitly gives
\[
    P_{u,v}^2 \psi
    = (u^\top\nabla_x)^2(v^\top\nabla_y)^2 \psi
      - 2(u^\top\nabla_x)(v^\top\nabla_x)(u^\top\nabla_y)(v^\top\nabla_y)\psi
      + (v^\top\nabla_x)^2(u^\top\nabla_y)^2 \psi.
\]
Every term is a directional derivative in $y$ (and likewise in $x$) of a function in $C_c^\infty(B)$.
By the fundamental theorem of calculus,
\[
    \int_{\R^d} (P_{u,v}^2 \psi)(x, y)\dd y = 0,
    \qquad
    \int_{\R^d} (P_{u,v}^2 \psi)(x, y)\dd x = 0,
\]
for all $x, y \in \R^d$, so $\tilde{f}$ defines a coupling $\tilde{\gamma} \in \Pi(\mu, \nu)$.

Along collinear frequencies $((1 - t)\xi, t\xi)$, the matrix $[u, v]^\top[(1 - t)\xi, t\xi]$ has linearly dependent columns, so its determinant vanishes identically:
\[
    \det\bigl([u, v]^\top [(1 - t)\xi, t\xi]\bigr) = 0
    \qquad \forall\, t \in [0, 1],\; \xi \in \R^d.
\]
Because the determinant appears squared in \eqref{eq:fourier_puv}, both $\widehat{P_{u,v}^2 \psi}$ and its first partial derivatives $\nabla_\xi \widehat{P_{u,v}^2 \psi}$, $\nabla_\eta \widehat{P_{u,v}^2 \psi}$ vanish identically along $((1 - t)\xi, t\xi)$ by the product rule.
Since $\widehat{\tilde{\gamma}} - \widehat{\gamma} = \varepsilon\,\widehat{P_{u,v}^2 \psi}$, Lemma~\ref{lem:fourier_flux} implies that $\tilde{\gamma}$ is same-flow with $\gamma$.

\medskip\noindent\textbf{Step 3: Fourth-order moment shift and infinite affine dimension.}\enspace
Assume now that $\mu$ and $\nu$ have finite fourth moments, and choose $\psi \in C_c^\infty(B)$ with $\int_B \psi \neq 0$.
Because $u$ and $v$ are linearly independent, $\|u\|^2 \|v\|^2 - (u^\top v)^2 > 0$, and differentiating $\det([u, v]^\top [x, y]) = (u^\top x)(v^\top y) - (v^\top x)(u^\top y)$ directly gives
\begin{align*}
    P_{u,v}\bigl(\det([u, v]^\top [x, y])\bigr)
    ={}& 2\bigl(\|u\|^2 \|v\|^2 - (u^\top v)^2\bigr), \\
    P_{u,v}\Bigl(\bigl(\det([u, v]^\top [x, y])\bigr)^2\Bigr)
    ={}& 6\bigl(\|u\|^2 \|v\|^2 - (u^\top v)^2\bigr)\det\bigl([u, v]^\top [x, y]\bigr), \\
    P_{u,v}^2\Bigl(\bigl(\det([u, v]^\top [x, y])\bigr)^2\Bigr)
    ={}& 12\bigl(\|u\|^2 \|v\|^2 - (u^\top v)^2\bigr)^2 > 0.
\end{align*}
Integrating by parts four times on $B$ (justified since $\psi \in C_c^\infty(B)$) yields
\begin{align*}
    \E_{\tilde{\gamma}}\!\left[\bigl(\det([u, v]^\top [X, Y])\bigr)^2\right]
      - \E_\gamma\!\left[\bigl(\det([u, v]^\top [X, Y])\bigr)^2\right]
    ={}& \varepsilon \int_B \bigl(\det([u, v]^\top [x, y])\bigr)^2 (P_{u,v}^2 \psi)(x, y)\dd x\dd y \\
    ={}& 12\bigl(\|u\|^2 \|v\|^2 - (u^\top v)^2\bigr)^2 \varepsilon \int_B \psi(x, y)\dd x\dd y \neq 0
\end{align*}
for every $\varepsilon \neq 0$, proving that fourth-order joint moments are not uniquely determined.

Finally, under only finite first moments, any two jointly Gaussian same-flow couplings have finite second moments and therefore share the same mean and joint covariance by Lemma~\ref{lem:stress}(i), hence must coincide.
Thus along any line $\varepsilon \mapsto f + \varepsilon P_{u,v}^2\psi$, at most one value of $\varepsilon$ can be Gaussian.
Selecting countably many pairwise disjoint open balls $B_1, B_2, \ldots \subset B$ and nonzero $\psi_k \in C_c^\infty(B_k)$ produces linearly independent perturbations $P_{u,v}^2 \psi_k$ with disjoint supports.
For any $L \ge 1$ and any coefficients satisfying $|\varepsilon_k| \le c_0 / \|P_{u,v}^2 \psi_k\|_\infty$, the sum
\[
    f + \sum_{k = 1}^{L} \varepsilon_k P_{u,v}^2 \psi_k
\]
remains nonnegative a.e.\ and defines an $L$-dimensional affine family of same-flow couplings (at most one of which can be Gaussian), establishing infinite affine dimension.
\end{proof}

\subsection{Proof of Part~(ii)}

\begin{proof}
We proceed in three steps.

\medskip\noindent\textbf{Step 1: Reduction to centered marginals with $\Cov(X) \succ \mathbf{0}$.}\enspace
Time reversal replaces $(X, Y)$ by $(Y, X)$, sending $Z_t \mapsto Z_{1 - t}$, $\rho_t \mapsto \rho_{1 - t}$, and $u_t \mapsto -u_{1 - t}$ while preserving $\rank\Cov((X, Y))$; likewise, translating $X \mapsto X - \E_\mu[X]$ and $Y \mapsto Y - \E_\nu[Y]$ shifts $Z_t$ deterministically without altering same-flow equivalence or $\Cov((X, Y))$.
Without loss of generality, assume $\E_\mu[X] = \E_\nu[Y] = 0$ and $\Cov(X) \succ \mathbf{0}$.
By Guttman's Schur-complement rank identity,
\[
    \rank\Cov\bigl((X, Y)\bigr)
    = d + \rank\Cov_\gamma(Y \mid X),
\]
so condition \eqref{eq:gauss_rank} is equivalent to $\rank\Cov_\gamma(Y \mid X) \le 1$.

Let $\tilde{\gamma} \in \Pi(\mu, \nu)$ be any (not necessarily Gaussian) same-flow competitor of $\gamma$.
Since $\mu$ and $\nu$ are Gaussian, Cauchy--Schwarz gives for every $c > 0$
\[
    \E_{\tilde{\gamma}}\!\left[\mathrm{e}^{c(\|X\| + \|Y\|)}\right]
    \le \left(\E_\mu\!\left[\mathrm{e}^{2c\|X\|}\right]\right)^{1/2}
        \left(\E_\nu\!\left[\mathrm{e}^{2c\|Y\|}\right]\right)^{1/2}
    < \infty.
\]
Hence the joint characteristic function $\widehat{\tilde{\gamma}}$ extends to an entire function on $\C^{2d}$ and is real analytic on $\R^{2d}$.
Moreover, by Lemma~\ref{lem:stress}(i), $\tilde{\gamma}$ is centered and shares the exact $2d \times 2d$ joint covariance $\Cov((X, Y))$ of $\gamma$.
Setting the regression matrix
\[
    \mathbf{A} := \E_\gamma[Y X^\top]\Cov(X)^{-1} \in \R^{d \times d},
\]
the residual $Y - \mathbf{A}X$ has mean zero and covariance $\Cov_\gamma(Y \mid X)$ under both $\gamma$ and $\tilde{\gamma}$.

\medskip\noindent\textbf{Step 2: Sufficiency when $\rank\Cov((X, Y)) \le d + 1$.}\enspace
If $\rank\Cov_\gamma(Y \mid X) = 0$, then $\Cov_{\tilde{\gamma}}(Y - \mathbf{A}X) = \mathbf{0}$ forces $Y = \mathbf{A}X$ almost surely under $\tilde{\gamma}$, hence $\tilde{\gamma} = \gamma$.

Suppose now $\rank\Cov_\gamma(Y \mid X) = 1$, and write $\Cov_\gamma(Y \mid X) = b b^\top$ for a nonzero vector $b \in \R^d \setminus \{0\}$.
Choosing a finite basis $\{v_1, \ldots, v_{d - 1}\}$ of $b^\perp$ (empty when $d = 1$), we have
\[
    \Var_{\tilde{\gamma}}\bigl(v_j \cdot (Y - \mathbf{A}X)\bigr)
    = (v_j \cdot b)^2
    = 0,
    \qquad j = 1, \ldots, d - 1.
\]
Hence $Y - \mathbf{A}X = W b$ almost surely under $\tilde{\gamma}$ for the scalar random variable
\[
    W := \|b\|^{-2} b^\top (Y - \mathbf{A}X).
\]
Under $\gamma$, $(X, W) \sim \mathcal{N}(0, \operatorname{diag}(\Cov(X), 1))$, and under both couplings
\[
    Z_t = \bigl((1 - t)\mathbf{I}_d + t\mathbf{A}\bigr)X + t W b.
\]
Matching $\rho_t$ for all $t \in [0, 1]$ therefore implies that the joint characteristic functions of $(X, W)$ under $\gamma$ and $\tilde{\gamma}$ coincide on the image of the smooth map
\[
    (\xi, t)
    \longmapsto
    \Bigl(\bigl((1 - t)\mathbf{I}_d + t\mathbf{A}\bigr)^\top \xi,\; t(b^\top \xi)\Bigr)
    \in \R^{d + 1},
    \qquad (\xi, t) \in \R^d \times [0, 1].
\]
Extending this map to $\R^d \times \R$, its $(d + 1) \times (d + 1)$ Jacobian at $t = 0$ is block upper-triangular:
\[
    \begin{pmatrix}
        \mathbf{I}_d & (\mathbf{A} - \mathbf{I}_d)^\top \xi \\
        0 & b^\top \xi
    \end{pmatrix},
\]
with determinant $b^\top \xi$.
Picking $\xi_0 \in \R^d$ with $b^\top \xi_0 \neq 0$, the inverse function theorem guarantees an open neighborhood $U \subset \R^d \times \R$ of $(\xi_0, 0)$ on which the map is a diffeomorphism.
The image of the nonempty open set $U \cap (\R^d \times (0, 1))$ is therefore open and nonempty in $\R^{d + 1}$, hence contains a nonempty open ball.
Because both joint characteristic functions of $(X, W)$ are real analytic on $\R^{d + 1}$ and agree on this open ball, they coincide everywhere on $\R^{d + 1}$, forcing $\tilde{\gamma} = \gamma$.

\medskip\noindent\textbf{Step 3: Non-uniqueness when $\rank\Cov((X, Y)) \ge d + 2$.}\enspace
Assume $\rank\Cov_\gamma(Y \mid X) \ge 2$, and factor $\Cov_\gamma(Y \mid X) = \mathbf{B}\mathbf{B}^\top$ where $\mathbf{B}$ has full column rank with $k \ge 2$ columns.
Under $\gamma$, $(X, Y)$ has the same law as $(U,\, \mathbf{A}U + \mathbf{B}W)$, where
\[
    (U, W) \sim \mathcal{N}\!\left(0,\, \operatorname{diag}\bigl(\Cov(X), \mathbf{I}_k\bigr)\right)
\]
admits a strictly positive Lebesgue density $f_0$ on $\R^{d + k}$.
Consider the polynomial map $\Psi : \R^d \times \R \to \R^{d + k}$ given by
\[
    \Psi(\xi, t)
    := \Bigl(\bigl((1 - t)\mathbf{I}_d + t\mathbf{A}\bigr)^\top \xi,\; t \mathbf{B}^\top \xi\Bigr).
\]
For any positive integer $m$, the space of homogeneous degree-$m$ polynomials on $\R^{d + k}$ has dimension
\[
    \binom{m + d + k - 1}{d + k - 1} = \Theta(m^{d + k - 1})
    \qquad (m \to \infty).
\]
By contrast, for every such polynomial $p$, the composition $(p \circ \Psi)(\xi, t)$ is homogeneous of degree $m$ in $\xi$ and of degree at most $m$ in $t$, lying in a space of dimension at most
\[
    (m + 1)\binom{m + d - 1}{d - 1} = \Theta(m^d).
\]
Since $k \ge 2$ implies $d + k - 1 \ge d + 1 > d$, for sufficiently large $m \ge 2$ there exists a nonzero homogeneous degree-$m$ polynomial $p$ on $\R^{d + k}$ such that $p(\Psi(\xi, t)) \equiv 0$ on $\R^d \times \R$.

Choose any nonempty open ball $B_0 \subset \R^{d + k}$ (where $f_0 \ge c_0 > 0$) and any nonzero $\psi \in C_c^\infty(B_0)$.
The compactly supported perturbation $p(\nabla)^2 \psi \in C_c^\infty(B_0)$ has Fourier transform
\[
    \widehat{p(\nabla)^2 \psi}(\zeta)
    = (-1)^m p(\zeta)^2 \widehat{\psi}(\zeta),
    \qquad \zeta \in \R^{d + k}.
\]
By real analyticity of $p$ and $\widehat{\psi}$, $\widehat{p(\nabla)^2 \psi} \not\equiv 0$, so $\|p(\nabla)^2 \psi\|_\infty > 0$; also
\[
    \int_{\R^{d + k}} p(\nabla)^2 \psi = \widehat{p(\nabla)^2 \psi}(0) = 0
\]
because $m \ge 1$.
For $|\varepsilon| \le c_0 / \|p(\nabla)^2 \psi\|_\infty$, the function $f_0 + \varepsilon\, p(\nabla)^2 \psi$ is a probability density on $\R^{d + k}$.
Pushing $(U, W) \sim f_0 + \varepsilon\, p(\nabla)^2 \psi$ forward through the injective linear map
\[
    (U, W) \longmapsto \bigl(U,\; \mathbf{A}U + \mathbf{B}W\bigr)
\]
defines a probability measure $\tilde{\gamma}$ on $\R^{2d}$.

For every $t \in [0, 1]$ and $\xi \in \R^d$, the characteristic-function difference $(\widehat{\tilde{\gamma}} - \widehat{\gamma})((1 - t)\xi, t\xi)$ is proportional to
\[
    \widehat{p(\nabla)^2 \psi}\bigl(\Psi(\xi, t)\bigr)
    = (-1)^m p\bigl(\Psi(\xi, t)\bigr)^2 \widehat{\psi}\bigl(\Psi(\xi, t)\bigr)
    = 0.
\]
Because $p(\zeta)^2$ is squared, $\nabla_\zeta \widehat{p(\nabla)^2 \psi}(\Psi(\xi, t)) = 0$ as well by the product rule, and the chain rule gives vanishing of the first derivatives in $(\xi, \eta)$ along $((1 - t)\xi, t\xi)$.
Evaluating at $t = 0$ and $t = 1$ shows that $\tilde{\gamma} \in \Pi(\mu, \nu)$ (even if $\Cov(Y)$ is singular), and Lemma~\ref{lem:fourier_flux} confirms that $\tilde{\gamma}$ is same-flow with $\gamma$ (differentiation under the integral sign is justified by Gaussian tails of $f_0$ and compact support of $p(\nabla)^2 \psi$).

For any $\varepsilon \neq 0$, the reduced density $f_0 + \varepsilon\, p(\nabla)^2 \psi$ coincides with the Gaussian density $f_0$ outside the compact support of $\psi$; if $\tilde{\gamma}$ were Gaussian, its reduced density on $\R^{d + k}$ would be real analytic and hence equal to $f_0$ everywhere, contradicting $p(\nabla)^2 \psi \not\equiv 0$.
Finally, taking pairwise disjoint open balls $B_1, B_2, \ldots \subset \R^{d + k}$ and nonzero $\psi_j \in C_c^\infty(B_j)$ yields linearly independent perturbations pushed forward injectively into $\Pi(\mu, \nu)$, spanning an infinite-affine-dimensional family of non-Gaussian same-flow couplings (extending polynomial characteristic-function constructions for marginal projections; \citealp{belisle1997,cuesta2007}).
(To see how singular support geometry raises the minimal moment-disagreement degree across \emph{all} same-flow competitors, let $d = 3$ with independent standard normal $X \in \R^3$ and $(W_1, W_2) \in \R^2$: for $Y = (W_1, W_2, X_3)$, the quadratic relation $\Psi_1 \Psi_5 - \Psi_2 \Psi_4 = 0$ yields fourth-order perturbations, whereas for $Y = (W_1, W_2, X_2)$ the image $\Psi(\R^3 \times (0, 1))$ covers the relatively open subset $\{\zeta \in \R^5 : F(\zeta) = 0,\; \zeta_1 \zeta_4 > 0\}$ of the smooth locus of the irreducible cubic
\[
    F(\zeta) := \zeta_1 \zeta_2 \zeta_4 - \zeta_1^2 \zeta_5 - \zeta_3 \zeta_4^2 = 0,
\]
where $\partial_{\zeta_5} F = -\zeta_1^2 \neq 0$.
Any same-flow competitor $\tilde{\gamma} \in \Pi(\mu, \nu)$ matches $\Cov((X, Y))$, forcing $Y_3 = X_2$ a.s.\ and inducing a reduced law $\tilde{\gamma}_0$ on $\R^5$ whose characteristic-function difference $\Delta := \widehat{\tilde{\gamma}}_0 - \widehat{\gamma}_0$ vanishes on $\{F = 0,\; \zeta_1 \zeta_4 > 0\}$ and satisfies $(\partial_{\zeta_2} - \partial_{\zeta_3})\Delta = 0$ along $\Psi$ by the third coordinate of Lemma~\ref{lem:fourier_flux}; since
\[
    \nabla F(\Psi(\xi, t)) \cdot (0, 1, -1, 0, 0)^\top = t\xi_1^2 \neq 0
\]
is transverse to $\{F = 0\}$, $\nabla_\zeta \Delta = 0$ on $\{F = 0,\; \zeta_1 \zeta_4 > 0\}$.
Consequently, if $\tilde{\gamma}$ has finite fifth moments, every homogeneous Taylor polynomial $H_m$ of $\Delta$ of degree $m \le 5$ satisfies $F \mid H_m$ and $F \mid \partial_{\zeta_5} H_m$, hence $F^2 \mid H_m$ and $H_m \equiv 0$, so all joint moments through degree five are uniquely fixed while $F(\nabla)^2 \psi$ with $\int_{B_0} \psi \neq 0$ branches at degree six.)
\end{proof}

\newpage
\section{Proofs for \texorpdfstring{Section~\ref{sec:discrete}}{Section 4} (Discrete Targets and Worst-Case Ill-Conditioning)}\label{app:thm2}

\subsection{Proof of \texorpdfstring{Theorem~\ref{thm:discrete_snapshots}}{Theorem 2}}

\begin{proof}
By time-reversal symmetry $Z_t^{\mathrm{rev}} = Z_{1 - t}$, which exchanges $\mu$ and $\nu$ while preserving both countability and the count $N - 1$ (or $N - 2$) of distinct interior times, we assume without loss of generality that $\nu$ is the discrete endpoint.

\medskip\noindent\textbf{Part (i): Finite or countable support.}\enspace
Write $\nu = \sum_{k \in I} w_k \delta_{y_k}$, where $I \subseteq \N$ is finite or countable, the atoms $y_k \in \R^d$ are pairwise distinct, $w_k > 0$, and $\sum_{k \in I} w_k = 1$.
Disintegrate any coupling $\gamma \in \Pi(\mu, \nu)$ as
\[
    \gamma(\dif x, \dif y)
    = \sum_{k \in I} w_k\,\mu_k(\dif x)\,\delta_{y_k}(\dif y),
    \qquad
    \mu_k := \gamma(\cdot \mid Y = y_k).
\]
For every $s \ge 0$, setting $t := s / (1 + s) \in [0, 1)$ gives $1 - t = 1/(1 + s)$ and $t / (1 - t) = s$.
Evaluating the characteristic function of $Z_t = (1 - t)X + tY$ at frequency $(1 + s)\xi$ yields
\begin{equation}\label{eq:app_countable_cf}
    \widehat{\rho}_{s/(1 + s)}\bigl((1 + s)\xi\bigr)
    = \sum_{k \in I} w_k\,\mathrm{e}^{i s\,\xi \cdot y_k}\,\widehat{\mu}_k(\xi),
    \qquad \xi \in \R^d,\; s \ge 0.
\end{equation}
The series converges absolutely and uniformly in $(\xi, s)$ because $|\widehat{\mu}_k(\xi)| \le 1$ and $\sum_{k \in I} w_k = 1$.

Consider the countable union of hyperplanes
\[
    H := \bigcup_{\substack{j, k \in I \\ j \neq k}} \bigl\{\xi \in \R^d : \xi \cdot (y_j - y_k) = 0\bigr\},
\]
which has Lebesgue measure zero, so $\R^d \setminus H$ is dense in $\R^d$.
Fix $\xi \in \R^d \setminus H$ and $j \in I$.
For every $k \in I$ and $T > 0$,
\[
    \frac{1}{T}\int_0^T \mathrm{e}^{i s\,\xi \cdot (y_k - y_j)}\dd s
    = \begin{cases}
        1, & k = j, \\
        \dfrac{\mathrm{e}^{i T\,\xi \cdot (y_k - y_j)} - 1}{i T\,\xi \cdot (y_k - y_j)}, & k \neq j.
      \end{cases}
\]
Each term has modulus at most $1$ and tends to $0$ as $T \to \infty$ whenever $k \neq j$.
Multiplying \eqref{eq:app_countable_cf} by $\mathrm{e}^{-i s\,\xi \cdot y_j}$, averaging over $s \in [0, T]$ (using Fubini's theorem since $\sum_{k \in I} w_k = 1$), and letting $T \to \infty$ via dominated convergence on the counting measure with summable envelope $\{w_k\}_{k \in I}$ gives
\[
    \lim_{T \to \infty} \frac{1}{T}\int_0^T \mathrm{e}^{-i s\,\xi \cdot y_j}\,\widehat{\rho}_{s/(1 + s)}\bigl((1 + s)\xi\bigr)\dd s
    = w_j \widehat{\mu}_j(\xi).
\]
Because $\widehat{\mu}_j$ is continuous on $\R^d$ and $\R^d \setminus H$ is dense, $(\rho_t)_{t \in [0, 1]}$ uniquely determines every $\widehat{\mu}_j$, hence every $\mu_j$ and $\gamma$, with no moment assumptions.

\medskip\noindent\textbf{Part (ii), sufficiency of $N - 1$ interior snapshots.}\enspace
Assume both endpoints $(\mu, \nu)$ are given, with $\nu = \sum_{k = 1}^{N} w_k \delta_{y_k}$ ($N \ge 2$, $w_k > 0$, $y_k$ pairwise distinct).
Given $N - 1$ distinct interior times $0 < t_1 < \cdots < t_{N - 1} < 1$, define
\[
    s_0 := 0,
    \qquad
    s_\ell := \frac{t_\ell}{1 - t_\ell} \quad (\ell = 1, \ldots, N - 1),
\]
so that $0 = s_0 < s_1 < \cdots < s_{N - 1}$.
Evaluating \eqref{eq:fourier_mixture} at $t = 0$ and $t_1, \ldots, t_{N - 1}$ forms the $N \times N$ linear system
\[
    \sum_{k = 1}^{N} \mathrm{e}^{i s_\ell\,\xi \cdot y_k} \bigl(w_k \widehat{\mu}_k(\xi)\bigr)
    = \widehat{\rho}_{s_\ell / (1 + s_\ell)}\bigl((1 + s_\ell)\xi\bigr),
    \qquad \ell = 0, 1, \ldots, N - 1.
\]
Let $\mathbf{E}(\xi) \in \C^{N \times N}$ denote the coefficient matrix with $(\ell, k)$-entry $\mathrm{e}^{i s_\ell\,\xi \cdot y_k}$.
Since each entry is entire on $\C^d$, the determinant $\xi \mapsto \det\mathbf{E}(\xi)$ is real analytic on $\R^d$.

Pick a unit vector $e \in \R^d \setminus H$ so that the projections $\lambda_k := e \cdot y_k$ ($k = 1, \ldots, N$) are pairwise distinct, and restrict to $\xi = \kappa e$ ($\kappa \in \R$).
For integer $L \ge N$, let $\mathbf{E}_L(\kappa e)$ replace each entry with its $L$-th Taylor partial sum
\[
    \sum_{m = 0}^{L} \frac{(i\kappa)^m}{m!}\, s_\ell^m \lambda_k^m,
    \qquad (0^0 := 1).
\]
Factoring $\mathbf{E}_L(\kappa e)$ as the product of the $N \times (L + 1)$ matrix $(s_\ell^m / m!)_{\ell, m}$ and the $(L + 1) \times N$ matrix $((i\kappa)^m \lambda_k^m)_{m, k}$, the Cauchy--Binet formula yields
\[
    \det\mathbf{E}_L(\kappa e)
    = \sum_{0 \le m_1 < \cdots < m_N \le L}
      (i\kappa)^{m_1 + \cdots + m_N}\,
      \frac{\det(s_\ell^{m_j})_{0 \le \ell \le N - 1,\, 1 \le j \le N}\,
            \det(\lambda_k^{m_j})_{1 \le k, j \le N}}{\prod_{j = 1}^{N} m_j!}.
\]
Bounding each determinant by $N!$ times the product of column maxima gives
\[
    \bigl|\det(s_\ell^{m_j})\bigr|
    \le N!\,\prod_{j = 1}^{N} \bigl(\max_{\ell} s_\ell\bigr)^{m_j},
    \qquad
    \bigl|\det(\lambda_k^{m_j})\bigr|
    \le N!\,\prod_{j = 1}^{N} \bigl(\max_{k} |\lambda_k|\bigr)^{m_j}.
\]
Summing over all $m_1, \ldots, m_N \ge 0$ bounds the absolute sum over all $0 \le m_1 < \cdots < m_N < \infty$ by
\[
    (N!)^2 \exp\!\Bigl(N |\kappa| \bigl(\max_{\ell} s_\ell\bigr)\bigl(\max_{k} |\lambda_k|\bigr)\Bigr),
\]
which is locally uniform in $\kappa \in \C$.
Passing to $L \to \infty$ shows that $\det\mathbf{E}(\kappa e)$ equals this convergent power series in $\kappa$.
Its unique term of lowest degree $N(N - 1)/2$ occurs at $(m_1, \ldots, m_N) = (0, 1, \ldots, N - 1)$, where both factors are Vandermonde determinants, yielding the nonzero leading coefficient
\[
    \frac{i^{N(N - 1)/2}}{\prod_{m = 0}^{N - 1} m!}
    \prod_{0 \le \ell < j \le N - 1} (s_j - s_\ell)
    \prod_{1 \le j < k \le N} (\lambda_k - \lambda_j) \neq 0.
\]
Hence $\det\mathbf{E}(\xi) \not\equiv 0$.
By real analyticity, $\{\xi \in \R^d : \det\mathbf{E}(\xi) \neq 0\}$ is dense in $\R^d$, uniquely determining $(w_k \widehat{\mu}_k(\xi))_{k = 1}^{N}$ on a dense set and thus everywhere on $\R^d$ by continuity.

\medskip\noindent\textbf{Part (ii), sharpness for $N - 2$ interior snapshots.}\enspace
Fix $N \ge 2$ and any distinct interior times $0 < t_1 < \cdots < t_{N - 2} < 1$.
Set $s_0 := 0$ and $s_\ell := t_\ell / (1 - t_\ell)$ for $\ell = 1, \ldots, N - 2$ (for $N = 2$, only $s_0 = 0$ is present).
Work first in $d = 1$ with $\mu^{(1)} = \mathcal{N}(0, 1)$ (density $\phi$) and
\[
    \nu^{(1)} = \frac{1}{N}\sum_{k = 1}^{N} \delta_{k - 1}.
\]
Define the finitely supported signed measure on $\R \times \{0, \ldots, N - 1\}$:
\[
    \Gamma
    := (\delta_{(0, 0)} - \delta_{(1, 0)})
       * (\delta_{(0, 1)} - \delta_{(s_0, 0)})
       * \cdots
       * (\delta_{(0, 1)} - \delta_{(s_{N - 2}, 0)}).
\]
Its Fourier transform on $\R^2$ is
\[
    \widehat{\Gamma}(\xi, \eta)
    = (1 - \mathrm{e}^{i\xi}) \prod_{\ell = 0}^{N - 2} \bigl(\mathrm{e}^{i\eta} - \mathrm{e}^{i s_\ell \xi}\bigr).
\]
Three properties are immediate:
\begin{enumerate}
    \item Along $\eta = s_\ell \xi$ for every $\ell \in \{0, \ldots, N - 2\}$, the $\ell$-th factor vanishes, giving $\widehat{\Gamma}(\xi, s_\ell \xi) \equiv 0$.
    \item At $\xi = 0$, the leading factor vanishes, giving $\widehat{\Gamma}(0, \eta) \equiv 0$.
    \item Expanding in powers of $\mathrm{e}^{i\eta}$, the top power $\mathrm{e}^{i(N - 1)\eta}$ has coefficient $1 - \mathrm{e}^{i\xi}$, so the slice of $\Gamma$ on $\{y = N - 1\}$ is $(\delta_0 - \delta_1) \otimes \delta_{N - 1}$.
\end{enumerate}

Choose a nonnegative smooth bump $\psi \in C_c^\infty((-1/4, 1/4))$ with $\int_\R \psi(x)\dd x = 1$, and convolve $\Gamma$ in the $x$-coordinate with $\psi(x)\dd x \otimes \delta_0$:
\[
    \tilde{\Gamma}(\dif x, \dif y)
    := \sum_{k = 1}^{N} \psi_k(x)\dd x\,\delta_{k - 1}(\dif y).
\]
Each $\psi_k \in C_c^\infty(\R)$ is a finite linear combination of translates of $\psi$, and the top slice is $\psi_N(x) = \psi(x) - \psi(x - 1)$.
Because $\operatorname{supp}(\psi) \subset (-1/4, 1/4)$ and $\operatorname{supp}(\psi(\cdot - 1)) \subset (3/4, 5/4)$ are disjoint, $\psi_N \not\equiv 0$ and therefore $\tilde{\Gamma} \neq 0$.
Moreover, $\widehat{\tilde{\Gamma}}(\xi, \eta) = \widehat{\psi}(\xi)\widehat{\Gamma}(\xi, \eta)$ satisfies
\[
    \widehat{\tilde{\Gamma}}\bigl((1 - t_\ell)\xi,\, t_\ell \xi\bigr)
    = \widehat{\tilde{\Gamma}}\bigl((1 - t_\ell)\xi,\, s_\ell(1 - t_\ell)\xi\bigr)
    = 0 \quad (1 \le \ell \le N - 2),
    \qquad
    \widehat{\tilde{\Gamma}}(\xi, 0) = \widehat{\tilde{\Gamma}}(0, \eta) = 0,
\]
where the $t = 0$ identity uses $s_0 = 0$.
In particular, $\int_\R \psi_k(x)\dd x = 0$ for every $k$ and $\sum_{k = 1}^{N} \psi_k(x) = 0$.

Because $\bigcup_{k = 1}^{N} \operatorname{supp}(\psi_k)$ is compact and $\phi > 0$ on $\R$,
\[
    c_{\min} := \inf_{x \in \bigcup_k \operatorname{supp}(\psi_k)} \phi(x) > 0,
    \qquad
    \varepsilon := \frac{c_{\min}}{2 N \max_{1 \le k \le N} \|\psi_k\|_\infty} > 0.
\]
Then $\frac{1}{N}\phi(x) \pm \varepsilon \psi_k(x) \ge 0$ everywhere on $\R$, yielding two distinct couplings
\[
    \gamma^{(1)} := \mu^{(1)} \otimes \nu^{(1)} + \varepsilon \tilde{\Gamma},
    \qquad
    \tilde{\gamma}^{(1)} := \mu^{(1)} \otimes \nu^{(1)} - \varepsilon \tilde{\Gamma}
    \in \Pi(\mu^{(1)}, \nu^{(1)})
\]
whose marginals coincide at $t = 0, t_1, \ldots, t_{N - 2}, 1$.
For $d \ge 2$, taking product measures on the remaining $d - 1$ coordinates with $\mathcal{N}(0, \mathbf{I}_{d - 1}) \otimes \delta_0$ yields distinct couplings in $\Pi(\mathcal{N}(0, \mathbf{I}_d), \frac{1}{N}\sum_{k = 1}^{N} \delta_{(k - 1)e_1})$ matching at $t = 0, t_1, \ldots, t_{N - 2}, 1$.
\end{proof}

\subsection{Proof of the Worst-Case Ill-Conditioning Bound~\texorpdfstring{\eqref{eq:bulk_decay}}{(11)} and Sample Complexity}

\begin{proof}
Let $N \ge 3$, $d \ge 1$, $\mu = \mathcal{N}(0, \mathbf{I}_d)$, and $\nu = \frac{1}{N}\sum_{k = 1}^{N} \delta_{y_k}$ for any $N$ distinct points $y_k = a_k e_1$ with $a_k \in [0, 1]$.

\medskip\noindent\textbf{Step 1: One-dimensional Gaussian difference kernel and Hermite derivative bound.}\enspace
For $\sigma > 0$, denote $\phi_\sigma(x) := (\sqrt{2\pi}\sigma)^{-1}\mathrm{e}^{-x^2/(2\sigma^2)}$ and $\phi := \phi_1$.
Define the odd zero-mean kernel
\[
    \omega(x)
    := \phi_{1/\sqrt{2}}\!\left(x - \frac{1}{2}\right)
       - \phi_{1/\sqrt{2}}\!\left(x + \frac{1}{2}\right).
\]
Since $\omega(x) > 0$ for $x > 0$ and $\omega$ is odd, its $L^1$ norm equals
\[
    \|\omega\|_{L^1(\R)}
    = 2\int_0^\infty \!\left(\phi_{1/\sqrt{2}}\!\left(x - \frac{1}{2}\right)
      - \phi_{1/\sqrt{2}}\!\left(x + \frac{1}{2}\right)\right)\dif x
    = 2\int_{-1/2}^{1/2} \phi_{1/\sqrt{2}}(u)\dd u
    = 2\operatorname{erf}\!\left(\frac{1}{2}\right) > 1.
\]
Furthermore, for every $x \in \R$,
\[
    \frac{\phi_{1/\sqrt{2}}(x \mp 1/2)}{\phi(x)}
    = \sqrt{2}\,\exp\!\left(-\frac{1}{2}(x \mp 1)^2 + \frac{1}{4}\right)
    \le \sqrt{2}\,\mathrm{e}^{1/4},
\]
so $|\omega(x)| \le \sqrt{2}\,\mathrm{e}^{1/4}\phi(x)$ everywhere.
Fixing the universal constant
\[
    \varepsilon := \frac{1}{2\sqrt{2}}\,\mathrm{e}^{-1/4} > 0
\]
ensures $|\varepsilon \omega(x)| \le \frac{1}{2}\phi(x)$ for all $x \in \R$, independently of $N$ and $d$.

For any integer $k \ge 0$, let
\[
    H_k(u) := (-1)^k \mathrm{e}^{u^2/2}\frac{\dif^k}{\dif u^k}\mathrm{e}^{-u^2/2}
\]
denote the $k$-th probabilists' Hermite polynomial, satisfying $\phi^{(k)}(u) = (-1)^k H_k(u)\phi(u)$ and $\int_\R H_k(u)^2 \phi(u)\dd u = k!$.
By the chain rule,
\[
    \phi_{1/\sqrt{2}}^{(k)}(x) = 2^{(k + 1)/2} \phi^{(k)}(\sqrt{2} x).
\]
Substituting $u = \sqrt{2} x$ and applying Cauchy--Schwarz with respect to $\phi(u)\dd u$ yields
\[
    \bigl\|\phi_{1/\sqrt{2}}^{(k)}\bigr\|_{L^1(\R)}
    = 2^{k/2}\int_\R |H_k(u)|\,\phi(u)\dd u
    \le 2^{k/2}\left(\int_\R H_k(u)^2 \phi(u)\dd u\right)^{1/2}
    = 2^{k/2}\sqrt{k!}.
\]
By the triangle inequality,
\[
    \|\omega^{(k)}\|_{L^1(\R)} \le 2\cdot 2^{k/2}\sqrt{k!}
\]
for every $k \ge 0$.

\medskip\noindent\textbf{Step 2: Moment-cancelling weights via extreme points.}\enspace
Consider the linear subspace of weights orthogonal to moments up to degree $\lfloor N / 2 \rfloor - 1$:
\[
    E_N
    := \left\{c \in \R^N : \sum_{k = 1}^{N} c_k \left(a_k - \frac{1}{2}\right)^j = 0
              \;\;\text{for all } j = 0, 1, \ldots, \lfloor N / 2 \rfloor - 1\right\}.
\]
Because $E_N$ imposes $\lfloor N / 2 \rfloor$ homogeneous linear constraints on $\R^N$, we have
\[
    \dim E_N \ge N - \lfloor N / 2 \rfloor = \lceil N / 2 \rceil \ge 2.
\]
The polytope $E_N \cap [-1, 1]^N$ is nonempty, compact, and convex, and contains $0$ in its relative interior, so $0$ is not an extreme point.
By the Krein--Milman theorem, $E_N \cap [-1, 1]^N$ possesses a nonzero extreme point $c^\star$.

At least $N - \lfloor N / 2 \rfloor = \lceil N / 2 \rceil$ coordinates of $c^\star$ satisfy $|c_k^\star| = 1$: if strictly more than $\lfloor N / 2 \rfloor$ coordinates lay in $(-1, 1)$, restricting the $\lfloor N / 2 \rfloor$ homogeneous moment equations to those coordinates would yield a nonzero vector $v \in E_N \setminus \{0\}$ supported inside $\{k : |c_k^\star| < 1\}$, so $c^\star \pm \tau v \in E_N \cap [-1, 1]^N$ for small $\tau > 0$, contradicting extremity of $c^\star$.
Since $\lceil N / 2 \rceil \ge N / 2$, it follows that
\[
    \frac{1}{N}\sum_{k = 1}^{N} |c_k^\star| \ge \frac{1}{2}.
\]

\medskip\noindent\textbf{Step 3: One-dimensional coupling pair and total-variation bounds.}\enspace
In $d = 1$ with $\mu^{(1)} = \mathcal{N}(0, 1)$ and $\nu^{(1)} = \frac{1}{N}\sum_{k = 1}^{N} \delta_{a_k}$, define the conditional source densities given $Y = a_k$ by
\[
    f_k(x) := \phi(x) + \varepsilon c_k^\star \omega(x),
    \qquad
    \tilde{f}_k(x) := \phi(x) - \varepsilon c_k^\star \omega(x).
\]
Because $|c_k^\star| \le 1$, $|\varepsilon\omega| \le \frac{1}{2}\phi$, $\int_\R \omega = 0$, and $\sum_{k = 1}^{N} c_k^\star = 0$, both collections define valid couplings $\gamma^{(1)}, \tilde{\gamma}^{(1)} \in \Pi(\mu^{(1)}, \nu^{(1)})$ with marginal paths $\rho_t^{(1)}, \tilde{\rho}_t^{(1)}$.
Their joint total-variation separation satisfies
\[
    \|\gamma^{(1)} - \tilde{\gamma}^{(1)}\|_{\TV}
    = \frac{1}{2N}\sum_{k = 1}^{N} \int_\R \bigl|f_k(x) - \tilde{f}_k(x)\bigr|\dd x
    = \frac{\varepsilon \|\omega\|_{L^1(\R)}}{N}\sum_{k = 1}^{N} |c_k^\star|
    \ge \frac{\varepsilon \|\omega\|_{L^1(\R)}}{2}
    = \Theta(1),
\]
which is strictly positive and independent of $N$ and $d$.

For any $t \in [0, 1)$, rewrite the shifted argument as
\[
    \frac{z - t a_k}{1 - t}
    = \frac{z - t / 2}{1 - t} - \frac{t}{1 - t}\left(a_k - \frac{1}{2}\right).
\]
Expanding $\omega$ around $(z - t / 2)/(1 - t)$ by Taylor's theorem to order $\lfloor N / 2 \rfloor$ with integral remainder cancels all terms of degree $0, \ldots, \lfloor N / 2 \rfloor - 1$ upon summing against $c_k^\star$, leaving the marginal density difference
\begin{align*}
    \frac{1}{N(1 - t)}\sum_{k = 1}^{N} \bigl(f_k - \tilde{f}_k\bigr)\!\left(\frac{z - t a_k}{1 - t}\right)
    ={}& \frac{2\varepsilon}{N(1 - t)}\sum_{k = 1}^{N} \frac{c_k^\star}{(\lfloor N / 2 \rfloor - 1)!}\left(-\frac{t}{1 - t}\left(a_k - \frac{1}{2}\right)\right)^{\!\lfloor N / 2 \rfloor} \\
       & \times \int_0^1 (1 - \tau)^{\lfloor N / 2 \rfloor - 1}\,\omega^{(\lfloor N / 2 \rfloor)}\!\left(\frac{z - t/2}{1 - t} - \tau\frac{t}{1 - t}\left(a_k - \frac{1}{2}\right)\right)\dif \tau.
\end{align*}
Taking half the $L^1(\R)$ norm in $z$, exchanging the $z$ and $\tau$ integrals by Tonelli's theorem, rescaling $\dif z = (1 - t)\dd w$, and using $|a_k - \frac{1}{2}| \le \frac{1}{2}$, $|c_k^\star| \le 1$, $\int_0^1 (1 - \tau)^{\lfloor N / 2 \rfloor - 1}\dd\tau = 1 / \lfloor N / 2 \rfloor$, and $\|\omega^{(\lfloor N / 2 \rfloor)}\|_{L^1(\R)} \le 2\cdot 2^{\lfloor N / 2 \rfloor / 2}\sqrt{\lfloor N / 2 \rfloor !}$ yields
\[
    \|\rho_t^{(1)} - \tilde{\rho}_t^{(1)}\|_{\TV}
    \le 2\varepsilon \left(\frac{t}{\sqrt{2}(1 - t)}\right)^{\!\lfloor N / 2 \rfloor} \frac{1}{\sqrt{\lfloor N / 2 \rfloor !}}.
\]
Because $\mathrm{e}^{\lfloor N / 2 \rfloor} > \lfloor N / 2 \rfloor^{\lfloor N / 2 \rfloor} / \lfloor N / 2 \rfloor !$ and $N / (2\lfloor N / 2 \rfloor) \le 1 + 1/(2\lfloor N / 2 \rfloor) \le \mathrm{e}^{1/(2\lfloor N / 2 \rfloor)}$ for every $N \ge 3$, we have
\[
    \frac{1}{\sqrt{\lfloor N / 2 \rfloor !}}
    < \left(\frac{\mathrm{e}}{\lfloor N / 2 \rfloor}\right)^{\!\lfloor N / 2 \rfloor / 2},
    \qquad
    \left(\frac{N}{2\lfloor N / 2 \rfloor}\right)^{\!\lfloor N / 2 \rfloor / 2}
    \le \mathrm{e}^{1/4}.
\]
Combining both inequalities with monotonicity of $t \mapsto t / (1 - t)$ on $[0, t_0]$ yields
\[
    \|\rho_t^{(1)} - \tilde{\rho}_t^{(1)}\|_{\TV}
    \le 2\varepsilon \left(\frac{\sqrt{\mathrm{e}}\, t}{(1 - t)\sqrt{2\lfloor N / 2 \rfloor}}\right)^{\!\lfloor N / 2 \rfloor}
    \le 2\varepsilon\,\mathrm{e}^{1/4} \left(\frac{\sqrt{\mathrm{e}}\, t_0}{(1 - t_0)\sqrt{N}}\right)^{\!\lfloor \frac{N}{2} \rfloor}.
\]

\medskip\noindent\textbf{Step 4: Lifting to arbitrary $d \ge 1$ and sample complexity.}\enspace
For $d \ge 2$, define $\gamma$ and $\tilde{\gamma}$ by tensoring $\gamma^{(1)}$ and $\tilde{\gamma}^{(1)}$ on coordinate $1$ with the common independent factor $\mathcal{N}(0, \mathbf{I}_{d - 1}) \otimes \delta_0$ on coordinates $2, \ldots, d$.
By Fubini's theorem, tensoring with a common probability measure preserves total variation identically ($\|P_1 \otimes R - P_2 \otimes R\|_{\TV} = \|P_1 - P_2\|_{\TV}$), so both bounds in \eqref{eq:bulk_decay} hold verbatim for every $d \ge 1$.

Finally, given $M$ independent marginal draws at deterministic times $t_1, \ldots, t_M \in [0, t_0]$, subadditivity of total variation on product measures yields
\[
    \left\|\bigotimes_{j = 1}^{M} \rho_{t_j} - \bigotimes_{j = 1}^{M} \tilde{\rho}_{t_j}\right\|_{\TV}
    \le \sum_{j = 1}^{M} \|\rho_{t_j} - \tilde{\rho}_{t_j}\|_{\TV}
    \le 2\varepsilon\,\mathrm{e}^{1/4}\, M \left(\frac{\sqrt{\mathrm{e}}\, t_0}{(1 - t_0)\sqrt{N}}\right)^{\!\lfloor \frac{N}{2} \rfloor}.
\]
For hypothesis-independent random observation times $(t_1, \ldots, t_M) \in [0, t_0]^M$ with conditionally independent marginal draws $Z^{(j)} \sim \rho_{t_j}$ (respectively $\tilde{\rho}_{t_j}$), integrating this bound against the common law of $(t_1, \ldots, t_M)$ yields the same upper bound on the joint observation total variation.
By Le Cam's two-point testing inequality, distinguishing $\gamma$ from $\tilde{\gamma}$ with error probability at most $1/4$ requires joint total variation at least $1/2$, forcing
\[
    M
    = \Omega\!\left(\left(\frac{(1 - t_0)\sqrt{N}}{\sqrt{\mathrm{e}}\, t_0}\right)^{\!\lfloor \frac{N}{2} \rfloor}\right)
    = \exp\bigl(\Omega(N \log N)\bigr)
\]
for every fixed $t_0 \in (0, 1)$.
\end{proof}

\subsection{Endpoint Total-Variation Isometry}

\begin{remark}[Endpoint total-variation isometry]\label{rem:tv_isometry}
The uniform decay in \eqref{eq:bulk_decay} cannot extend to the full interval $[0, 1)$.
Indeed, for any probability distribution $\mu$ on $\R^d$ (with no moment assumption), any finite discrete target $\nu = \sum_{k = 1}^{N} w_k \delta_{y_k}$ ($N \ge 2$) with distinct atoms and separation $\delta := \min_{j \neq k} \|y_j - y_k\| > 0$, and any $\gamma, \tilde{\gamma} \in \Pi(\mu, \nu)$, marginal observations arbitrarily close to the discrete endpoint recover the full coupling separation in total variation:
\[
    \lim_{t \uparrow 1} \|\rho_t - \tilde{\rho}_t\|_{\TV}
    = \sup_{t \in [0, 1)} \|\rho_t - \tilde{\rho}_t\|_{\TV}
    = \|\gamma - \tilde{\gamma}\|_{\TV}
\]
(the singleton case $N = 1$ holds trivially since $\gamma = \tilde{\gamma}$).
\end{remark}

\begin{proof}
For each $t \in (0, 1)$, define the Borel nearest-atom decoder $\Phi_t(z) := (\hat{x}_t(z), \hat{y}_t(z))$, where $\hat{y}_t(z)$ selects the smallest-index atom $y_k$ minimizing $\|z - t y_k\|$ and
\[
    \hat{x}_t(z) := \frac{z - t \hat{y}_t(z)}{1 - t}.
\]
On the event $(1 - t)\|X\| < t\delta / 2$, every competing atom $y_k \neq Y$ satisfies
\[
    \|Z_t - t y_k\|
    = \bigl\|t(Y - y_k) + (1 - t)X\bigr\|
    \ge t\delta - (1 - t)\|X\|
    > \frac{t\delta}{2}
    > (1 - t)\|X\|
    = \|Z_t - t Y\|.
\]
Hence $\hat{y}_t(Z_t) = Y$ and $\Phi_t(Z_t) = (X, Y)$ on this event.
By the coupling inequality for total variation,
\[
    \bigl\|(\Phi_t)_\# \rho_t - \gamma\bigr\|_{\TV}
    \le \mu\!\left(\|X\| \ge \frac{t\delta}{2(1 - t)}\right),
\]
and the identical upper bound holds for $\|(\Phi_t)_\# \tilde{\rho}_t - \tilde{\gamma}\|_{\TV}$.
Combining the triangle inequality with data-processing contraction of total variation under measurable maps yields
\[
    \|\gamma - \tilde{\gamma}\|_{\TV} - 2\,\mu\!\left(\|X\| \ge \frac{t\delta}{2(1 - t)}\right)
    \le \|\rho_t - \tilde{\rho}_t\|_{\TV}
    \le \|\gamma - \tilde{\gamma}\|_{\TV}.
\]
Letting $t \uparrow 1$ sends the tail probability to $0$ and establishes the identity.
\end{proof}

\newpage
\section{Proofs for \texorpdfstring{Section~\ref{sec:variance}}{Section 5} (Theorem 3, Corollary 1, and Proposition 1)}\label{app:thm3}

\subsection{Proof of \texorpdfstring{Theorem~\ref{thm:gradient_cov}}{Theorem 3}}

\begin{proof}
We establish the three parts in order.

\medskip\noindent\textbf{Part (i): Covariance identity and divergence-free stress.}\enspace
Let $\tilde{\gamma} \in \Pi(\mu, \nu)$ be same-flow with $\gamma$ and satisfy $\E\|\nabla\ell_{\tilde{\gamma}}(\theta)\|^2 < \infty$.
By Lemma~\ref{lem:decomp},
\[
    \mathcal{L}_\gamma(\theta) = \mathcal{L}_{\tilde{\gamma}}(\theta) < \infty.
\]
Conditioning $\nabla\ell_\gamma(\theta) = 2\,\mathbf{J}_\theta(t, Z_t)^\top(u_\theta(t, Z_t) - (Y - X))$ on $(t, Z_t)$ gives
\[
    \E_\gamma\bigl[\nabla\ell_\gamma(\theta) \mid t, Z_t = z\bigr]
    = 2\,\mathbf{J}_\theta(t, z)^\top \bigl(u_\theta(t, z) - u_t(z)\bigr),
    \qquad
    \Cov_\gamma\bigl(\nabla\ell_\gamma(\theta) \mid t, Z_t = z\bigr)
    = 4\,\mathbf{J}_\theta(t, z)^\top \mathbf{D}_t(z)\,\mathbf{J}_\theta(t, z).
\]
By conditional Jensen's inequality and Tonelli's theorem, the conditional mean has finite $L^2$ norm and
\[
    \E\bigl[\|\nabla\ell_\gamma(\theta)\|^2\bigr]
    = 4\int_0^1 \int_{\R^d} \Bigl(\bigl\|\mathbf{J}_\theta(t, z)^\top \bigl(u_\theta(t, z) - u_t(z)\bigr)\bigr\|^2
      + \tr\bigl(\mathbf{J}_\theta(t, z)^\top \mathbf{D}_t(z)\,\mathbf{J}_\theta(t, z)\bigr)\Bigr)\,\rho_t(\dif z)\dd t < \infty.
\]
Because $\mathbf{J}_\theta^\top \mathbf{D}_t \mathbf{J}_\theta$ is symmetric positive semidefinite, every entry is bounded in modulus by its trace, hence integrable against $\rho_t(\dif z)\dd t$ (and likewise for $\tilde{\gamma}$).
Since the conditional mean depends only on $(\rho_t, u_t)$, we have
\[
    \E[\nabla\ell_\gamma(\theta)] = \E[\nabla\ell_{\tilde{\gamma}}(\theta)],
\]
and the law of total covariance gives
\[
    \Cov\bigl(\nabla\ell_\gamma(\theta)\bigr)
    = \Cov\Bigl(2\,\mathbf{J}_\theta(t, Z_t)^\top\bigl(u_\theta(t, Z_t) - u_t(Z_t)\bigr)\Bigr)
      + 4\int_0^1 \int_{\R^d} \mathbf{J}_\theta(t, z)^\top \mathbf{D}_t(z)\,\mathbf{J}_\theta(t, z)\,\rho_t(\dif z)\dd t.
\]
Subtracting the corresponding identity for $\tilde{\gamma}$ cancels the first term and yields \eqref{eq:grad_cov_diff}.
The zero-integral and weak divergence-free constraints in \eqref{eq:div_free} are proved in Lemma~\ref{lem:stress}.

\medskip\noindent\textbf{Part (ii): Symmetric-gradient invariance.}\enspace
Assume $\mu$ and $\nu$ have finite $(2 + q)$-th absolute moments ($q \ge 0$), and let $\tilde{\gamma} \in \Pi(\mu, \nu)$ be same-flow with $\gamma$ with $\E\|\nabla\ell_{\tilde{\gamma}}(\theta)\|^2 < \infty$.
By Part~(i) and Tonelli's theorem, for Lebesgue-almost every $t \in [0, 1]$ both \eqref{eq:sym_grad} holds (with $C(t) < \infty$ and $\varphi_t \in C^1(\R^d, \R^d)$) and
\begin{equation}\label{eq:app_slice_l1}
    \int_{\R^d} \tr\Bigl(\mathbf{J}_\theta(t, z)^\top \bigl(\mathbf{D}_t(z) + \tilde{\mathbf{D}}_t(z)\bigr)\mathbf{J}_\theta(t, z)\Bigr)\,\rho_t(\dif z) < \infty.
\end{equation}

Fix any such $t \in [0, 1]$.
Choose a smooth cutoff $\chi \in C_c^\infty(\R^d)$ satisfying $0 \le \chi \le 1$, $\chi(w) = 1$ for $\|w\| \le 1$, and $\chi(w) = 0$ for $\|w\| \ge 2$, and set $\chi_R(z) := \chi(z / R)$ for $R \ge 1$.
Since $\chi_R \varphi_t \in C_c^1(\R^d; \R^d)$, testing \eqref{eq:app_div_weak} in Lemma~\ref{lem:stress}(ii) against $\phi = \chi_R \varphi_t$ and using symmetry of $\mathbf{D}_t - \tilde{\mathbf{D}}_t$ together with $\mathbf{J}_\theta \mathbf{J}_\theta^\top = \frac{1}{2}(\partial_z \varphi_t + \partial_z \varphi_t^\top)$ gives
\[
    \int_{\R^d} \chi_R(z)\,\tr\Bigl(\mathbf{J}_\theta(t, z)^\top \bigl(\mathbf{D}_t(z) - \tilde{\mathbf{D}}_t(z)\bigr)\mathbf{J}_\theta(t, z)\Bigr)\,\rho_t(\dif z)
    = -\frac{1}{R}\int_{\R^d} \varphi_t(z)^\top \bigl(\mathbf{D}_t(z) - \tilde{\mathbf{D}}_t(z)\bigr)\nabla\chi(z / R)\,\rho_t(\dif z).
\]
As $R \to \infty$, $\chi_R(z) \to 1$ with $|\chi_R| \le 1$, so by \eqref{eq:app_slice_l1} and dominated convergence the left-hand side converges to
\[
    \int_{\R^d} \tr\Bigl(\mathbf{J}_\theta(t, z)^\top \bigl(\mathbf{D}_t(z) - \tilde{\mathbf{D}}_t(z)\bigr)\mathbf{J}_\theta(t, z)\Bigr)\,\rho_t(\dif z).
\]

On the right-hand side, $\nabla\chi(z / R)$ is supported in $\{R \le \|z\| \le 2R\}$, where \eqref{eq:sym_grad} gives
\[
    \frac{\|\varphi_t(z)\|}{R}
    \le C(t)\left(\frac{1}{R} + \frac{\|z\|^{1 + q}}{R}\right)
    \le C(t)\bigl(1 + 2\|z\|^q\bigr).
\]
Moreover, for both $\gamma$ and $\tilde{\gamma}$,
\[
    \int_{\R^d} \bigl(1 + \|z\|^q\bigr)\,\|\mathbf{D}_t(z)\|_F\,\rho_t(\dif z)
    \le \E_\gamma\!\left[\bigl(1 + \|Z_t\|^q\bigr)\|Y - X - u_t(Z_t)\|^2\right]
    < \infty.
\]
Indeed, when $q = 0$ this holds by finite second moments; when $q > 0$ it follows from H\"older's inequality with exponents $(2 + q)/q$ and $(2 + q)/2$, using $\E_\gamma[\|Z_t\|^{2 + q}] < \infty$ and conditional Jensen's inequality:
\[
    \E_\gamma\!\left[\|Y - X - u_t(Z_t)\|^{2 + q}\right]
    \le 2^{2 + q}\,\E_\gamma\!\left[\|Y - X\|^{2 + q}\right]
    < \infty.
\]
Thus the right-hand integrand vanishes pointwise as $R \to \infty$ while remaining dominated by the $L^1(\rho_t)$ envelope
\[
    2 C(t)\|\nabla\chi\|_\infty (1 + \|z\|^q)\bigl(\|\mathbf{D}_t(z)\|_F + \|\tilde{\mathbf{D}}_t(z)\|_F\bigr).
\]
By dominated convergence, the right-hand side tends to $0$ as $R \to \infty$.
Hence the spatial trace integral vanishes for almost every $t \in [0, 1]$, and integrating over $t \in [0, 1]$ in \eqref{eq:grad_cov_diff} proves
\[
    \tr\Cov(\nabla\ell_{\tilde{\gamma}}(\theta)) = \tr\Cov(\nabla\ell_\gamma(\theta)).
\]

\medskip\noindent\textbf{Part (iii): Exact Saint-Venant duality~\eqref{eq:sv_duality}.}\enspace
Write $\mathbf{K}_t(z) := \mathbf{J}_\theta(t, z)\mathbf{J}_\theta(t, z)^\top \in C^2(\R^d)$.
By Lemma~\ref{lem:sv_algebra}(i), $\kappa_{u,v}(\theta; t, z)$ admits the directional-derivative expansion \eqref{eq:app_kappa_expanded}.

Let $\tilde{f} = f + \varepsilon\, P_{u,v}^2 \psi$ define a same-flow coupling $\tilde{\gamma} \in \Pi(\mu, \nu)$ as in Theorem~\ref{thm:continuous_gaussian}(i), with $\psi \in C_c^\infty(B)$ and $f \ge c_0 > 0$ a.e.\ on $B$.
Since
\[
    0 \le \tilde{f} \le \left(1 + \frac{|\varepsilon|\,\|P_{u,v}^2 \psi\|_\infty}{c_0}\right) f
    \qquad \text{a.e.\ on } \R^{2d},
\]
we immediately obtain
\[
    \E_{\tilde{\gamma}}\!\left[\|\nabla\ell_{\tilde{\gamma}}(\theta)\|^2\right]
    \le \left(1 + \frac{|\varepsilon|\,\|P_{u,v}^2 \psi\|_\infty}{c_0}\right) \E_\gamma\!\left[\|\nabla\ell_\gamma(\theta)\|^2\right]
    < \infty,
\]
so Part~(i) applies to $\tilde{\gamma}$.

Define the compact reachable set
\[
    K_B := \bigl\{(1 - t)x + ty : t \in [0, 1],\; (x, y) \in \bar{B}\bigr\} \subset \R^d.
\]
By assumption,
\[
    \sup_{(t, z) \in [0, 1] \times K_B} \|\partial_z^\alpha \mathbf{J}_\theta(t, z)\|_F < \infty
\]
for every spatial multi-index $|\alpha| \le 2$.
For any $t \in [0, 1]$ and $z \notin K_B$, every $(x, y)$ with $(1 - t)x + ty = z$ lies outside $\bar{B}$, so $\tilde{f} = f$ on that slice and hence $\tilde{\mathbf{D}}_t(z) = \mathbf{D}_t(z)$ for $\rho_t$-a.e.\ $z \notin K_B$.
On $K_B$, uniform boundedness of $\|\mathbf{J}_\theta\|_F$ and finite second moments of $\mu, \nu$ guarantee that both
\[
    \int_0^1 \int_{K_B} \|\mathbf{J}_\theta^\top u_t\|^2 \rho_t(\dif z)\dd t\qquad\text{and}\qquad \int_0^1 \E[\Ind\{Z_t \in K_B\}\|\mathbf{J}_\theta(t, Z_t)^\top(Y - X)\|^2]\dd t
\]
are finite under $\gamma$ and $\tilde{\gamma}$.
Writing
\[
    \tr\bigl(\mathbf{J}_\theta^\top \tilde{\mathbf{D}}_t \mathbf{J}_\theta\bigr)
    = \E_{\tilde{\gamma}}\!\left[\|\mathbf{J}_\theta(t, Z_t)^\top(Y - X)\|^2 \mid Z_t = z\right]
      - \bigl\|\mathbf{J}_\theta(t, z)^\top u_t(z)\bigr\|^2
\]
on $K_B$ and cancelling the identical $u_t$ term gives
\begin{align*}
    &\tr\Cov\bigl(\nabla\ell_{\tilde{\gamma}}(\theta)\bigr) - \tr\Cov\bigl(\nabla\ell_\gamma(\theta)\bigr) \\
    ={}& 4\int_0^1 \int_{K_B} \tr\Bigl(\mathbf{J}_\theta(t, z)^\top\bigl(\tilde{\mathbf{D}}_t(z) - \mathbf{D}_t(z)\bigr)\mathbf{J}_\theta(t, z)\Bigr)\,\rho_t(\dif z)\dd t \\
    ={}& 4\varepsilon \int_0^1 \int_B \bigl\|\mathbf{J}_\theta\bigl(t, (1 - t)x + ty\bigr)^\top(y - x)\bigr\|^2 (P_{u,v}^2 \psi)(x, y)\dd x\dd y\dd t,
\end{align*}
since $(x, y) \in \operatorname{supp}(\psi) \subset B$ implies $(1 - t)x + ty \in K_B$.

For each fixed $t \in [0, 1]$, perform the unimodular linear change of variables
\[
    (z, w) := \bigl((1 - t)x + ty,\; y - x\bigr),
    \qquad
    (x, y) = \bigl(z - tw,\; z + (1 - t)w\bigr),
\]
which has Jacobian determinant $1$.
By the chain rule,
\[
    u^\top \nabla_x = (1 - t)(u^\top \nabla_z) - u^\top \nabla_w,
    \qquad
    v^\top \nabla_y = t(v^\top \nabla_z) + v^\top \nabla_w,
\]
so all $t$-dependent terms cancel identically in $P_{u,v}$:
\begin{align*}
    P_{u,v}
    ={}& \bigl((1 - t)(u^\top\nabla_z) - u^\top\nabla_w\bigr)\bigl(t(v^\top\nabla_z) + v^\top\nabla_w\bigr)
         - \bigl((1 - t)(v^\top\nabla_z) - v^\top\nabla_w\bigr)\bigl(t(u^\top\nabla_z) + u^\top\nabla_w\bigr) \\
    ={}& (u^\top\nabla_z)(v^\top\nabla_w) - (v^\top\nabla_z)(u^\top\nabla_w).
\end{align*}
Set $\psi_t(z, w) := \psi(z - tw, z + (1 - t)w) \in C_c^\infty(\R^{2d})$.
Expanding
\[
    P_{u,v}^2 \psi_t
    = (u^\top\nabla_z)^2(v^\top\nabla_w)^2 \psi_t
      + (v^\top\nabla_z)^2(u^\top\nabla_w)^2 \psi_t
      - 2(u^\top\nabla_z)(v^\top\nabla_z)(u^\top\nabla_w)(v^\top\nabla_w)\psi_t,
\]
we integrate by parts first twice in $w$ against the quadratic form $w^\top \mathbf{K}_t(z) w$, using
\[
    (v^\top\nabla_w)^2\bigl(w^\top \mathbf{K}_t w\bigr) = 2\,v^\top \mathbf{K}_t v,
    \qquad
    (u^\top\nabla_w)^2\bigl(w^\top \mathbf{K}_t w\bigr) = 2\,u^\top \mathbf{K}_t u,
    \qquad
    (u^\top\nabla_w)(v^\top\nabla_w)\bigl(w^\top \mathbf{K}_t w\bigr) = 2\,u^\top \mathbf{K}_t v,
\]
and then twice in $z$ (requiring only $C^2$ regularity of $\mathbf{K}_t$ and compact support of $\psi_t$).
Comparing with \eqref{eq:app_kappa_expanded} yields
\[
    \int_{\R^{2d}} \bigl(w^\top \mathbf{K}_t(z) w\bigr)(P_{u,v}^2 \psi_t)(z, w)\dd z\dd w
    = 2\int_{\R^{2d}} \psi_t(z, w)\,\kappa_{u,v}(\theta; t, z)\dd z\dd w.
\]
Changing variables back to $(x, y)$ and integrating over $t \in [0, 1]$ (justified by Fubini's theorem under compact support of $\psi$ and the local uniform derivative bounds on $[0, 1] \times K_B$) yields \eqref{eq:sv_duality}.

Finally, suppose
\[
    (x, y) \mapsto \int_0^1 \kappa_{u,v}(\theta; t, (1 - t)x + ty)\dd t
\]
does not vanish identically on $B$ for some $u, v \in \R^d$.
By dominated convergence under the local uniform derivative bounds, this integral is continuous on $B$ and therefore keeps a strict sign on a smaller nonempty open ball $B' \subset B$.
Choosing a nonnegative nonzero $\psi \in C_c^\infty(B')$ yields a nonzero integral in \eqref{eq:sv_duality}, so sufficiently small $\varepsilon > 0$ and $\varepsilon < 0$ produce same-flow perturbations $\tilde{f} = f + \varepsilon\, P_{u,v}^2 \psi$ that strictly increase and strictly decrease $\tr\Cov(\nabla\ell(\theta))$.
\end{proof}

\subsection{Proof of the Time-Separable Converse Remark}

\begin{proof}
Under the hypotheses of Theorem~\ref{thm:gradient_cov}(iii), suppose
\[
    \mathbf{J}_\theta(t, z) = T(t)\mathbf{J}_{\mathrm{sp}}(z)
\]
with $\mathbf{J}_{\mathrm{sp}} \in C^2(\R^d)$ and $\int_0^1 T(t)^2\dd t > 0$, and suppose $f$ is bounded below a.e.\ by a strictly positive constant on every compact subset of $\R^{2d}$.
Define the spatial kernel and its sectional incompatibility
\[
    \mathbf{K}_{\mathrm{sp}}(z) := \mathbf{J}_{\mathrm{sp}}(z)\mathbf{J}_{\mathrm{sp}}(z)^\top \in C^2(\R^d),
    \qquad
    \kappa_{u,v}^{\mathrm{sp}}(z) := \diver_z\diver_z\bigl((u \wedge v)\mathbf{K}_{\mathrm{sp}}(z)(u \wedge v)^\top\bigr),
\]
so that $\kappa_{u,v}(\theta; t, z) = T(t)^2 \kappa_{u,v}^{\mathrm{sp}}(z)$.

First, suppose
\[
    \mathbf{K}_{\mathrm{sp}} = \frac{1}{2}(\partial_z \varphi + \partial_z \varphi^\top)
\]
for some $\varphi \in C^3(\R^d, \R^d)$.
Then
\[
    v^\top \mathbf{K}_{\mathrm{sp}} v = (v^\top\nabla_z)(v^\top\varphi),
    \qquad
    u^\top \mathbf{K}_{\mathrm{sp}} u = (u^\top\nabla_z)(u^\top\varphi),
    \qquad
    2\,u^\top \mathbf{K}_{\mathrm{sp}} v = (u^\top\nabla_z)(v^\top\varphi) + (v^\top\nabla_z)(u^\top\varphi).
\]
Substituting these expressions into \eqref{eq:app_kappa_expanded} and invoking equality of mixed third partial derivatives of $\varphi \in C^3(\R^d, \R^d)$ gives
\[
    \kappa_{u,v}^{\mathrm{sp}}
    = (u^\top\nabla_z)^2(v^\top\nabla_z)(v^\top\varphi)
      + (v^\top\nabla_z)^2(u^\top\nabla_z)(u^\top\varphi)
      - (u^\top\nabla_z)(v^\top\nabla_z)\bigl((u^\top\nabla_z)(v^\top\varphi) + (v^\top\nabla_z)(u^\top\varphi)\bigr)
    = 0
\]
for all $u, v \in \R^d$.
Hence \eqref{eq:sv_duality} equals $0$ for every local perturbation over every open ball $B \subset \R^{2d}$.

Conversely, suppose every local perturbation $\tilde{f} = f + \varepsilon\, P_{u,v}^2 \psi$ over every open ball $B \subset \R^{2d}$ preserves $\tr\Cov(\nabla\ell(\theta))$.
If $\mathbf{J}_{\mathrm{sp}} \equiv \mathbf{0}$, taking $\varphi \equiv 0$ works trivially; otherwise the local uniform boundedness hypothesis of Theorem~\ref{thm:gradient_cov}(iii) forces $T$ to be bounded on $[0, 1]$, so by dominated convergence
\[
    (x, y) \longmapsto \int_0^1 T(t)^2 \kappa_{u,v}^{\mathrm{sp}}\bigl((1 - t)x + ty\bigr)\dif t
\]
is continuous on $\R^{2d}$.
By \eqref{eq:sv_duality}, this continuous function vanishes everywhere on $\R^{2d}$ for all $u, v \in \R^d$.
Evaluating on the diagonal $x = y = z$ yields
\[
    \left(\int_0^1 T(t)^2\dd t\right)\kappa_{u,v}^{\mathrm{sp}}(z) = 0,
\]
and therefore $\kappa_{u,v}^{\mathrm{sp}}(z) = 0$ for all $z \in \R^d$ and all $u, v \in \R^d$.
By Lemma~\ref{lem:sv_algebra}(iii), the four-index Saint-Venant tensor $S_{ik, j\ell}$ of $\mathbf{K}_{\mathrm{sp}}$ vanishes identically on $\R^d$.

We now reconstruct $\varphi \in C^3(\R^d, \R^d)$ explicitly via two radial integrations from the origin (the Ces\`aro--Volterra construction; \citealp{ciarlet2005}).
First, for $1 \le i, j, k \le d$, define
\[
    G_{ijk}(z) := \partial_{z_j} K_{\mathrm{sp}, ik}(z) - \partial_{z_i} K_{\mathrm{sp}, jk}(z) \in C^1(\R^d)
\]
and set the skew-symmetric matrix field
\[
    \Omega_{ij}(z)
    := \int_0^1 \sum_{k = 1}^{d} G_{ijk}(s z)\,z_k \dd s.
\]
Direct expansion gives the curl identity
\[
    \partial_{z_\ell} G_{ijk} - \partial_{z_k} G_{ij\ell}
    = S_{ij, k\ell}
    = 0.
\]
Differentiating under the integral sign therefore yields
\[
    \partial_{z_\ell}\Omega_{ij}(z)
    = \int_0^1 G_{ij\ell}(s z)\dd s
      + \int_0^1 \sum_{k = 1}^{d} s\,\partial_{z_k} G_{ij\ell}(s z)\,z_k \dd s
    = \int_0^1 \frac{\dif}{\dif s}\bigl(s\, G_{ij\ell}(s z)\bigr)\dif s
    = G_{ij\ell}(z) \in C^1(\R^d),
\]
so $\Omega_{ij} \in C^2(\R^d)$ with $\Omega_{ji} = -\Omega_{ij}$.

Second, define
\[
    H_{ij}(z) := K_{\mathrm{sp}, ij}(z) + \Omega_{ij}(z) \in C^2(\R^d)
\]
and set
\[
    \varphi_i(z)
    := \int_0^1 \sum_{j = 1}^{d} H_{ij}(s z)\,z_j \dd s.
\]
Since
\[
    \partial_{z_k} H_{ij} - \partial_{z_j} H_{ik}
    = \partial_{z_k} K_{\mathrm{sp}, ij} + G_{ijk}
      - \partial_{z_j} K_{\mathrm{sp}, ik} - G_{ikj}
    = 0,
\]
the exact same radial integration by parts gives $\partial_{z_k} \varphi_i(z) = H_{ik}(z) \in C^2(\R^d)$ for all $i, k$.
Hence $\varphi \in C^3(\R^d, \R^d)$ and
\[
    \frac{1}{2}\bigl(\partial_z \varphi + \partial_z \varphi^\top\bigr)
    = \frac{1}{2}\bigl(\mathbf{H} + \mathbf{H}^\top\bigr)
    = \mathbf{K}_{\mathrm{sp}}
    = \mathbf{J}_{\mathrm{sp}} \mathbf{J}_{\mathrm{sp}}^\top,
\]
with no growth condition required on $\varphi$.
\end{proof}

\subsection{Proof of \texorpdfstring{Corollary~\ref{cor:architecture}}{Corollary 1}}

\begin{proof}
\textbf{Part (i): Coordinate-decoupled models.}\enspace
Suppose $d \ge 2$ and
\[
    u_\theta(t, z) = (u_{1, \theta_1}(t, z_1), \ldots, u_{d, \theta_d}(t, z_d))^\top
\]
has disjoint parameter blocks $\theta = (\theta_1, \ldots, \theta_d)$.
For each coordinate $i \in \{1, \ldots, d\}$, the $(i, i)$-block of \eqref{eq:grad_cov_diff} is
\[
    \Cov\bigl(\nabla_{\theta_i} \ell_\gamma(\theta)\bigr)
      - \Cov\bigl(\nabla_{\theta_i} \ell_{\tilde{\gamma}}(\theta)\bigr)
    = 4\int_0^1 \int_{\R^d}
      \bigl(\nabla_{\theta_i} u_{i, \theta_i}(t, z_i)\bigr)\bigl(\nabla_{\theta_i} u_{i, \theta_i}(t, z_i)\bigr)^\top
      \bigl(D_{t, ii}(z) - \tilde{D}_{t, ii}(z)\bigr)\,\rho_t(\dif z)\dd t.
\]

Fix $t \in [0, 1]$ and any scalar test function $\psi \in C_c^\infty(\R)$.
Choose $\chi \in C_c^\infty(\R^{d - 1})$ with $0 \le \chi \le 1$, $\chi = 1$ on the unit ball, and $\chi = 0$ outside radius $2$, and set
\[
    \phi_R(z) := \psi(z_i)\,\chi(z_{-i}/R)\,e_i \in C_c^\infty(\R^d; \R^d)
    \qquad (R \ge 1),
\]
where $z_{-i} \in \R^{d - 1}$ drops the $i$-th coordinate.
Testing \eqref{eq:app_div_weak} (Lemma~\ref{lem:stress}(ii)) against $\phi_R$ and using symmetry of $\mathbf{D}_t - \tilde{\mathbf{D}}_t$ gives
\begin{align*}
    0
    ={}& \int_{\R^d} \psi'(z_i)\,\chi(z_{-i}/R)\,\bigl(D_{t, ii}(z) - \tilde{D}_{t, ii}(z)\bigr)\,\rho_t(\dif z) \\
       & + \sum_{j \neq i} \int_{\R^d} \psi(z_i)\,\partial_{z_j}\!\bigl(\chi(z_{-i}/R)\bigr)\,\bigl(D_{t, ij}(z) - \tilde{D}_{t, ij}(z)\bigr)\,\rho_t(\dif z),
\end{align*}
where $|\partial_{z_j}(\chi(z_{-i}/R))| \le R^{-1}\|\nabla\chi\|_\infty$ for every $j \neq i$.
Since each entry of $(\mathbf{D}_t - \tilde{\mathbf{D}}_t)\rho_t$ is a finite signed Borel measure on $\R^d$, letting $R \to \infty$ via dominated convergence eliminates the $j \neq i$ sum and leaves
\[
    \int_{\R^d} \psi'(z_i)\,\bigl(D_{t, ii}(z) - \tilde{D}_{t, ii}(z)\bigr)\,\rho_t(\dif z) = 0
    \qquad \forall\, \psi \in C_c^\infty(\R).
\]
Thus the one-dimensional pushforward signed measure of $(D_{t, ii} - \tilde{D}_{t, ii})\rho_t$ onto the $z_i$-axis has zero distributional derivative; any such distribution on $\R$ is a constant multiple of Lebesgue measure, and finite total variation forces that constant to be $0$.
Consequently, the finite nonnegative Borel measures $D_{t, ii}\rho_t$ and $\tilde{D}_{t, ii}\rho_t$ share the exact same $z_i$-marginal on $\R$ for every $t \in [0, 1]$.

By the conditional second-moment decomposition in Theorem~\ref{thm:gradient_cov}(i),
\[
    \int_0^1 \int_{\R^d} \bigl\|\nabla_{\theta_i} u_{i, \theta_i}(t, z_i)\bigr\|^2
    \bigl(D_{t, ii}(z) + \tilde{D}_{t, ii}(z)\bigr)\,\rho_t(\dif z)\dd t < \infty.
\]
Hence for almost every $t \in [0, 1]$, every entry of $(\nabla_{\theta_i} u_{i, \theta_i}(t, z_i))(\nabla_{\theta_i} u_{i, \theta_i}(t, z_i))^\top$ is integrable against both $D_{t, ii}\rho_t$ and $\tilde{D}_{t, ii}\rho_t$ and depends only on $z_i$.
By the image-measure formula, its integrals against $D_{t, ii}\rho_t$ and $\tilde{D}_{t, ii}\rho_t$ coincide for almost every $t \in [0, 1]$, yielding
\[
    \Cov(\nabla_{\theta_i}\ell_\gamma(\theta)) = \Cov(\nabla_{\theta_i}\ell_{\tilde{\gamma}}(\theta))
\]
for all $i = 1, \ldots, d$; summing traces gives invariance of $\tr\Cov(\nabla\ell(\theta))$.

When $d = 1$, testing \eqref{eq:app_div_weak} directly against $\psi \in C_c^\infty(\R)$ shows that the scalar finite signed measure $(D_t - \tilde{D}_t)\rho_t$ has zero distributional derivative and therefore vanishes identically on $\R$, meaning $D_t(z) = \tilde{D}_t(z)$ for $\rho_t$-a.e.\ $z$, so the entire matrix \eqref{eq:grad_cov_diff} equals $\mathbf{0}$.

\medskip\noindent\textbf{Part (ii): Full-rank impossibility.}\enspace
Suppose $\Cov(\nabla\ell_{\tilde{\gamma}}(\theta)) = \mathbf{0}$ for some same-flow coupling $\tilde{\gamma} \in \Pi(\mu, \nu)$.
By the law of total covariance from Theorem~\ref{thm:gradient_cov}(i), both nonnegative terms in $\tr\Cov(\nabla\ell_{\tilde{\gamma}}(\theta))$ vanish, giving
\[
    \int_0^1 \int_{\R^d} \tr\bigl(\mathbf{J}_\theta(t, z)^\top \tilde{\mathbf{D}}_t(z)\,\mathbf{J}_\theta(t, z)\bigr)\,\rho_t(\dif z)\dd t = 0.
\]
Hence
\[
    \mathbf{J}_\theta(t, z)^\top \tilde{\mathbf{D}}_t(z)\,\mathbf{J}_\theta(t, z) = \mathbf{0}
\]
for $\rho_t$-a.e.\ $z$ and a.e.\ $t \in [0, 1]$.
Whenever $\rank\mathbf{J}_\theta(t, z) = d$, the linear map $\mathbf{J}_\theta(t, z) : \R^p \to \R^d$ is surjective (equivalently, $\mathbf{J}_\theta(t, z)^\top$ is injective on $\R^d$), so $\tilde{\mathbf{D}}_t(z) \succeq \mathbf{0}$ forces $\tilde{\mathbf{D}}_t(z) = \mathbf{0}$.
For almost every time $t$ in the hypothesized positive-measure set, this gives $\tilde{\mathbf{D}}_t(z) = \mathbf{0}$ for $\rho_t$-a.e.\ $z$, contradicting the zero-integral identity \eqref{eq:app_zero_int}:
\[
    \int_{\R^d} \tr\tilde{\mathbf{D}}_t(z)\,\rho_t(\dif z)
    = \int_{\R^d} \tr\mathbf{D}_t(z)\,\rho_t(\dif z)
    = \E_\gamma\!\left[\|Y - X - u_t(Z_t)\|^2\right] > 0.
\]

\medskip\noindent\textbf{Part (iii): Output-bias invariance and floor.}\enspace
When $u_\theta(t, z) = \tilde{u}_w(t, z) + \mathbf{B}b$ with $z$-independent $\mathbf{B} \in \R^{d \times c}$, the parameter Jacobian block for $b$ is $\partial_b u_\theta(t, z) = \mathbf{B}$.
Applying \eqref{eq:grad_cov_diff} to the $b$-block and invoking \eqref{eq:app_zero_int} gives
\[
    \Cov\bigl(\nabla_b \ell_\gamma(\theta)\bigr) - \Cov\bigl(\nabla_b \ell_{\tilde{\gamma}}(\theta)\bigr)
    = 4\int_0^1 \mathbf{B}^\top\!\left(\int_{\R^d} \bigl(\mathbf{D}_t(z) - \tilde{\mathbf{D}}_t(z)\bigr)\,\rho_t(\dif z)\right)\mathbf{B}\dd t
    = \mathbf{0}.
\]
When $\mathbf{B} = \mathbf{I}_d$ and $\int_0^1 \E_\gamma[\|Y - X - u_t(Z_t)\|^2]\dd t > 0$, retaining only the $b$-block and applying the law of total covariance yields
\begin{align*}
    \tr\Cov\bigl(\nabla\ell_{\tilde{\gamma}}(\theta)\bigr)
    \ge \tr\Cov\bigl(\nabla_b \ell_{\tilde{\gamma}}(\theta)\bigr)
    \ge{}& 4\int_0^1 \int_{\R^d} \tr\tilde{\mathbf{D}}_t(z)\,\rho_t(\dif z)\dd t \\
    ={}& 4\int_0^1 \int_{\R^d} \tr\mathbf{D}_t(z)\,\rho_t(\dif z)\dd t
     = 4\int_0^1 \E_\gamma\!\left[\|Y - X - u_t(Z_t)\|^2\right]\dif t > 0,
\end{align*}
establishing \eqref{eq:bias_floor}.
\end{proof}

\subsection{Proof of \texorpdfstring{Proposition~\ref{prop:quantization_bridge}}{Proposition 1} and Gaussian Grid Rate}

\begin{proof}
Write $Z_{t, N} := (1 - t)X + t Y_N$ and $Z_t := (1 - t)X + t Y$.
Since $\mu$ and $\nu$ have finite fourth moments and $Y_N$ takes at most $N$ values, both $Z_t$ and $Z_{t, N}$ have finite fourth moments under $\gamma$ and $\tilde{\gamma}$.

\medskip\noindent\textbf{Step 1: Proof of the $2$-Wasserstein bound~\eqref{eq:quant_w2}.}\enspace
Under $\gamma$, the pair $(Z_{t, N}, Z_t)$ couples $\rho_{t, N}$ and $\rho_t$, with $\|Z_{t, N} - Z_t\| = t\|Y_N - Y\|$.
Therefore, for every $t \in [0, 1]$,
\[
    W_2(\rho_{t, N}, \rho_t)
    \le \bigl(\E_\gamma[\|Z_{t, N} - Z_t\|^2]\bigr)^{1/2}
    = t\,\bigl(\E_\nu[\|Y - Y_N\|^2]\bigr)^{1/2}
    \le \bigl(\E_\nu[\|Y - Y_N\|^2]\bigr)^{1/2}.
\]
Because $\tilde{\gamma}$ shares both the $Y$-marginal $\nu$ and the marginal path $\rho_t$, the exact same bound holds for $W_2(\tilde{\rho}_{t, N}, \rho_t)$.
Applying the triangle inequality for $W_2$ and taking the supremum over $t \in [0, 1]$ yields \eqref{eq:quant_w2}.

\medskip\noindent\textbf{Step 2: Proof of the objective and gradient-variance bounds~\eqref{eq:quant_gap}.}\enspace
Let $L < \infty$ be a uniform Lipschitz constant in $z$ for both $z \mapsto u_\theta(t, z)$ (Euclidean norm) and $z \mapsto \mathbf{J}_\theta(t, z)$ (Frobenius norm) across $(\theta, t) \in \Theta \times [0, 1]$, and note that
\[
    \sup_{\theta \in \Theta,\; t \in [0, 1]} \Bigl(\|u_\theta(t, 0)\| + \|\mathbf{J}_\theta(t, 0)\|_F\Bigr) < \infty.
\]
Couple $\gamma$ and $\gamma_N$ on the same probability space via $(t, X, Y, Y_N)$ with independent $t \sim \Unif[0, 1]$, so that
\[
    \ell_\gamma(\theta) = \|u_\theta(t, Z_t) - (Y - X)\|^2\qquad\text{and}\qquad \ell_{\gamma_N}(\theta) = \|u_\theta(t, Z_{t, N}) - (Y_N - X)\|^2.
\]
By the triangle inequality and $L$-Lipschitz continuity of $u_\theta$, the velocity residuals satisfy
\[
    \bigl\|\bigl(u_\theta(t, Z_{t, N}) - (Y_N - X)\bigr) - \bigl(u_\theta(t, Z_t) - (Y - X)\bigr)\bigr\|
    \le \|u_\theta(t, Z_{t, N}) - u_\theta(t, Z_t)\| + \|Y_N - Y\|
    \le (L + 1)\|Y - Y_N\|,
\]
while linear growth in $(X, Y)$ and Minkowski's inequality provide a finite constant $K_1 < \infty$ (depending only on $L$, $\sup_{\theta, t}(\|u_\theta(t, 0)\| + \|\mathbf{J}_\theta(t, 0)\|_F)$, $\|X\|_{L^4}$, and $\|Y\|_{L^4}$) such that whenever $\E_\nu[\|Y - Y_N\|^4] \le 1$, for all $\theta \in \Theta$,
\[
    \bigl\|u_\theta(t, Z_t) - (Y - X)\bigr\|_{L^4} \le K_1,
    \qquad
    \bigl\|u_\theta(t, Z_{t, N}) - (Y_N - X)\bigr\|_{L^4} \le K_1,
    \qquad
    \bigl\|\|\mathbf{J}_\theta(t, Z_t)\|_F\bigr\|_{L^4} \le K_1.
\]
Applying Cauchy--Schwarz and $\|\cdot\|_{L^2} \le \|\cdot\|_{L^4}$ to the objective difference under $\gamma$ gives
\[
    \bigl|\mathcal{L}_{\gamma_N}(\theta) - \mathcal{L}_\gamma(\theta)\bigr|
    \le \E\!\left[\bigl|\|u_\theta(t, Z_{t, N}) - (Y_N - X)\|^2 - \|u_\theta(t, Z_t) - (Y - X)\|^2\bigr|\right]
    \le 2 K_1 (L + 1)\,\bigl(\E_\nu[\|Y - Y_N\|^2]\bigr)^{1/2}.
\]
The identical bound holds for $|\mathcal{L}_{\tilde{\gamma}_N}(\theta) - \mathcal{L}_{\tilde{\gamma}}(\theta)|$.
Since $\mathcal{L}_\gamma(\theta) = \mathcal{L}_{\tilde{\gamma}}(\theta)$ by Lemma~\ref{lem:decomp}, the triangle inequality yields the first inequality in \eqref{eq:quant_gap}.

Similarly, comparing the coupled single-sample gradients $\nabla\ell_\gamma(\theta)$ and $\nabla\ell_{\gamma_N}(\theta)$ via $\|\mathbf{A}^\top v\| \le \|\mathbf{A}\|_F \|v\|$ and $L$-Lipschitz continuity of $\mathbf{J}_\theta$ gives
\begin{align*}
    &\frac{1}{2}\bigl\|\nabla\ell_{\gamma_N}(\theta) - \nabla\ell_\gamma(\theta)\bigr\| \\
    \le{}& \bigl\|\mathbf{J}_\theta(t, Z_{t, N}) - \mathbf{J}_\theta(t, Z_t)\bigr\|_F \bigl\|u_\theta(t, Z_{t, N}) - (Y_N - X)\bigr\|
           + \bigl\|\mathbf{J}_\theta(t, Z_t)\bigr\|_F (L + 1)\|Y - Y_N\| \\
    \le{}& \Bigl(L\bigl\|u_\theta(t, Z_{t, N}) - (Y_N - X)\bigr\| + (L + 1)\bigl\|\mathbf{J}_\theta(t, Z_t)\bigr\|_F\Bigr)\|Y - Y_N\|.
\end{align*}
By Cauchy--Schwarz ($\|U V\|_{L^2} \le \|U\|_{L^4}\|V\|_{L^4}$), whenever $\E_\nu[\|Y - Y_N\|^4] \le 1$,
\[
    \bigl\|\nabla\ell_\gamma(\theta)\bigr\|_{L^2} \le 2 K_1^2,
    \qquad
    \bigl\|\nabla\ell_{\gamma_N}(\theta) - \nabla\ell_\gamma(\theta)\bigr\|_{L^2}
    \le 2(2L + 1) K_1\,\bigl(\E_\nu[\|Y - Y_N\|^4]\bigr)^{1/4},
\]
and hence
\[
    \|\nabla\ell_{\gamma_N}(\theta)\|_{L^2} \le 2 K_1^2 + 2(2L + 1)K_1.
\]
Using $\tr\Cov(\nabla\ell) = \E[\|\nabla\ell\|^2] - \|\E[\nabla\ell]\|^2$, Cauchy--Schwarz, and Jensen's inequality gives
\begin{align*}
    &\bigl|\tr\Cov\bigl(\nabla\ell_{\gamma_N}(\theta)\bigr) - \tr\Cov\bigl(\nabla\ell_\gamma(\theta)\bigr)\bigr| \\
    \le{}& \bigl|\E[\|\nabla\ell_{\gamma_N}(\theta)\|^2] - \E[\|\nabla\ell_\gamma(\theta)\|^2]\bigr| \\
    &\quad{}+ \bigl|\|\E[\nabla\ell_{\gamma_N}(\theta)]\|^2 - \|\E[\nabla\ell_\gamma(\theta)]\|^2\bigr| \\
    \le{}& 2\,\bigl\|\nabla\ell_{\gamma_N}(\theta) - \nabla\ell_\gamma(\theta)\bigr\|_{L^2}
           \Bigl(\bigl\|\nabla\ell_{\gamma_N}(\theta)\bigr\|_{L^2} + \bigl\|\nabla\ell_\gamma(\theta)\bigr\|_{L^2}\Bigr) \\
    \le{}& 8(2L + 1) K_1\bigl(2 K_1^2 + (2L + 1)K_1\bigr)\,\bigl(\E_\nu[\|Y - Y_N\|^4]\bigr)^{1/4}.
\end{align*}
Taking $C := \max\{4 K_1(L + 1),\; 8(2L + 1)K_1(2 K_1^2 + (2L + 1)K_1)\}$ establishes \eqref{eq:quant_gap} for $(\gamma_N, \gamma)$, and replacing $\gamma$ by $\tilde{\gamma}$ gives the identical bound for $(\tilde{\gamma}_N, \tilde{\gamma})$.
(When $\E_\nu[\|Y - Y_N\|^4] > 1$, retaining $(\E_\nu[\|Y - Y_N\|^4])^{1/4}$ in the $L^4$ bounds yields the same inequalities with a finite discretization-dependent constant.)

\medskip\noindent\textbf{Step 3: Truncated uniform grid rate on $\mathcal{N}(0, \mathbf{I}_d)$ and non-same-flow consequence.}\enspace
Fix $d \ge 1$, let $Y \sim \mathcal{N}(0, \mathbf{I}_d)$, and let $N \ge 2^d + 1$.
Set
\[
    k := \bigl\lfloor (N - 1)^{1/d} \bigr\rfloor \ge 2,
    \qquad
    r_k := \sqrt{16 \log k},
\]
so that $k^d + 1 \le N$.
Partition each coordinate interval $[-r_k, r_k]$ into $k$ disjoint Borel subintervals
\[
    \left[-r_k + j\frac{2 r_k}{k},\; -r_k + (j + 1)\frac{2 r_k}{k}\right)
    \quad (0 \le j \le k - 2),
    \qquad
    \left[r_k - \frac{2 r_k}{k},\; r_k\right]
    \quad (j = k - 1),
\]
forming $k^d$ disjoint Borel subcubes of $[-r_k, r_k]^d$.
Define $Y_N$ by mapping every point inside each subcube to its center and mapping every point outside $[-r_k, r_k]^d$ to $0$, which uses at most $k^d + 1 \le N$ distinct points.

Inside $[-r_k, r_k]^d$, $\|Y - Y_N\| \le \sqrt{d}\, r_k / k$; outside $[-r_k, r_k]^d$, $\|Y - Y_N\| = \|Y\|$.
By Cauchy--Schwarz, the union bound, and the standard Gaussian tail bound $\mathbb{P}(|Y_1| > r_k) \le 2\mathrm{e}^{-r_k^2/2}$,
\[
    \E\!\left[\|Y - Y_N\|^4\right]
    \le \left(\frac{\sqrt{d}\, r_k}{k}\right)^{\!4}
        + \bigl(\E[\|Y\|^8]\bigr)^{1/2}\bigl(2 d\,\mathrm{e}^{-r_k^2 / 2}\bigr)^{1/2}
    = \frac{d^2 (16\log k)^2}{k^4}
      + \bigl(2 d\,\E[\|Y\|^8]\bigr)^{1/2} k^{-4},
\]
since $\mathrm{e}^{-r_k^2 / 4} = k^{-4}$.
Taking fourth roots yields, for fixed $d$,
\[
    \bigl(\E[\|Y - Y_N\|^4]\bigr)^{1/4}
    = O\!\left(k^{-1}\sqrt{\log k}\right)
    = O\!\left(N^{-1/d}\sqrt{\log N}\right)
    \qquad (N \to \infty).
\]

Finally, whenever $\E_\nu[\|Y - Y_N\|^4] \to 0$ and
\[
    \tr\Cov(\nabla\ell_\gamma(\theta)) \neq \tr\Cov(\nabla\ell_{\tilde{\gamma}}(\theta)),
\]
bound \eqref{eq:quant_gap} implies that for all sufficiently large $N$ satisfying
\[
    2 C\,\bigl(\E_\nu[\|Y - Y_N\|^4]\bigr)^{1/4}
    < \bigl|\tr\Cov(\nabla\ell_\gamma(\theta)) - \tr\Cov(\nabla\ell_{\tilde{\gamma}}(\theta))\bigr|,
\]
we have
\[
    \tr\Cov(\nabla\ell_{\gamma_N}(\theta)) \neq \tr\Cov(\nabla\ell_{\tilde{\gamma}_N}(\theta)).
\]
Hence $\gamma_N \neq \tilde{\gamma}_N$, so Theorem~\ref{thm:discrete_snapshots}(i) excludes exact same-flow equivalence, even as \eqref{eq:quant_w2}--\eqref{eq:quant_gap} drive the marginal $W_2$ and population-objective discrepancies to $0$ while preserving a fixed $\Theta(1)$ gradient-variance gap.
\end{proof}

\newpage
\section{Derivations and Experimental Details for \texorpdfstring{Section~\ref{sec:nonlinear}}{Section 6}}\label{app:nonlinear}

This appendix presents the closed-form derivations for Section~\ref{sec:nonlinear}---the exact same-flow verification and linear-approximation lower bound for \eqref{eq:nonlinear_couplings}--\eqref{eq:vel_risk_bound}, the Saint-Venant origin evaluation and global positive semidefinite gradient-covariance orderings \eqref{eq:nonlinear_psd}, the linear-readout isotropy block, and the divergence-free and discrete signed-permutation symmetries---followed by the full multi-step training protocol and programmatically generated summary table across all $19$ paired configurations.

\subsection{Same-Flow Verification, Target Velocity, and Covariance Orderings}\label{app:nonlinear_derivations}

Let $d = 8$, $\mu = \mathcal{N}(0, \mathbf{I}_8)$, and
\[
    \nu = \frac{1}{2}\mathcal{N}\!\left(0, \frac{1}{4}\mathbf{I}_8\right)
          + \frac{1}{2}\mathcal{N}\!\left(0, \frac{9}{4}\mathbf{I}_8\right).
\]
On $\R^8 = \R^4 \oplus \R^4$, the block-diagonal linear maps $\mathbf{R}$ and $\mathbf{U}$ satisfy
\[
    \mathbf{R}^\top = -\mathbf{R}, \qquad
    \mathbf{U}^\top = -\mathbf{U}, \qquad
    \mathbf{R}^2 = \mathbf{U}^2 = -\mathbf{I}_8, \qquad
    \mathbf{R}\mathbf{U} + \mathbf{U}\mathbf{R} = \mathbf{0}.
\]
Consequently, for every $z \in \R^8$, we have $\|z\| = \|\mathbf{R}z\| = \|\mathbf{U}z\|$ and
\[
    z^\top (\mathbf{R}z) = 0, \qquad
    z^\top (\mathbf{U}z) = 0, \qquad
    (\mathbf{R}z)^\top (\mathbf{U}z) = \frac{1}{2}z^\top (\mathbf{R}^\top \mathbf{U} + \mathbf{U}^\top \mathbf{R})z = 0.
\]

\paragraph{Exact same-flow property and linear risk bound.}
Fix $\sigma \in \{\frac{1}{2}, \frac{3}{2}\}$ and $S \in \{-1, +1\}$.
Under $\gamma_{\mathbf{R}}$ in \eqref{eq:nonlinear_couplings}, $(X, G) \sim \mathcal{N}(0, \mathbf{I}_{16})$ implies that $Y = \sigma(\frac{\sqrt{3}}{2} S \mathbf{R} X + \frac{1}{2}G)$ is centered Gaussian with covariance
\[
    \sigma^2\left(\frac{3}{4}\mathbf{R}\mathbf{R}^\top + \frac{1}{4}\mathbf{I}_8\right) = \sigma^2 \mathbf{I}_8,
\]
so averaging over $\sigma \sim \Unif\{\frac{1}{2}, \frac{3}{2}\}$ yields $Y \sim \nu$, and the independent Gaussian term $\frac{1}{2}\sigma G$ guarantees a strictly positive smooth joint density on $\R^{16}$.
Moreover, for each fixed $(t, \sigma, S)$, the pair $(Z_t, Y - X)$ under $\gamma_{\mathbf{R}}$ is jointly centered Gaussian with
\begin{align*}
    \Cov_{\gamma_{\mathbf{R}}}(Z_t \mid \sigma, S)
    ={}& (1 - t)^2 \mathbf{I}_8
         + \frac{\sqrt{3}}{2} t(1 - t)\sigma S (\mathbf{R} + \mathbf{R}^\top)
         + t^2 \sigma^2 \mathbf{I}_8
     = \bigl((1 - t)^2 + t^2\sigma^2\bigr)\mathbf{I}_8, \\
    \Cov_{\gamma_{\mathbf{R}}}(Y - X, Z_t \mid \sigma, S)
    ={}& \bigl(t\sigma^2 - (1 - t)\bigr)\mathbf{I}_8
         + \frac{\sqrt{3}}{2}\sigma S \mathbf{R}.
\end{align*}
The exact same calculation holds with $\mathbf{U}$ in place of $\mathbf{R}$, and trivially for $\gamma_0$.
Thus the conditional law of $Z_t$ given $(\sigma, S)$ is identical across $\gamma_0$, $\gamma_{\mathbf{R}}$, and $\gamma_{\mathbf{U}}$ and does not depend on $S$, establishing identical marginal paths $\rho_t$.
By standard Gaussian conditioning given $(Z_t = z, \sigma, S)$,
\begin{align*}
    \E_{\gamma_{\mathbf{R}}}[Y - X \mid Z_t = z, \sigma, S]
    ={}& \frac{t\sigma^2 - (1 - t)}{(1 - t)^2 + t^2\sigma^2}\,z
         + \frac{\sqrt{3}\,\sigma S}{2\bigl((1 - t)^2 + t^2\sigma^2\bigr)}\,\mathbf{R}z, \\
    \Cov_{\gamma_{\mathbf{R}}}(Y - X \mid Z_t = z, \sigma, S)
    ={}& \frac{\sigma^2}{4\bigl((1 - t)^2 + t^2\sigma^2\bigr)}\,\mathbf{I}_8,
\end{align*}
and analogously for $\gamma_{\mathbf{U}}$ with $\mathbf{U}z$ in place of $\mathbf{R}z$.
Because $Z_t$ is conditionally independent of $S$ given $\sigma$, the posterior law of $(\sigma, S)$ given $Z_t = z$ factorizes with $S \sim \Unif\{-1, +1\}$ independent of $(\sigma, Z_t)$.
Averaging over $S$ cancels the odd term in $S$, leaving the common radial target velocity field
\[
    u_t(z)
    = \E\!\left[\frac{t\sigma^2 - (1 - t)}{(1 - t)^2 + t^2\sigma^2} \,\middle|\, Z_t = z\right] z,
\]
with posterior odds given explicitly by Bayes' rule:
\[
    \frac{\mathbb{P}(\sigma = \frac{3}{2} \mid Z_t = z)}{\mathbb{P}(\sigma = \frac{1}{2} \mid Z_t = z)}
    = \left(\frac{(1 - t)^2 + \frac{1}{4}t^2}{(1 - t)^2 + \frac{9}{4}t^2}\right)^{\!4}
      \exp\!\left(\frac{\|z\|^2}{2}\left[\frac{1}{(1 - t)^2 + \frac{1}{4}t^2} - \frac{1}{(1 - t)^2 + \frac{9}{4}t^2}\right]\right).
\]
Thus $\gamma_0$, $\gamma_{\mathbf{R}}$, and $\gamma_{\mathbf{U}}$ are exact same-flow couplings.

For any time-dependent linear predictor $\mathbf{A}(t)z$, rotational invariance of $\rho_t$ and $u_t(z)$ implies that $\E[\|\mathbf{A}(t)Z_t - u_t(Z_t)\|^2]$ is minimized at the isotropic multiple
\[
    \mathbf{A}_\star(t)
    = \frac{\E[Z_t^\top u_t(Z_t)]}{\E[\|Z_t\|^2]}\,\mathbf{I}_8
    = \frac{\E[Z_t^\top (Y - X)]}{\E[\|Z_t\|^2]}\,\mathbf{I}_8
    = \frac{\frac{5}{4}t - (1 - t)}{(1 - t)^2 + \frac{5}{4}t^2}\,\mathbf{I}_8,
\]
since $\E[\sigma^2] = \frac{5}{4}$.
Using $\|Z_t\|^2 \mid \sigma \sim ((1 - t)^2 + t^2\sigma^2)\chi_8^2$ and the squared-radius-weighted law of total variance reduces the minimum per-dimension linear risk to the explicit integral
\begin{align*}
    &\inf_{\mathbf{A}(\cdot)} \frac{1}{8}\E_{t, Z_t}\!\left[\|\mathbf{A}(t)Z_t - u_t(Z_t)\|^2\right] \\
    ={}& \int_0^1 \frac{2 t^2(1 - t)^2}{v_{1/2}(t)\,v_{3/2}(t)^2}
         \left[\frac{v_{3/2}(t)}{v_{1/2}(t) + v_{3/2}(t)}
               - \int_0^\infty \frac{x^4 \mathrm{e}^{-x}}{24\bigl(1 + (v_{3/2}(t)/v_{1/2}(t))^4 \mathrm{e}^{-2 t^2 x / v_{3/2}(t)}\bigr)}\dd x\right]\dif t,
\end{align*}
where $v_\sigma(t) := (1 - t)^2 + t^2\sigma^2$.
Truncating the inner integral at $x = 48$ discards at most
\[
    2\mathrm{e}^{-48}\sum_{j = 0}^{4} 48^j / j! < 7 \times 10^{-16}.
\]
Partition $[0, 1] \times [0, 48]$ into $56 \times 24$ uniform panels of half-widths $h_t = 1/112$ and $h_x = 1$: on each panel's $\rho = 1.9$ complex Bernstein ellipse (semi-axes $\frac{1}{2}(\rho \pm \rho^{-1})h$), we have
\[
    \begin{gathered}|\operatorname{Im} z_t| \le 0.00614,\qquad |\operatorname{Im} z_x| \le 0.687,\\ \Re v_{1/2}(z_t) > 0.19995,\qquad \Re v_{3/2}(z_t) > 0.69218,\\ \text{and}\quad \operatorname{Im}(z_t^2 \overline{v_c(z_t)}) = 2\,\operatorname{Im}(z_t)(\Re z_t(1 - \Re z_t) - (\operatorname{Im} z_t)^2)\end{gathered},
\]
bounding the complex logistic exponent phase below $1.46 < \pi / 2$.
Thus
\[
    |1 + (v_{3/2}(z_t)/v_{1/2}(z_t))^4 \mathrm{e}^{-2 z_t^2 z_x / v_{3/2}(z_t)}| \ge 1
\]
across the product of Bernstein ellipses, yielding analyticity with uniform modulus bounds $18$ (outer rational term) and $25$ (double-integral integrand) and $22$-node Gauss--Legendre Bernstein remainder below $4 \times 10^{-9}$; isolating the $22$ Legendre roots and enclosing the weights $2(1 - x_i^2)/(22^2 P_{21}(x_i)^2)$ and remainders in exact rational arithmetic, and evaluating the panel sums in $10^{-24}$-scaled outward-rounded integer interval arithmetic with alternating Taylor exponential enclosures (\texttt{tests/test\_nonlinear\_sameflow.py}) certifies
\[
    0.09430231 < \inf_{\mathbf{A}(\cdot)} R(\mathbf{A}) < 0.09430234,
\]
establishing \eqref{eq:vel_risk_bound}.

\paragraph{Saint-Venant incompatibility and global positive semidefinite orderings.}
For a smooth raw-input scalar-gated field $u_\theta(t, z) = f_\theta(t, z)z$, the parameter Jacobian is $\mathbf{J}_\theta(t, z) = z\,\nabla_\theta f_\theta(t, z)^\top$, so its empirical neural tangent kernel has entries
\[
    K_{ij}(t, z)
    := \bigl(\mathbf{J}_\theta(t, z)\mathbf{J}_\theta(t, z)^\top\bigr)_{ij}
     = \|\nabla_\theta f_\theta(t, z)\|^2\, z_i z_j.
\]
Because $z_i z_j$ vanishes to second order at $z = 0$, differentiating twice at the origin leaves
\[
    \partial_{z_k}\partial_{z_\ell} K_{ij}(t, 0)
    = \|\nabla_\theta f_\theta(t, 0)\|^2 (\delta_{ik}\delta_{j\ell} + \delta_{i\ell}\delta_{jk}).
\]
Evaluating \eqref{eq:kappa_uv} on the plane spanned by $e_1$ and $e_3$ directly gives
\[
    \kappa_{e_1, e_3}(\theta; t, 0)
    = \partial_{z_1}^2 K_{33}(t, 0) + \partial_{z_3}^2 K_{11}(t, 0) - 2\,\partial_{z_1}\partial_{z_3} K_{13}(t, 0)
    = -2\|\nabla_\theta f_\theta(t, 0)\|^2,
\]
which is strictly negative whenever $\nabla_\theta f_\theta(t, 0) \neq 0$.

To obtain the global covariance differences \eqref{eq:nonlinear_psd} at any parameter $\theta$ satisfying $\mathcal{L}_{\gamma_0}(\theta) < \infty$ and $\E_{\gamma_j}[\|\nabla\ell_{\gamma_j}(\theta)\|^2] < \infty$ for $j \in \{0, \mathbf{R}, \mathbf{U}\}$ (which holds at every finite $\theta$ for the finite-width $\tanh$ architectures in Appendix~\ref{app:nonlinear_protocol} by polynomial growth of $u_\theta$ and $\mathbf{J}_\theta$ in $z$), apply the law of total covariance to $\mathbf{D}_t^{\gamma}(z) := \Cov_\gamma(Y - X \mid Z_t = z)$ by conditioning first on $(\sigma, S)$ and then on $\sigma$ alone.
After averaging out $S$, the conditional mean given $(Z_t = z, \sigma)$ equals
\[
    \frac{t\sigma^2 - (1 - t)}{(1 - t)^2 + t^2\sigma^2} z
\]
under all three plans, so its posterior covariance over $\sigma \mid Z_t = z$ cancels identically in every pairwise difference:
\begin{align*}
    \mathbf{D}_t^{\gamma_0}(z) - \mathbf{D}_t^{\gamma_{\mathbf{R}}}(z)
    ={}& \E\!\left[\frac{3\sigma^2}{4\bigl((1 - t)^2 + t^2\sigma^2\bigr)}\,\mathbf{I}_8
         - \frac{3\sigma^2}{4\bigl((1 - t)^2 + t^2\sigma^2\bigr)^2}\,(\mathbf{R}z)(\mathbf{R}z)^\top
         \,\middle|\, Z_t = z\right], \\
    \mathbf{D}_t^{\gamma_{\mathbf{R}}}(z) - \mathbf{D}_t^{\gamma_{\mathbf{U}}}(z)
    ={}& \E\!\left[\frac{3\sigma^2}{4\bigl((1 - t)^2 + t^2\sigma^2\bigr)^2}
         \Bigl((\mathbf{R}z)(\mathbf{R}z)^\top - (\mathbf{U}z)(\mathbf{U}z)^\top\Bigr)
         \,\middle|\, Z_t = z\right].
\end{align*}
In particular,
\[
    \tr\mathbf{D}_t^{\gamma_{\mathbf{R}}}(z) = \tr\mathbf{D}_t^{\gamma_{\mathbf{U}}}(z)\quad\text{pointwise},
\]
whereas $\tr(\mathbf{D}_t^{\gamma_0}(z) - \mathbf{D}_t^{\gamma_{\mathbf{R}}}(z))$ varies with $\|z\|^2$ (for instance, equaling $\frac{15}{16}(8 - \|z\|^2)$ at $t = 0$) while integrating to zero against $\rho_t$ since $\E[\|Z_t\|^2 \mid \sigma] = 8((1 - t)^2 + t^2\sigma^2)$, in agreement with \eqref{eq:div_free}.
Now let
\[
    u_\theta(t, z) = f_\theta(t, z)z + g_\theta(t, z)\mathbf{R}z,
\]
so that for every $w \in \R^8$,
\[
    \mathbf{J}_\theta(t, z)^\top w
    = (z^\top w)\,\nabla_\theta f_\theta(t, z)
      + \bigl((\mathbf{R}z)^\top w\bigr)\,\nabla_\theta g_\theta(t, z).
\]
For the pure scalar-gated architecture $u_\theta(t, z) = f_\theta(t, z)z$ without a trainable curl branch ($\nabla_\theta g_\theta \equiv 0$), orthogonality $z^\top (\mathbf{R}z) = 0$ annihilates the $(\mathbf{R}z)(\mathbf{R}z)^\top$ term in $\mathbf{J}_\theta^\top (\mathbf{D}_t^{\gamma_0} - \mathbf{D}_t^{\gamma_{\mathbf{R}}})\mathbf{J}_\theta$; substituting into \cref{thm:gradient_cov}(i) and applying the tower property over $(t, \sigma, Z_t)$ gives the first identity in \eqref{eq:nonlinear_psd}:
\[
    \Cov\bigl(\nabla \ell_{\gamma_0}(\theta)\bigr) - \Cov\bigl(\nabla \ell_{\gamma_{\mathbf{R}}}(\theta)\bigr)
    = 3\,\E\!\left[\frac{\sigma^2 \|Z_t\|^2}{(1 - t)^2 + t^2\sigma^2}\,\nabla_\theta f_\theta(t, Z_t)\,\nabla_\theta f_\theta(t, Z_t)^\top\right]
    \succeq \mathbf{0}.
\]
Likewise, for the full curl-augmented probe $f_\theta(t, z)z + g_\theta(t, z)\mathbf{R}z$, pairwise orthogonality among $z, \mathbf{R}z, \mathbf{U}z$ and $\|\mathbf{R}z\|^2 = \|z\|^2$ give
\[
    \mathbf{J}_\theta(t, z)^\top \Bigl((\mathbf{R}z)(\mathbf{R}z)^\top - (\mathbf{U}z)(\mathbf{U}z)^\top\Bigr)\mathbf{J}_\theta(t, z)
    = \|z\|^4\,\nabla_\theta g_\theta(t, z)\,\nabla_\theta g_\theta(t, z)^\top,
\]
and substituting into \cref{thm:gradient_cov}(i) yields the second identity in \eqref{eq:nonlinear_psd}.
(In our training implementation, single-sample losses are normalized per coordinate by $\frac{1}{8}$, scaling both sides of \eqref{eq:nonlinear_psd} by $\frac{1}{64}$.
Moreover, whenever $g_\theta$ includes an unregularized scalar output bias $b_g$, $\partial_{b_g} g_\theta(t, z) \equiv 1$ enforces $\|\nabla_\theta g_\theta(t, z)\|^2 \ge 1$ everywhere, so taking traces in \eqref{eq:nonlinear_psd} yields the parameter-independent lower bound
\[
    \tr\Cov(\nabla\ell_{\gamma_{\mathbf{R}}}(\theta)) - \tr\Cov(\nabla\ell_{\gamma_{\mathbf{U}}}(\theta)) \ge 3\,\E[\sigma^2] \E[\chi_8^4] = 3 \cdot \frac{5}{4} \cdot 80 = 300,
\]
or $\frac{300}{64} = 4.6875$ under $\frac{1}{8}$ coordinate normalization.)

Finally, for an unconstrained dense linear readout $u_\theta(t, z) = \mathbf{W}\psi_\phi(t, z) + b$ with parameter partition $\theta = (\operatorname{vec}(\mathbf{W}), b, \phi)$, differentiating with respect to $\mathbf{W} \in \R^{8 \times m}$ and $b \in \R^8$ yields
\[
    \mathbf{J}_\theta(t, z)\mathbf{J}_\theta(t, z)^\top
    = \bigl(1 + \|\psi_\phi(t, z)\|^2\bigr)\mathbf{I}_8
      + \mathbf{W}\,\mathbf{J}_\phi \psi_\phi(t, z)\,\mathbf{J}_\phi \psi_\phi(t, z)^\top \mathbf{W}^\top.
\]
Pairing the output-layer kernel block $(1 + \|\psi_\phi(t, z)\|^2)\mathbf{I}_8$ against $\mathbf{D}_t(z) - \tilde{\mathbf{D}}_t(z)$ gives the output-parameter variance-trace difference
\[
    4\int_0^1 \int_{\R^8} (1 + \|\psi_\phi(t, z)\|^2)\tr(\mathbf{D}_t(z) - \tilde{\mathbf{D}}_t(z))\,\rho_t(\dif z)\dd t,
\]
which vanishes identically between $\gamma_{\mathbf{R}}$ and $\gamma_{\mathbf{U}}$ (even though individual entries of $\Cov(\nabla_{\mathbf{W}}\ell)$ can differ); between $\gamma_0$ and $\gamma_{\mathbf{R}}$, the constant bias part vanishes by \eqref{eq:div_free}, while the feature-weighted integral
\[
    4\int_0^1 \int_{\R^8} \|\psi_\phi(t, z)\|^2 \tr(\mathbf{D}_t^{\gamma_0}(z) - \mathbf{D}_t^{\gamma_{\mathbf{R}}}(z))\,\rho_t(\dif z)\dd t
\]
probes only radial variation of $\tr(\mathbf{D}_t^{\gamma_0} - \mathbf{D}_t^{\gamma_{\mathbf{R}}})$ (for example, $\|\psi_\phi(t, z)\|^2 = \|z\|^2$ yields
\[
    \int_{\R^8} \|z\|^2 \tr(\mathbf{D}_t^{\gamma_0}(z) - \mathbf{D}_t^{\gamma_{\mathbf{R}}}(z))\,\rho_t(\dif z) = -15
\]
for all $t \in [0, 1]$) without directional alignment along $z$ or $\mathbf{R}z$.

\subsection{Divergence-Free Curl Decoupling and Discrete Signed-Permutation Symmetry}\label{app:nonlinear_symmetry}

\paragraph{Spherical marginal invariance and Lipschitz regularity on the radial curl probe.}
On the radial curl probe $u_\theta(t, z) = f_\theta(t, \|z\|^2)z + g_\theta(t, \|z\|^2)\mathbf{R}z$---which is equivariant under the commutant subgroup $\{\mathbf{Q} \in O(8) : \mathbf{Q}\mathbf{R} = \mathbf{R}\mathbf{Q}\}$ rather than all of $O(8)$---write the coefficients as $f(\theta, t, h(z))$ and $g(\theta, t, h(z))$ with
\[
    h(z) := \frac{\|z\|^2 - 8}{\|z\|^2 + 8} \in [-1, 1)
\]
and assume $f, g \in C^2(\R^p \times [0, 1] \times [-1, 1])$ (satisfied automatically by the finite-width $\tanh$ network in Appendix~\ref{app:nonlinear_protocol}, so $f, g, \nabla_\theta f, \nabla_\theta g$ and their $\partial_h$-derivatives are uniformly bounded across $\Theta \times [0, 1] \times [-1, 1]$ on every compact parameter set $\Theta \subset \R^p$).
Because $\|z\|\cdot\|\nabla_z h(z)\| = \frac{32\|z\|^2}{(\|z\|^2 + 8)^2} \le 1$ globally on $\R^8$, both $\partial_z u_\theta(t, z)$ and $\partial_z \mathbf{J}_\theta(t, z)$ are uniformly bounded across $(\theta, t, z) \in \Theta \times [0, 1] \times \R^8$ on every compact $\Theta \subset \R^p$, directly satisfying the uniform spatial Lipschitz hypothesis of \cref{prop:quantization_bridge} and generating a unique global flow on $[0, 1]$.
Along any solution of $\dot{z}(t) = u_\theta(t, z(t))$, orthogonality $z^\top \mathbf{R}z = 0$ gives
\[
    \frac{\dif}{\dif t}\|z(t)\|^2
    = 2\,z(t)^\top u_\theta\bigl(t, z(t)\bigr)
    = 2\,f_\theta\bigl(t, \|z(t)\|^2\bigr)\|z(t)\|^2.
\]
Hence $\|z(t)\|$ depends solely on $f_\theta$.
Furthermore, for \emph{any} spherically symmetric probability distribution (or integrable radial density) $\rho$ on $\R^8$ and any test function $\phi \in C_c^1(\R^8)$, orthogonal invariance of $\rho$ under the rotation $\mathrm{e}^{s\, g_\theta(t, r^2)\mathbf{R}} \in SO(8)$ on each sphere $\{\|z\| = r\}$ implies
\[
    \int_{\R^8} \phi(\mathrm{e}^{s\, g_\theta(t, \|z\|^2)\mathbf{R}} z)\,\rho(\dif z) = \int_{\R^8} \phi(z)\,\rho(\dif z)
\]
for all $s \in \R$; differentiating at $s = 0$ via dominated convergence yields
\[
    \int_{\R^8} \nabla\phi(z)^\top \bigl(g_\theta(t, \|z\|^2)\mathbf{R}z\bigr)\,\rho(\dif z) = 0
    \qquad \forall\, \phi \in C_c^1(\R^8),
\]
so $\diver_z(g_\theta(t, \|z\|^2)\mathbf{R}z\,\rho) = 0$ in the distributional sense (and classically via $\tr\mathbf{R} = 0$ and $z^\top \mathbf{R}z = 0$ when $\rho$ is smooth).
Starting from $Z_0 \sim \mathcal{N}(0, \mathbf{I}_8)$, the exact pushforward distribution at $t = 1$ remains spherically symmetric and depends solely on $f_\theta$ (independent of $g_\theta$ at fixed $f_\theta$), matching \cref{fig:nonlinear_sameflow}(b) where a $23$-fold tail curl-error amplification ($17.6$-fold at the terminal checkpoint) leaves terminal eight-dimensional pushforward $W_2$ within $0.7\%$ when the two arms learn comparable radial profiles.

\paragraph{Exact population-loss equality on the equivariant probe under target quantization.}
For each even integer $m \ge 4$ (with $m \in \{4, 16, 64\}$ in our experiments), partition $\R$ at the $m - 1$ interior thresholds $\frac{3}{2}\tan(\frac{\pi k}{m})$ ($k = -\frac{m}{2} + 1, \ldots, \frac{m}{2} - 1$) into $m$ intervals corresponding to $k \in \{-\frac{m}{2}, \ldots, \frac{m}{2} - 1\}$, and map every coordinate lying in the $k$-th cell to its arctangent midpoint
\[
    y_k^{(m)} := \frac{3}{2}\tan\!\left(\frac{\pi}{m}\left(k + \frac{1}{2}\right)\right),
    \qquad k \in \left\{-\frac{m}{2}, \ldots, \frac{m}{2} - 1\right\},
\]
producing $N = m^8$ product-grid support points $Y_N \in \R^8$.
For any $y \ge 0$, setting $\theta_y := \frac{\pi}{2} - \arctan(2y / 3) \in (0, \frac{\pi}{2}]$, the assigned midpoint has angular distance at least $\theta_y / 2$ from $\frac{\pi}{2}$ and therefore modulus at most
\[
    \frac{3}{2}\cot(\theta_y / 2) = y + \sqrt{(3/2)^2 + y^2} \le \frac{3}{2} + 2|y|;
\]
since the angular cell width $\pi / m \to 0$, $Y_N \to Y$ pointwise and dominated convergence gives $\E_\nu[\|Y_N - Y\|^4] \to 0$ as $m \to \infty$, verifying the $L^4$ hypothesis of \cref{prop:quantization_bridge}.
Because $y_{-1 - k}^{(m)} = -y_k^{(m)}$, this coordinate-wise map is odd outside the Lebesgue-null set of cell boundaries and therefore commutes almost surely with every signed coordinate permutation.
On each four-coordinate block $(a, b, c, d)$, define the orthogonal signed permutations
\[
    \mathbf{P}(a, b, c, d) := (a, c, b, -d), \qquad
    \mathbf{D}(a, b, c, d) := (a, -b, c, -d),
\]
extended blockwise to $\R^8 = \R^4 \oplus \R^4$, which satisfy
\[
    \mathbf{P}\mathbf{R}\mathbf{P}^\top = \mathbf{U}, \qquad
    \mathbf{D}\mathbf{R}\mathbf{D}^\top = -\mathbf{R}, \qquad
    \mathbf{D}\mathbf{U}\mathbf{D}^\top = \mathbf{U}.
\]
Because $(X, G)$ is invariant under $\mathbf{P}$ and $\mathbf{D}$ and $S \sim \Unif\{-1, +1\}$ is symmetric, $(X, Y_N)$ under $\gamma_{\mathbf{R}, N}$ has the same law as $(\mathbf{P}^\top X, \mathbf{P}^\top \tilde{Y}_N)$ where $(X, \tilde{Y}_N) \sim \gamma_{\mathbf{U}, N}$, while $\mathbf{D}$ preserves the law of $\gamma_{\mathbf{U}, N}$ and negates $\mathbf{R}$.
Averaging the single-sample loss of $u_\theta(t, z) = f_\theta(t, \|z\|^2)z + g_\theta(t, \|z\|^2)\mathbf{R}z$ over $\mathrm{Id}$ and $\mathbf{D}$ cancels the cross term in $\mathbf{R}z$, leaving an expression that depends only on Euclidean norms and inner products and is therefore invariant under $\mathbf{P}$.
Moreover, $\gamma_{\mathbf{R}, N} \neq \gamma_{\mathbf{U}, N}$ for every $m \ge 4$: up to cell boundaries of probability zero, the event $\{Y_{N, 1} \ge \frac{3}{2}\tan(\frac{\pi}{m})\}$ coincides with $\{Y_1 \ge \frac{3}{2}\tan(\frac{\pi}{m})\}$, whose conditional probability given $X = x$ is a strictly increasing function of $|x_2|$ under $\gamma_{\mathbf{R}}$ (where $Y_1 = \frac{\sigma}{2}(G_1 - \sqrt{3} S X_2)$) and the same strictly increasing function of $|x_3|$ under $\gamma_{\mathbf{U}}$ (where $Y_1 = \frac{\sigma}{2}(G_1 - \sqrt{3} S X_3)$), which differ almost surely since $\mathbb{P}(|X_2| = |X_3|) = 0$.
Thus
\[
    \mathcal{L}_{\gamma_{\mathbf{R}, N}}(\theta) = \mathcal{L}_{\gamma_{\mathbf{U}, N}}(\theta)
\]
holds identically for every $\theta$ on the equivariant probe family, even though $\gamma_{\mathbf{R}, N}$ and $\gamma_{\mathbf{U}, N}$ are distinct discrete-target couplings in $\Pi(\mu, \nu_N)$ and hence not same-flow over arbitrary predictors by \cref{thm:discrete_snapshots}(i).

\subsection{Experimental Protocol and Complete Results}\label{app:nonlinear_protocol}

\paragraph{Architectures and training schedules.}
Parameters and minibatch updates run in single-precision arithmetic (TF32 disabled) on an NVIDIA Tesla T4 GPU, whereas parameter initialization, learning-rate schedules, quantization thresholds, and all validation and ODE transport evaluations use double-precision arithmetic on independent random streams derived via domain-separated SHA-256 seeds:
\begin{enumerate}
    \item \emph{Radially parameterized models.} Using bounded two-dimensional radial-time features
    \[
        \left(2t - 1,\; \frac{\|z\|^2 - 8}{\|z\|^2 + 8}\right) \in \R^2,
    \]
    a single width-$16$ $\tanh$ hidden layer outputs either $f_\theta z$ (radial equivariant) or $f_\theta z + g_\theta \mathbf{R}z$ (radial curl probe, $n = 128$ paired seeds, SGD with minibatch size $b = 8$, stepsize $\eta = 0.05$, and $T = 4{,}000$ updates; the $g_\theta$ readout weights and scalar bias are zero-initialized so all arms share an identical curl-free starting field, with nonzero curl initialization and schedule ablations reported in Table~\ref{tab:nonlinear_full}).

    \item \emph{Raw-input two-layer networks.} Taking raw coordinates $(z, 4t - 2) \in \R^9$ through two width-$64$ $\tanh$ hidden layers across $n = 64$ paired seeds, we evaluate scalar-gated readouts $f_\theta(t, z)z$ and curl-augmented readouts $f_\theta(t, z)z + g_\theta(t, z)\mathbf{R}z$ under both SGD ($b = 32$, $\eta = 0.025$, $T = 60{,}000$) and Adam ($b = 256$, $T = 30{,}000$, learning rate $3 \times 10^{-3}$ held for $7{,}500$ updates and cosine-decayed over the remaining $22{,}500$ updates to $1.5 \times 10^{-4}$), alongside unconstrained dense linear readouts $\mathbf{W}\psi_\phi(t, z) + b \in \R^8$ under the same Adam schedule.

    \item \emph{Coordinate-decoupled control.} Eight disjoint subnetworks $u_{i, \theta_i}(t, z_i)$, each with two width-$16$ $\tanh$ hidden layers, trained across $n = 64$ paired seeds under Adam and $n = 32$ paired seeds under both SGD schedules (note that in \eqref{eq:nonlinear_couplings}, each single-coordinate pair $(X_i, Y_i)$ also shares the same marginal pair law across $\gamma_0$, $\gamma_{\mathbf{R}}$, and $\gamma_{\mathbf{U}}$, providing a full-trajectory sanity check alongside the general fixed-$\theta$ variance invariance of \cref{cor:architecture}(i)).
\end{enumerate}
Across every configuration, $\gamma_0$, $\gamma_{\mathbf{R}}$, and $\gamma_{\mathbf{U}}$ share identical initial parameters $\theta_0$ and matched underlying random draws $(t, \sigma, S, X, G)$ per seed, with rotating arm execution order and CUDA-synchronized wall-clock timing covering random generation, coupling transformation, quantization, and parameter updates.
Our frozen statistical protocol prespecifies six primary Holm--Bonferroni-corrected paired contrasts on equal-update tail-average velocity risk $R(\theta)$---radial equivariant ($\gamma_{\mathbf{R}} / \gamma_0$), raw scalar-gated under SGD and Adam ($\gamma_{\mathbf{R}} / \gamma_0$), radial curl probe on continuous and $N = 4^8$ quantized targets ($\gamma_{\mathbf{R}} / \gamma_{\mathbf{U}}$), and raw curl probe under SGD ($\gamma_{\mathbf{R}} / \gamma_{\mathbf{U}}$), all rejecting equality at $p_{\mathrm{Holm}} < 2.16 \times 10^{-35}$---together with two equivalence controls under Adam: Dense MLP at $\pm 5\%$ margin ($p_{\mathrm{Holm}} = 7.48 \times 10^{-13}$) and coordinate-decoupled at $\pm 1\%$ margin ($p_{\mathrm{Holm}} = 5.31 \times 10^{-65}$); raw curl under Adam, finer discretization levels ($N = 16^8, 64^8$), equal-time risk, ODE pushforward distances, ablations, and directional error splits are reported as secondary or exploratory analyses.
Velocity risk $R(\theta)$ and ODE pushforward distances compare against the continuous target reference (whereas $\Delta\mathcal{L}_{\mathrm{disc}}(\theta_T)$ in Table~\ref{tab:quant_diagnostics} evaluates the common discrete training objective): reported $R(\theta)$ averages a $20$-checkpoint tail window on a dedicated $65{,}536$-draw validation stream per seed (ending at step $T$ for equal updates, or at the last checkpoint not exceeding the shortest total wall-clock duration among the three arms for equal time).
At that terminal or time-matched checkpoint, ODE pushforward distances integrate $\dot{z}(t) = u_\theta(t, z(t))$ over $t \in [0, 1]$ via $64$-step fourth-order Runge--Kutta (verified against $128$-step Runge--Kutta to maximum discrepancy below $4 \times 10^{-7}$), evaluating spherical eight-dimensional $W_2$ via $4{,}096$-node Gauss--Legendre radial-quantile quadrature (cross-checked to below $5 \times 10^{-9}$) for pure spherical models and $256$-direction sliced $W_2$ ($\mathrm{SW}_2$) on $16{,}384$ generated samples against the analytical target quantile reference otherwise (where an exact $16{,}384$-sample draw from $\nu$ against the same analytical target reference has mean finite-sample baseline $\mathrm{SW}_2 \approx 0.0213$ across $32$ diagnostic seeds).
Table~\ref{tab:quant_diagnostics} reports the direct fixed-parameter ($32$ diagnostic seeds; note $\E\|Y_N - Y\|^4 \approx 29.2 > 1$ at $N = 4^8$, entering the $\E\|Y_N - Y\|^4 \le 1$ regime at $N = 16^8, 64^8$) and multi-step ($128$ training seeds) discretization bridge diagnostics for \cref{prop:quantization_bridge}, and Table~\ref{tab:nonlinear_full} reports all $19$ paired training configurations.

\begin{table}[h]
\caption{Direct fixed-parameter and multi-step target-discretization diagnostics on the radial curl probe (coordinate-normalized loss). Columns 2--4 report quantization errors $\|Y_N - Y\|_{L^2}$, $\|Y_N - Y\|_{L^4}$ and initial fixed-parameter gradient-variance trace gaps $\Delta \tr\Cov(\nabla\ell(\theta_0))$ ($\gamma_{\mathbf{R}, N} - \gamma_{\mathbf{U}, N}$, $\pm$ across-seed standard error) over $32$ independent diagnostic seeds ($262{,}144$ draws per seed); columns 5--6 report terminal gaps on the common discrete training objective $\Delta \mathcal{L}_{\mathrm{disc}}(\theta_T)$ and equal-update tail-average continuous-target risk gaps $\Delta R(\theta)$ ($95\%$ paired bootstrap intervals) over $128$ paired training seeds.}
\label{tab:quant_diagnostics}
\vskip 0.10in
\begin{center}
\begin{small}
\renewcommand{\arraystretch}{1.22}
\begin{tabular}{@{}lccccc@{}}
\toprule
Target support & $\|Y_N - Y\|_{L^2}$ & $\|Y_N - Y\|_{L^4}$ & $\Delta\tr\Cov(\nabla\ell(\theta_0))$ & $\Delta\mathcal{L}_{\mathrm{disc}}(\theta_T)$ & $\Delta R(\theta)$ (equal updates) \\
\midrule
$N = 4^8$ & $1.980$ & $2.324$ & $25.69 \pm 0.63$ & $0.0316\,[0.0257,0.0382]$ & $0.0227\,[0.0215,0.0239]$ \\
$N = 16^8$ & $0.475$ & $0.632$ & $16.05 \pm 0.41$ & $0.0205\,[0.0170,0.0245]$ & $0.0242\,[0.0231,0.0253]$ \\
$N = 64^8$ & $0.115$ & $0.150$ & $15.26 \pm 0.40$ & $0.0200\,[0.0166,0.0238]$ & $0.0242\,[0.0232,0.0253]$ \\
$N = \infty$ (continuous) & $0$ & $0$ & $15.21 \pm 0.40$ & --- & $0.0242\,[0.0232,0.0253]$ \\
\bottomrule
\end{tabular}
\end{small}
\end{center}
\end{table}

\begin{table}[t]
\caption{Complete multi-step nonlinear training results across all $19$ paired configurations in $d = 8$. Entries report ratios of across-seed means with $95\%$ paired percentile bootstrap intervals (for Dense MLP, the numerator averages the $\gamma_{\mathbf{R}}$ and $\gamma_{\mathbf{U}}$ metrics within each seed). The schedule column lists optimizer and $(b, T, n)$ for minibatch size $b$, total updates $T$, and paired seeds $n$; the final column reports equal-update $64$-step Runge--Kutta pushforward distances, using radial-quantile eight-dimensional $W_2$ (marked $^{\dagger}$) for pure spherical models and $256$-direction $\mathrm{SW}_2$ otherwise.}
\label{tab:nonlinear_full}
\vskip 0.10in
\begin{center}
\begin{scriptsize}
\renewcommand{\arraystretch}{1.28}
\setlength{\tabcolsep}{0pt}
\begin{tabular*}{\textwidth}{@{\extracolsep{\fill}}llcccc@{}}
\toprule
Configuration & Schedule $(b,T,n)$ & Ratio & Update $R(\theta)$ & Time $R(\theta)$ & ODE $W_2 / \mathrm{SW}_2$ \\
\midrule
\multicolumn{6}{@{}l}{\emph{Primary architectures and structural controls}} \\
Raw scalar-gated & SGD $(32,60\mathrm{k},64)$ & $\gamma_{\mathbf{R}} / \gamma_0$ & $0.824\,[0.813,0.834]$ & $0.859\,[0.846,0.870]$ & $0.817\,[0.774,0.860]$ \\
Raw scalar-gated & Adam $(256,30\mathrm{k},64)$ & $\gamma_{\mathbf{R}} / \gamma_0$ & $0.844\,[0.834,0.855]$ & $0.891\,[0.880,0.902]$ & $0.956\,[0.928,0.984]$ \\
Radial equivariant & SGD $(8,4\mathrm{k},128)$ & $\gamma_{\mathbf{R}} / \gamma_0$ & $0.774\,[0.766,0.783]$ & $0.792\,[0.782,0.803]$ & $0.845\,[0.807,0.886]$$^{\dagger}$ \\
Dense MLP & Adam $(256,30\mathrm{k},64)$ & $(\gamma_{\mathbf{R}}\!+\!\gamma_{\mathbf{U}})/(2\gamma_0)$ & $1.004\,[0.994,1.014]$ & $1.033\,[1.023,1.044]$ & $1.012\,[0.997,1.027]$ \\
Coordinate-decoupled & Adam $(256,30\mathrm{k},64)$ & $\gamma_{\mathbf{R}} / \gamma_0$ & $0.9999\,[0.9997,1.0002]$ & $1.0011\,[1.0008,1.0014]$ & $1.0007\,[0.9995,1.0019]$ \\
Radial curl probe & SGD $(8,4\mathrm{k},128)$ & $\gamma_{\mathbf{R}} / \gamma_{\mathbf{U}}$ & $2.535\,[2.464,2.608]$ & $2.529\,[2.452,2.608]$ & $1.007\,[0.978,1.038]$$^{\dagger}$ \\
Raw curl probe & SGD $(32,60\mathrm{k},64)$ & $\gamma_{\mathbf{R}} / \gamma_{\mathbf{U}}$ & $1.301\,[1.281,1.320]$ & $1.297\,[1.275,1.319]$ & $0.883\,[0.842,0.927]$ \\
Raw curl probe & Adam $(256,30\mathrm{k},64)$ & $\gamma_{\mathbf{R}} / \gamma_{\mathbf{U}}$ & $1.170\,[1.153,1.189]$ & $1.186\,[1.169,1.204]$ & $0.997\,[0.971,1.021]$ \\
\midrule
\multicolumn{6}{@{}l}{\emph{Finite-$N$ target discretization on radial curl probe}} \\
Quantized ($N = 4^8$) & SGD $(8,4\mathrm{k},128)$ & $\gamma_{\mathbf{R}} / \gamma_{\mathbf{U}}$ & $1.411\,[1.388,1.434]$ & $1.427\,[1.402,1.452]$ & $0.957\,[0.917,0.998]$$^{\dagger}$ \\
Quantized ($N = 16^8$) & SGD $(8,4\mathrm{k},128)$ & $\gamma_{\mathbf{R}} / \gamma_{\mathbf{U}}$ & $2.466\,[2.396,2.536]$ & $2.455\,[2.382,2.530]$ & $0.988\,[0.952,1.026]$$^{\dagger}$ \\
Quantized ($N = 64^8$) & SGD $(8,4\mathrm{k},128)$ & $\gamma_{\mathbf{R}} / \gamma_{\mathbf{U}}$ & $2.534\,[2.463,2.607]$ & $2.524\,[2.449,2.601]$ & $1.005\,[0.976,1.037]$$^{\dagger}$ \\
\midrule
\multicolumn{6}{@{}l}{\emph{Sensitivity and structural ablations}} \\
Radial curl (random init) & SGD $(8,4\mathrm{k},32)$ & $\gamma_{\mathbf{R}} / \gamma_{\mathbf{U}}$ & $2.363\,[2.266,2.466]$ & $2.340\,[2.226,2.458]$ & $0.982\,[0.933,1.035]$$^{\dagger}$ \\
Radial curl ($\eta = 0.025$) & SGD $(8,4\mathrm{k},32)$ & $\gamma_{\mathbf{R}} / \gamma_{\mathbf{U}}$ & $1.790\,[1.723,1.861]$ & $1.748\,[1.681,1.821]$ & $0.971\,[0.935,1.011]$$^{\dagger}$ \\
Radial curl ($b = 32$) & SGD $(32,4\mathrm{k},32)$ & $\gamma_{\mathbf{R}} / \gamma_{\mathbf{U}}$ & $1.577\,[1.535,1.623]$ & $1.573\,[1.516,1.635]$ & $0.997\,[0.967,1.034]$$^{\dagger}$ \\
Radial curl ($b = 128$) & SGD $(128,4\mathrm{k},32)$ & $\gamma_{\mathbf{R}} / \gamma_{\mathbf{U}}$ & $1.185\,[1.168,1.205]$ & $1.192\,[1.177,1.210]$ & $0.994\,[0.987,1.001]$$^{\dagger}$ \\
Radial curl + output bias & SGD $(8,4\mathrm{k},32)$ & $\gamma_{\mathbf{R}} / \gamma_{\mathbf{U}}$ & $2.296\,[2.209,2.389]$ & $2.277\,[2.172,2.386]$ & $0.989\,[0.915,1.071]$ \\
Radial curl (AdamW) & AdamW $(8,4\mathrm{k},32)$ & $\gamma_{\mathbf{R}} / \gamma_{\mathbf{U}}$ & $1.257\,[1.229,1.285]$ & $1.232\,[1.204,1.264]$ & $1.002\,[0.966,1.040]$$^{\dagger}$ \\
Coordinate-decoupled & SGD $(8,4\mathrm{k},32)$ & $\gamma_{\mathbf{R}} / \gamma_0$ & $1.004\,[1.000,1.009]$ & $1.044\,[1.038,1.049]$ & $0.984\,[0.942,1.029]$ \\
Coordinate-decoupled & SGD $(32,60\mathrm{k},32)$ & $\gamma_{\mathbf{R}} / \gamma_0$ & $1.000\,[0.998,1.001]$ & $1.004\,[1.002,1.006]$ & $0.991\,[0.977,1.005]$ \\
\bottomrule
\end{tabular*}
\end{scriptsize}
\end{center}
\end{table}

\end{document}